\documentclass[11pt,reqno]{amsart}

\usepackage[T1]{fontenc}
\usepackage[utf8]{inputenc}
\usepackage[english]{babel}
\usepackage{microtype,enumitem}
\usepackage{amsmath,amssymb,mathtools,mathrsfs}

\usepackage{enumitem}
\usepackage{graphicx}
\usepackage{xcolor}
\usepackage{tikz}
\usepackage{booktabs}
\usetikzlibrary{arrows.meta,calc,cd,positioning}

\usepackage{hyperref}
\hypersetup{
  colorlinks=true,
  linkcolor=blue!50!black,
  citecolor=blue!50!black,
  urlcolor=blue!50!black
}
\usepackage{aliascnt}
\usepackage[capitalise,noabbrev]{cleveref}

\usepackage{needspace,xcolor}

\numberwithin{equation}{section}
\newcommand{\sharedtheorem}[3]{%
  \newaliascnt{#1}{theorem}\newtheorem{#1}[#1]{#2}\aliascntresetthe{#1}%
  \crefname{#1}{#2}{#3}\Crefname{#1}{#2}{#3}}
\theoremstyle{definition}
\newtheorem{theorem}{Theorem}[section]
\sharedtheorem{proposition}{Proposition}{Propositions}
\sharedtheorem{lemma}{Lemma}{Lemmas}
\sharedtheorem{corollary}{Corollary}{Corollaries}
\sharedtheorem{conjecture}{Conjecture}{Conjectures}
\newtheorem*{introtheorem}{Theorem A}
\newtheorem*{introcorollary}{Corollary B}
\newtheorem*{introcorollaryC}{Corollary C}
\theoremstyle{definition}
\sharedtheorem{definition}{Definition}{Definitions}
\sharedtheorem{notation}{Notation}{Notations}
\sharedtheorem{example}{Example}{Examples}
\sharedtheorem{question}{Question}{Questions}
\theoremstyle{remark}
\sharedtheorem{remark}{Remark}{Remarks}

\newcommand{\N}{\mathbb{N}}
\newcommand{\Z}{\mathbb{Z}}

\newcommand{\R}{\mathbb{R}}

\newcommand{\E}{\mathcal{E}}
\newcommand{\F}{\mathcal{F}}
\newcommand{\CC}{\mathcal{C}}

\newcommand{\tri}[1]{\mathscr{T}_{#1}}
\def\PP{\mathscr P}

\DeclareMathOperator{\Fix}{Fix}

\DeclareMathOperator{\Span}{Span}

\DeclareMathOperator{\id}{id}

\DeclareMathOperator{\rad}{rad}

\newcommand{\<}{\langle}
\renewcommand{\>}{\rangle}

\newcommand{\Ksparse}[1][W]{K_{#1}^{\mathrm{sparse}}}
\newcommand{\Kshort}[1][W]{K_{#1}^{\mathrm{short}}}
\newcommand{\Klong}[1][W]{K_{#1}^{\mathrm{long}}}

\newcommand{\MM}{\mathcal N}

\title[The topology of dual structures on Artin groups]{The topology of dual structures\\ on Artin groups}

\author[Emanuele Delucchi]{Emanuele Delucchi}
\address{\textnormal{Emanuele Delucchi: DTI-SUPSI, University of Applied Sciences and Arts of Southern Switzerland, Lugano, Switzerland.
}}
\email{emanuele.delucchi@supsi.ch}

\author[Giovanni Paolini]{Giovanni Paolini}
\address{\textnormal{Giovanni Paolini: Department of Mathematics, University of Bologna, Italy.}}
\email{g.paolini@unibo.it}

\author[Mario Salvetti]{Mario Salvetti}
\address{\textnormal{Mario Salvetti: Department of Mathematics, University of Pisa, Italy.}}
\email{mario.salvetti@unipi.it}

\date{}

\begin{document}

\begin{abstract}
     We construct a homotopy equivalence between the interval complex of a noncrossing partition poset and the corresponding orbit configuration space, for an arbitrary Coxeter group with any fixed Coxeter element.
    As a corollary, we obtain the isomorphism between standard and dual Artin groups in complete generality.
    These have been major open problems in the theory of Coxeter and Artin groups.
\end{abstract}

\maketitle

\setcounter{tocdepth}{1}

\section{Introduction}

This paper achieves one of the main goals of the program on the dual approach to Artin groups, initiated for affine groups in \cite{paolini2021proof} and extended beyond the affine case in \cite{delucchi2024dual}: we show that the homotopy type of the classical orbit configuration space can be recovered from factorizations of an arbitrary Coxeter element.

Let $(W,S)$ be an arbitrary Coxeter system (of finite rank), and let $w$ be a Coxeter element, that is, the product of the elements of $S$ taken in some order. The interval
$[1,w]$ in the absolute order is the \emph{noncrossing partition poset} associated with
$(W,w)$.
In the spherical case, it was introduced independently by Brady and Watt \cite{brady2001partial, brady2002k} and by Bessis \cite{bessis2003dual}.
Its \emph{interval complex} $K_W$, as defined in \cite{paolini2021proof}, has fundamental group equal to the so-called \emph{dual Artin group} $G^*_{W, w}$; see \cite{bessis2003dual,mccammond2015dual,mccammond2017artin}.
On the other hand, the orbit configuration space $Y_W$, constructed from the reflection arrangement in the Tits cone, has fundamental group equal to the standard Artin group $G_W$. These two spaces encode the dual and standard descriptions of Artin groups, respectively, and comparing their topology is a central problem in the dual approach as outlined in \cite{paolini2025dual}.

The \(K(\pi,1)\) conjecture, which asserts that \(Y_W\) is a classifying space for \(G_W\), has been a major motivation for this program.
However, the question of whether $K_W$ and $Y_W$ are homotopy equivalent is meaningful independently of asphericity.
Our main result is the following.

\Needspace{4\baselineskip}
\begin{introtheorem}
The interval complex $K_W$ is homotopy equivalent to the orbit
configuration space $Y_W$.
\end{introtheorem}

More precisely, we construct a deformation retraction of  $K_W$ onto the finite subcomplex $X'_W$ given by the union of the interval complexes associated with the spherical standard parabolic subgroups. Thus $X'_W$ provides a finite model for the ``dual topology''. By \cite[Theorem~5.5]{paolini2021proof}, $X'_W$ is homotopy equivalent to the complex $X_W$ constructed in \cite{salvetti1987topology,salvetti1994homotopy}, which provides a finite model for the ``standard topology'' of $Y_W$
(for a short  account of these two models and their comparison, see also \cite{salvetti2026conjecture}).

The map $Y_W\to K_W$ arising from our construction induces the natural homomorphism $G_W\to G^*_{W, w}$, which sends the standard generator associated with each $s\in S$ to the generator of $G^*_{W, w}$ associated with $s\in [1,w]$.
We thus prove the dual Artin isomorphism conjecture, answering \cite[Question~5.4]{paolini2025dual}.

\Needspace{4\baselineskip}
\begin{introcorollary}
The natural homomorphism $G_W\to G^*_{W, w}$ is an isomorphism.
\end{introcorollary}

In the spherical case, the previous results arose from the constructions of Birman--Ko--Lee, Brady, Brady--Watt and Bessis \cite{birman1998new,brady2001partial,brady2002k,bessis2003dual}: the natural isomorphism $G_W \cong G^*_{W,w}$ and the asphericity of the dual model $K_W$,
together with Deligne's theorem \cite{deligne1972immeubles},
imply that $K_W$ and $Y_W$ are homotopy equivalent.

The case of universal Coxeter groups was treated by Bessis, using a dual monoid structure on the free group \cite{bessis2006free}. For affine Coxeter groups, McCammond and Sulway proved the natural isomorphism $G_W \cong G^*_{W,w}$ \cite{mccammond2017artin}, and Paolini and Salvetti subsequently established the homotopy equivalence with the orbit configuration space \cite{paolini2021proof}. The result was later extended by the authors to all Coxeter groups of rank three
\cite{delucchi2024dual}.

More recently, Resteghini established further cases of the isomorphism for free and direct products, with suitable choices of the Coxeter element \cite{resteghini2024free}. O'Brien proved the isomorphism for every Coxeter element in XL type, where all off-diagonal Coxeter parameters belong to \(\{4,5,\ldots\}\cup\{\infty\}\) \cite{obrien2026dual}.
See also \cite{boyd2026geometry} for a recent discussion of the connection between this conjecture and the Hurwitz action.

Theorem~A also establishes the equivalence between the asphericity problems for the two models.

\Needspace{4\baselineskip}
\begin{introcorollaryC}
The interval complex $K_W$ is a classifying space if and only if the
$K(\pi,1)$ conjecture holds for $W$.
\end{introcorollaryC}

OpenAI recently announced a proof of the $K(\pi,1)$ conjecture in full generality, obtained by different methods \cite{OAI26}. Combined with Corollary~C, this announced result would imply that $K_W$ is a classifying space for every Coxeter system and every choice of Coxeter element.

\subsection{History of the project and proof strategy}
\label{sec:project-history}

Extending the methods of \cite{paolini2021proof} to general Artin groups has been a longstanding goal of our collaboration. The first results beyond the affine setting  were  published in \cite{delucchi2024dual}. Although these results concerned hyperbolic groups of rank three, several constructions and intermediate arguments were developed for general Coxeter groups, with a view to applications in rank greater than three.

The present paper carries this program forward in the organization of the proof. The homotopy equivalence \(X'_W\simeq X_W\), established in \cite{paolini2021proof} for every Coxeter system, reduced the problem to understanding the inclusion \(X'_W\hookrightarrow K_W\). The subsequent paper \cite[Section~5]{delucchi2024dual} introduced the {\em sparse}, {\em short} and {\em long} subcomplexes of $K_W$: for infinite \(W\), these yield the filtration
\[
 X'_W\subseteq K_W^{\mathrm{sparse}}
 \subseteq K_W^{\mathrm{short}}
 \subseteq K_W^{\mathrm{long}}
 \subseteq K_W.
\]
By \cite[Proposition~5.2]{delucchi2024dual}, it suffices to show that $K_W$ deformation retracts onto $\Ksparse$ for every infinite Coxeter group $W$.
The filtration above breaks this problem into three steps.
The middle step, from the long to the short subcomplex, was already established in arbitrary rank \cite[Proposition~5.5]{delucchi2024dual}.
In this paper, we establish the remaining two steps.

Over the years, we made progress on several parts of this program. By the summer of 2026 we had decided to write up a further, still partial, extension of the methods and results of \cite{delucchi2024dual}.
While we were doing so, AI assistance allowed us to eliminate some geometric hypotheses that restricted the applicability of our strategy and extend the arguments to arbitrary Coxeter systems. The proof presented here is the outcome of this further development of our original program.

The foundations of our approach include the standard theory of Coxeter groups \cite{bourbaki1968elements,humphreys1992reflection,bjorner2006combinatorics}, Dyer's theory of reflection subgroups \cite{dyer1990reflection}, Speyer's theorem on powers of Coxeter elements \cite{speyer2009powers}, Krammer's geometric insights
\cite{krammer2009conjugacy}, as well as the results of Baumeister, Dyer, Stump and Wegener on reflection factorizations and Hurwitz actions \cite{baumeister2014note}. These ingredients provide the link between the geometry of the reflection representation and the factorizations of the Coxeter element $w$ into reflections.

A further important ingredient in our proof concerns prefixes of a Coxeter element. For $u \in [1,w]$, denote by $W_u$ the subgroup of $W$ generated by the reflections $r \leq u$;
then $u$ is a Coxeter element of $W_u$, with respect to its canonical Coxeter generators. This canonical factorization property has also been established independently by Wegener \cite{wegener2026prefixes}, so we omit its proof and recall the statement in \cref{sec:preliminaries}.

\subsection{Outline of the paper}

\Cref{sec:preliminaries,sec:axis,sec:rank3,sec:interval-complex}
provide the algebraic, geometric and topological background
for the proof of Theorem~A. Several results in \Cref{sec:axis,sec:rank3} on the
Coxeter axis and reduced reflection factorizations may also be of
independent interest.

\Cref{sec:preliminaries} reviews the absolute order, canonical factorizations of elements of $[1,w]$, and the Euler
form.
In \Cref{sec:axis}, we use the Coxeter axis to introduce horizontal and
vertical reflections. We show that the reflections in the walls of any
axial chamber can be ordered so that their product is the Coxeter element $w$.
When $W$ is infinite and irreducible, we also show how to totally order the vertical reflections using the \textit{Coxeter gallery}.
In \Cref{sec:rank3}, we relate the axial order in rank three to the alternating Euler form. We then use rank-three reflection subgroups to establish results about roots in reduced reflection factorizations of $w$ in arbitrary rank.

In \Cref{sec:interval-complex}, we recall the construction of the interval complex $K_W$, its fiber components, and its filtration by subcomplexes.
We also recall how discrete Morse theory can be used to construct deformation retractions in terms of matchings on the poset of cells.

\Cref{sec:filtering,sec:collapse-long} establish the collapse of $K_W$ onto $K_W^{\mathrm{long}}$ when $W$ is irreducible, infinite and non-affine.
Specifically, in Section~6 we introduce the \textit{weight} of a cell lying outside $\Klong$.
In each fiber component outside $\Klong$, we match all but one cell, which we call its \emph{base cell}; for each equal-weight component we identify the poset of base cells
with the poset of faces of a certain alcoved polytope $Q$ that are not contained in a subcomplex $\PP$. In \Cref{sec:collapse-long} we construct a point outside the polytope $Q$ from which precisely the facets not contained in $\PP$ are visible: this allows us to construct a collapse of $Q$ onto $\PP$, which is then translated into a matching between the base cells and, ultimately, into a collapse of $K_W$ onto $\Klong$.

In \Cref{sec:ShSp}, we use the order on vertical reflections from Section~3
to collapse $\Kshort$ onto $\Ksparse$.
In \Cref{sec:proof-main-theorem}, we combine these two collapses with the collapse of $\Klong$ onto $\Kshort$ from \cite[Proposition~5.5]{delucchi2024dual} in order to
show that $K_W$ deformation retracts onto $\Ksparse$ for every infinite~$W$.
Applying this result to all infinite standard parabolic subgroups yields the desired deformation retraction of
$K_W$ onto~$X'_W$.

\subsection{AI statement}
Starting in early 2026, we used GPT-5.4 and 5.5 to help us explore examples.
Around September and early October 2026, GPT-6 Astra and Claude Opus 5.5 provided crucial ingredients that allowed us to extend the proofs of our results to their full generality.
We subsequently used GPT-6.2 and 6.3 Astra and Claude Fable 5.2 to check and improve proofs and to draft and revise parts of this paper.
The final writeup, including the  structure of the arguments, has been developed by the authors, who take full responsibility for the content of the paper.

\subsection{Acknowledgments}
We are grateful to the many mathematicians with whom we have discussed the dual approach to Artin groups over the years.
Among the meetings that helped us develop this program, we would particularly like to mention the conference \emph{Arrangements in Ticino} in 2022 (supported by Swiss National Science Foundation grant 	IZSEZ0\_202486), the workshop \emph{Artin Groups and Arrangements: Topology, Geometry, and Combinatorics} at SLMath in Berkeley (2024), and the winter school \emph{Geometry, Algebra and Combinatorics of Moduli Spaces and Configurations} in Dobbiaco (2024 and 2025).
We also thank the Centro Internazionale per la Ricerca Matematica (CIRM) in Trento for its hospitality during our stay in February 2026 as part of the \emph{Research in Pairs} program.
Computations carried out with SageMath played an important role in developing our approach.

The second author acknowledges support from PRIN 2022A7L229 \emph{Algebraic and topological combinatorics} and the third author acknowledges support from PRIN 2022S8SSW2 \emph{Algebraic and geometric aspects of Lie theory}.
The second and third authors are members of the GNSAGA research group of INdAM.

\section{Preliminaries}
\label{sec:preliminaries}

\subsection{Coxeter groups}
Let $(W,S)$ be a Coxeter system of finite rank $n=|S|$.
That is, $W$ is a group with a finite generating set $S$ and the presentation
\[
  W=\< S \mid (st)^{m(s,t)}=1 \text{ for all } s,t\in S
  \text{ such that } m(s,t)\neq\infty \>,
\]
where $m\colon S\times S\to\{1,2,3,\dots\}\cup\{\infty\}$ satisfies $m(s,s)=1$ for every $s\in S$ and $m(s,t) = m(t,s)\ge2$ for $s\neq t$.
Then $m(s,t)$ is the order of $st$ in $W$ \cite[Section~5.3]{humphreys1992reflection}.
We refer to \cite{bourbaki1968elements,humphreys1992reflection,bjorner2006combinatorics} for the general theory of Coxeter groups, from which we recall the {\em standard length} $\ell_S(u)$ of any $u\in W$, defined as the minimum number of elements of $S$ in any factorization of $u$. A word $s_1\cdots s_k$ is called {\em $S$-reduced} if $\ell_S(s_1\cdots s_k)=k$.

\def\supp{\operatorname{supp}}
For $u\in W$, the {\em support} $\supp(u)$ is the set of letters appearing in any reduced $S$-factorization of $u$. By \cite[Corollary~1.4.8(ii)]{bjorner2006combinatorics} this set does not depend on the chosen factorization.

We will use the following fundamental result by Speyer.

\begin{lemma}[{\cite[Theorem 1]{speyer2009powers}}]\label{speyer}
Let $(W,S)$ be an irreducible infinite Coxeter group and let $s_1,\ldots,s_n$ be any ordering of $S$. Then for every $m\geq 1$ the word $(s_1s_2\cdots s_n)^m$ is $S$-reduced.
\end{lemma}

Let $R=\{usu^{-1} \mid u\in W,\ s\in S\}$ be the set of \emph{reflections} of $W$; the elements of $S$ are called \emph{simple reflections}.
The \emph{reflection length} $\ell_R(u)$ of an element $u\in W$ is the smallest number of reflections whose product is $u$.
The \emph{absolute order} on $W$ is the partial order defined by
\[
  u\le v \iff \ell_R(u)+\ell_R(u^{-1}v)=\ell_R(v).
\]
Equivalently, $u\le v$ if some shortest expression of $v$ as a product of reflections begins with a shortest expression of $u$.

A factorization $u=x_1x_2\cdots x_k$ of an element $u\in W$ is \emph{reduced} if $\ell_R(x_1)+\cdots+\ell_R(x_k)=\ell_R(u)$.
A factorization of $u$ into reflections is reduced exactly when it has $\ell_R(u)$ factors.

\subsection{Coxeter elements and noncrossing partition posets}
\label{sec:coxeter-elements}

A \emph{Coxeter element} of $(W,S)$ is a product of all the elements of $S$ in some order.
Throughout the paper we number the elements of $S$ as $s_1,\dots,s_n$ and fix the Coxeter element $w=s_1s_2\cdots s_n$.

A product of $k$ distinct simple reflections has reflection length $k$ \cite[Lemma~2.1]{baumeister2014note}; in particular, we have $\ell_R(w)=n$.
The interval $[1,w]$ in $(W, \leq)$ is the \emph{noncrossing partition poset} of $(W,S,w)$.
We write $R_0=R\cap[1,w]$ for the set of reflections below $w$.

Since $\ell_R$ is invariant under conjugation, for $u\in[1,w]$ the left complement $wu^{-1}$ and the right complement $u^{-1}w$ of $u$ also lie in $[1,w]$, and taking the left (or right) complement is an order-reversing bijection of $[1, w]$.
Applying the right complement twice gives the conjugation $\varphi(u)=w^{-1}uw$, which is therefore an automorphism of the poset $[1,w]$.

The set of reduced reflection factorizations of an element $u\in W$ carries an action of the braid group called the \textit{Hurwitz action}.
Specifically, a Hurwitz move replaces two consecutive factors $rt$ by $t(trt)$ or $(rtr)r$.
The Hurwitz action is transitive on the set of reduced reflection factorizations of a Coxeter element $w$ \cite[Theorem~1.3]{baumeister2014note}.

Given a reduced reflection factorization $u=r_1r_2\cdots r_k$ and indices $1\le i_1<\dots<i_m\le k$, we can use Hurwitz moves to bring $r_{i_1},\dots,r_{i_m}$ to the front; therefore,  $r_{i_1} r_{i_2} \cdots r_{i_m}$ is a reduced factorization of some element below~$u$.
In particular, the factors $r_1,\dots,r_k$ are pairwise distinct.

\subsection{Parabolic subgroups}
\label{sec:parabolic}

For $T\subseteq S$, the subgroup $W_T$ generated by $T$ is a \emph{standard parabolic subgroup}; $(W_T,T)$ is a Coxeter system, and $W_T\cap S=T$.
The conjugates of the standard parabolic subgroups are called \emph{parabolic subgroups}.
An element of $W$ is \emph{essential} if it lies in no proper parabolic subgroup.
Coxeter elements are known to be essential \cite[Theorem~3.1]{paris2007irreducible}.

Every reduced reflection factorization of an element of a parabolic subgroup $W'$ consists of reflections lying in $W'$ \cite[Theorem~1.4]{baumeister2014note}.
In particular, every element below an element of $W'$ lies in $W'$.
Since the reflections of $(W_T,T)$ are those of $W$ lying in $W_T$, the absolute order of $(W_T,T)$ is the restriction of the absolute order of $W$.
\begin{remark}\label{rmk:extref} For $u\in W_T$ and a reflection $r\not \in W_T$ we have $\ell_R(ru)=\ell_R(u)+1$. Otherwise, $r(ru)$ would be a reduced factorization of $u$ that uses reflections outside $W_T$.
\end{remark}

For $T\subseteq S$, let $w_T$ be the product of the elements of $T$ in the order in which they occur in $s_1s_2\cdots s_n$; it is a Coxeter element of $(W_T,T)$.
We have $w_T\le w$, and $[1,w_T]$ is the noncrossing partition poset of $(W_T,T,w_T)$, see \cite[Lemma 5.2]{paolini2021proof}.

\begin{lemma}\label{lem:parabolic-interval}
For every $T\subseteq S$, we have $$[1,w]\cap W_T=[1,w_T].$$
\end{lemma}
\begin{proof} With \cite[Lemma 5.2]{paolini2021proof} we have $w_T\leq w$ and $[1,w_T]\subseteq W_T$, hence the inclusion $[1,w_T]\subseteq [1,w]\cap W_T$.

For the reverse inclusion, we argue by induction on $n=|S|$.
The case $n=1$ is immediate, and there is nothing to prove if
$T=S$. Otherwise, choose any $s\in S\setminus T$ and write
$w=v_1sv_2$ by splitting the fixed word for $w$ at $s$. Set
$$
K=S\setminus\{s\},\qquad
w'=v_1v_2,\qquad
t=v_1sv_1^{-1}.
$$
Then $w'$ is a Coxeter element of $(W_K,K)$, so
$\ell_R(w')=n-1$. Moreover, $v_1\in W_K$ and $s\notin W_K$,
hence $t$ is a reflection outside $W_K$, and  $w=tw'.$
Now let $u\in[1,w]\cap W_T$. Since $u\in W_T\subseteq W_K$,
the factorization
$$u^{-1}w=(u^{-1}tu)(u^{-1}w')$$
has its first factor a reflection outside $W_K$ and its second factor in $W_K$. By \Cref{rmk:extref}
$$ \ell_R(u^{-1}w)=1+\ell_R(u^{-1}w') .$$
Using $u\leq w$, we obtain
\begin{align*}
\ell_R(u)+\ell_R(u^{-1}w')
&=\ell_R(u)+\ell_R(u^{-1}w)-1 =\ell_R(w)-1=n-1\\
&=\ell_R(w').
\end{align*}
Thus $u\leq w'$.
Applying the induction hypothesis to the Coxeter system
$(W_K,K)$ and its Coxeter element $w'$, we conclude that
$u\leq w'_T$. Here $w'_T$ denotes the product of the generators in $T$, in the
order in which they occur in the word $v_1v_2$ for $w'$.
Clearly, $w'_T=w_T$, because the order of the letters belonging to $T$ is the same in the given factorizations of $w$ and $w'$. Hence $u\leq w_T$, as required.
\end{proof}

\subsection{Roots and chambers}
\label{sec:roots-chambers}

We now recall the geometric representation of $W$, which contains the roots, and its contragredient representation, which gives rise to the geometry of chambers and the Tits cone.

Let $V$ be the real vector space with basis $\{\alpha_s\}_{s\in S}$, and let $B$ be the symmetric bilinear form on $V$ given by
\[
  \textstyle B(\alpha_s,\alpha_t)=-\cos\frac{\pi}{m(s,t)} \qquad \text{for } s,t\in S,
\]
with the convention that $\cos(\pi/\infty)=1$.
The Coxeter group $W$ acts faithfully on $V$ by $s(\xi)=\xi-2B(\xi,\alpha_s)\alpha_s$ for $s\in S$, and this action preserves $B$.

The Coxeter system $(W,S)$ is \emph{irreducible} if $S$ is not the union of two non-empty disjoint subsets such that every element of the first commutes with every element of the second.
It is \emph{spherical} if $W$ is finite; this happens exactly when $B$ is positive definite.
It is \emph{affine} if $B$ is positive semidefinite and degenerate.

The \emph{roots} are the vectors $u\alpha_s$ with $u\in W$ and $s\in S$, and they form the \emph{root system}~$\Phi$.
Every root $\alpha$ satisfies $B(\alpha,\alpha)=1$, and the map $r_\alpha(\xi)=\xi-2B(\xi,\alpha)\alpha$ is the action of the reflection $usu^{-1}$ if $\alpha=u\alpha_s$.
Every reflection is $r_\alpha$ for exactly two roots, $\alpha$ and $-\alpha$.
Two distinct reflections $r_\alpha$ and $r_\beta$ commute if and only if $B(\alpha,\beta)=0$.

For $\xi,\xi'\in V$ we write $\xi\ge\xi'$ if $\xi-\xi'$ is a nonnegative combination of the simple roots $\alpha_s$, and $\xi>\xi'$ if moreover $\xi\neq\xi'$.
A root $\alpha$ is \emph{positive} if $\alpha>0$ and \emph{negative} if $\alpha<0$; every root is either positive or negative.
We write $\Phi^+$ for the set of positive roots, and $\alpha_r$ for the positive root of a reflection $r$.

For $u\in W$, let $\ell_S(u)$ be the length of a shortest expression of $u$ as a product of elements of $S$.
For $u\in W$ and $\alpha\in\Phi^+$, we have
\begin{equation}\label{lep}
  \ell_S(ur_\alpha)>\ell_S(u) \iff u\alpha>0.
\end{equation}

Let $V^*$ be the dual space of $V$, on which $W$ acts by $(uf)(\xi)=f(u^{-1}\xi)$.
The reflection hyperplane of a root $\alpha$, or of the reflection $r_\alpha$, is $\Fix(r_\alpha)=\{f\in V^*\mid f(\alpha)=0\}$.
The \emph{fundamental chamber} is the open simplicial cone
\[
  C_0=\{f\in V^*\mid f(\alpha_s)>0 \text{ for all } s\in S\},
\]
and the \emph{chambers} are the cones $uC_0$ with $u\in W$.
Distinct elements of $W$ yield disjoint chambers, so $W$ acts simply transitively on the set of chambers.
For $f\in\overline{C_0}$, the stabilizer of $f$ in $W$ is the standard parabolic subgroup $W_T$ with $T=\{s\in S\mid f(\alpha_s)=0\}$.%

For a chamber $C=uC_0$, the set $S_C=uSu^{-1}$ is also a set of simple reflections of $W$, and the reflection hyperplanes of its elements are the \emph{walls} of $C$.
A root $\alpha$ is \emph{positive on $C$} if it takes positive values on $C$, that is, if $u^{-1}\alpha>0$.
For $r\in R$, we write $\alpha^C_r$ for the root of $r$ that is positive on $C$.

For a word $s'_1\cdots s'_k$ in $S$, the chambers $C_j=s'_1\cdots s'_jC_0$, for $0\le j\le k$, form the \emph{gallery} of the word.
For $1\le j\le k$, the only reflection hyperplane separating $C_{j-1}$ from $C_j$ is that of the reflection $r_j=(s'_1\cdots s'_{j-1})\,s'_j\,(s'_1\cdots s'_{j-1})^{-1}$, whose roots are $\pm s'_1\cdots s'_{j-1}\alpha_{s'_j}$.
If the word is a shortest expression of $u=s'_1\cdots s'_k$, then $r_1,\dots,r_k$ are pairwise distinct, their reflection hyperplanes are exactly those separating $C_0$ from $uC_0$, and the positive root of $r_j$ is $s'_1\cdots s'_{j-1}\alpha_{s'_j}$.

\begin{remark}\label{remBneg}
For $T\subseteq S_{C}$ and any root $\alpha$, $r_\alpha\in W_T$ if and only if $\alpha\in \operatorname{span}(\alpha_t\mid t\in T)$. Moreover, if $r\in W_T$ then $B(\alpha^C_r,\alpha_t^C)\leq 0$ for all $t\in S_C\setminus T$.
\end{remark}

The \emph{Tits cone} is $\mathcal T=\bigcup_{u\in W}u\overline{C_0}\subseteq V^*$, and we write $\mathcal T^\circ$ for its interior.
We use the following facts (see e.g.~\cite[Appendix~D.2]{davis2008geometry}).
The cone $\mathcal T$ is convex, and so is $\mathcal T^\circ$.
A point of $\mathcal T$ lies in $\mathcal T^\circ$ if and only if its stabilizer in $W$ is finite; the action of $W$ on $\mathcal T^\circ$ is proper.
In particular, every compact subset of $\mathcal T^\circ$ meets only finitely many reflection hyperplanes.
Moreover, for every $f\in\mathcal T^\circ$ and $c>0$, only finitely many roots $\alpha$ satisfy $0\le f(\alpha)\le c$ \cite[Lemma~5.7.1]{krammer2009conjugacy}.%

\subsection{Canonical simple systems}
\label{sec:canonical}

A \emph{reflection subgroup} of $W$ is a subgroup generated by reflections.
For a reflection subgroup $W'$, let $\Phi(W')$ be the set of roots $\alpha$ with $r_\alpha\in W'$, and let $\Phi^+(W')=\Phi(W')\cap\Phi^+$.
We can associate with $W'$ a set $\Delta(W')\subseteq\Phi^+(W')$ of \emph{canonical simple roots}, with the following properties.
\begin{enumerate}[label=(D\arabic*)]
\item The group $W'$ is a Coxeter group with simple reflections $r_\alpha$ for $\alpha\in\Delta(W')$ \cite[Theorem~1.8]{dyer1987thesis}, and every element of $\Phi^+(W')$ is a nonnegative combination of $\Delta(W')$ \cite[Theorem~2.9]{fu2011coxeter}.
\item For distinct $\alpha,\beta\in\Delta(W')$, we have
\[
  B(\alpha,\beta)\in\{-\cos(\pi/m)\mid m\ge2 \text{ an integer}\}\cup(-\infty,-1]
\]
\cite[Corollary~3.4]{dyer1987thesis}.
\item Conversely, if every two distinct elements of a set $\Delta\subseteq\Phi^+$ of positive roots satisfy the condition in (D2), then $\Delta=\Delta(\<r_\alpha\mid\alpha\in\Delta\>)$ \cite[Proposition~3.7]{dyer1987thesis}.
\end{enumerate}

For $u\in[1,w]$, let $W_u$ be the subgroup generated by the reflections below $u$, and let $\Delta_u=\Delta(W_u)$.
The following recent result is of core importance in understanding noncrossing partition posets and plays a substantial role in our collapse of $K_W$ onto $\Klong$; we obtained a proof of it with GPT-6 Astra as part of our work, and it has meanwhile been independently proved in \cite{wegener2026prefixes}.
The part about linear independence follows from \cite[Proposition~3.7]{gobet2026absolute}.

\begin{theorem}[{\cite{wegener2026prefixes, gobet2026absolute}}]\label{thm:canonical}
Let $u\in[1,w]$.
The set $\Delta_u$ consists of $\ell_R(u)$ linearly independent roots, and $u$ is the product of {all} the  reflections $r_\alpha$ with $\alpha\in\Delta_u$ in some order.
Every reduced reflection factorization of $u$ can be transformed into such a product by Hurwitz moves; in particular, its factors generate $W_u$, and its roots form a basis of the span of $\Delta_u$.
\end{theorem}

\begin{definition}\label{can-fac}
A reduced reflection factorization $u=r_{\rho_1}\cdots r_{\rho_k}$ with $\{\rho_1,\dots,\rho_k\}=\Delta_u$ is a \emph{canonical factorization} of $u$.
\end{definition}

\begin{remark}\label{rem:redced_is_basis}
Every simple reflection lies below the Coxeter element~$w$, so $W_w=W$, and $\Delta_w$ is the set of simple roots by (D3).
Hence the roots of every reduced reflection factorization of $w$ form a basis of $V$.
\end{remark}
We now prove two direct corollaries of \cref{thm:canonical}.

\begin{corollary}\label{cor:pairings}
Let $u=r_1\cdots r_k$ be a reduced reflection factorization of an element $u\in[1,w]$.
For $i\neq j$, we have
\[
  |B(\alpha_{r_i},\alpha_{r_j})|\in\{\cos(\pi/m)\mid m\ge2 \text{ an integer}\}\cup[1,\infty).
\]
\end{corollary}

\begin{proof}
For $i<j$, we have that $r_ir_j$ is a reduced reflection factorization of a rank-two element $v\le u$.
By \cref{thm:canonical}, we can use Hurwitz moves to transform $r_ir_j$ into $r_\gamma r_\delta$ with $\{\gamma,\delta\}=\Delta_v$.
A Hurwitz move does not change the absolute value of $B$ evaluated at roots of the two factors, because $B(\beta,r_\beta\alpha)=-B(\alpha,\beta)$ for all roots $\alpha$ and $\beta$.
Hence $|B(\alpha_{r_i},\alpha_{r_j})|=|B(\gamma,\delta)|$, and we conclude by (D2).
\end{proof}

\begin{corollary}\label{cor:canonical-subword}
Let $u=r_1\cdots r_k$ be a reduced reflection factorization of an element $u\in[1,w]$.
Then $\{\alpha_{r_1},\dots,\alpha_{r_k}\}=\Delta_u$ if and only if $B(\alpha_{r_i},\alpha_{r_j})\le0$ for all $i\neq j$.
Any two canonical factorizations of $u$ differ by a sequence of exchanges of adjacent commuting reflections.
\end{corollary}

\begin{proof}
Suppose first that $\{\alpha_{r_1},\dots,\alpha_{r_k}\}=\Delta_u$, and let $i\neq j$.
The reflections $r_i$ and $r_j$ are distinct, so $\alpha_{r_i}$ and $\alpha_{r_j}$ are distinct elements of $\Delta_u$, and $B(\alpha_{r_i},\alpha_{r_j})\le0$ by (D2).
Conversely, if $B(\alpha_{r_i},\alpha_{r_j})\le0$ for all $i\neq j$, then \cref{cor:pairings} and (D3) imply that $\{\alpha_{r_1},\dots,\alpha_{r_k}\}$ is the set of canonical simple roots of $\<r_1,\dots,r_k\>$, which is $W_u$ by \cref{thm:canonical}.
For the last assertion, two canonical factorizations of $u$ are reduced reflection factorizations with the same factors, so they differ by a sequence of exchanges of adjacent commuting reflections \cite[Proposition~5.2]{gobet2026absolute}.
\end{proof}

\subsection{The Euler form}
\label{sec:euler}

Let $C$ be the $n \times n$ upper triangular matrix with $C_{ii} = 1$ and $C_{ij}=2B(\alpha_{s_i},\alpha_{s_j})$ for $i<j$, so that $C+C^t$ is the matrix of $2B$ in the basis $(\alpha_{s_1},\dots,\alpha_{s_n})$.
The \emph{Euler form} is the bilinear form on $V$ given in coordinates by $E(\xi,\xi')=\xi^tC^t\xi'$.
The \emph{alternating Euler form} is $\omega(\xi,\xi')=E(\xi,\xi')-E(\xi',\xi)$.

\begin{lemma}[\cite{howlett1982coxeter, gobet2026absolute}]\label{lem:euler}
\leavevmode
\begin{enumerate}
\item The matrix of the Coxeter element $w$ satisfies $Cw=-C^t$.
Equivalently, $E(w\xi,\xi')=-E(\xi',\xi)$ for all $\xi,\xi'\in V$.
\item Let $u=r_1\cdots r_k$ be a reduced reflection factorization of an element $u\in[1,w]$.
Then $E(\alpha_{r_i},\alpha_{r_j})=0$ and $\omega(\alpha_{r_i},\alpha_{r_j})=-2B(\alpha_{r_i},\alpha_{r_j})$ for all $i<j$.
\end{enumerate}
\end{lemma}

Gobet proved part~(2) for $u=w$ \cite[Lemma~3.1]{gobet2026absolute}, and the general case follows by appending a reduced reflection factorization of $u^{-1}w$ to $r_1\cdots r_k$.
The form $E$ is the Euler form of \cite{gobet2026absolute}, and it also appears, sometimes transposed or rescaled, e.g.~in \cite{reading2011sortable, hubery2016categorification}.
When $B$ is nondegenerate, part~(1) shows that $E$ is the Wall form of $w$ for the quadratic form $\xi\mapsto B(\xi,\xi)$ \cite{wall1959structure, taylor1992geometry, mccammond2021factoring}.

\section{The Coxeter axis}
\label{sec:axis}

In this section, we develop the theory of the Coxeter axis for an arbitrary irreducible Coxeter group $W$ with a fixed Coxeter element $w = s_1s_2\cdots s_n$.
The spherical case is essentially classical (see \cite{paolini2025dual}), whereas the affine case was developed in \cite{mccammond2015dual,mccammond2017artin} (see also \cite[Section~3]{paolini2021proof}).
For infinite non-affine Coxeter groups, we heavily rely on the work of Krammer \cite{krammer2009conjugacy}, specializing his constructions to the case of Coxeter elements.
For infinite $W$, we also use Speyer's theorem that the powers of the word $s_1s_2\cdots s_n$ are reduced \cite{speyer2009powers}.

\subsection{The geometric picture}
\label{sec:axis-picture}

The Coxeter group $W$ acts on the space of rays in the interior of the Tits cone, which carries a $W$-invariant metric \cite[Section~3]{mcmullen2002coxeter}: it is the sphere $S^{n-1}$ if $W$ is finite; the Euclidean space $\R^{n-1}$ if $W$ is affine; and otherwise a convex domain with its Hilbert metric, which generalizes the Klein model of the hyperbolic space.

In each case, the Coxeter element $w$ has an axis $\ell$: a $w$-invariant geodesic, formed by points that $w$ moves the least, on which $w$ acts as a translation.
If $W$ is finite, the axis is the great circle in the Coxeter plane of $w$, which $w$ rotates by $2\pi/h$, where $h$ is the Coxeter number \cite[Lemma~2.1]{paolini2025dual} (for $n=1$ there is no axis, and everything becomes trivial).
If $W$ is affine, the axis is the line of points minimally moved by $w$ \cite[Proposition~7.2]{mccammond2015dual}.
If $W$ is infinite and not affine, the axis is an open segment constructed by Krammer (\cref{sec:hyperbolic-axis}), whose points are moved by $\log\lambda$, where $\lambda>1$ is the spectral radius of $w$; no point is moved less \cite[Corollary~3.5]{mcmullen2002coxeter}.
We orient the axis in the direction in which $w$ moves it.

\begin{figure}[ht]
\centering
\input{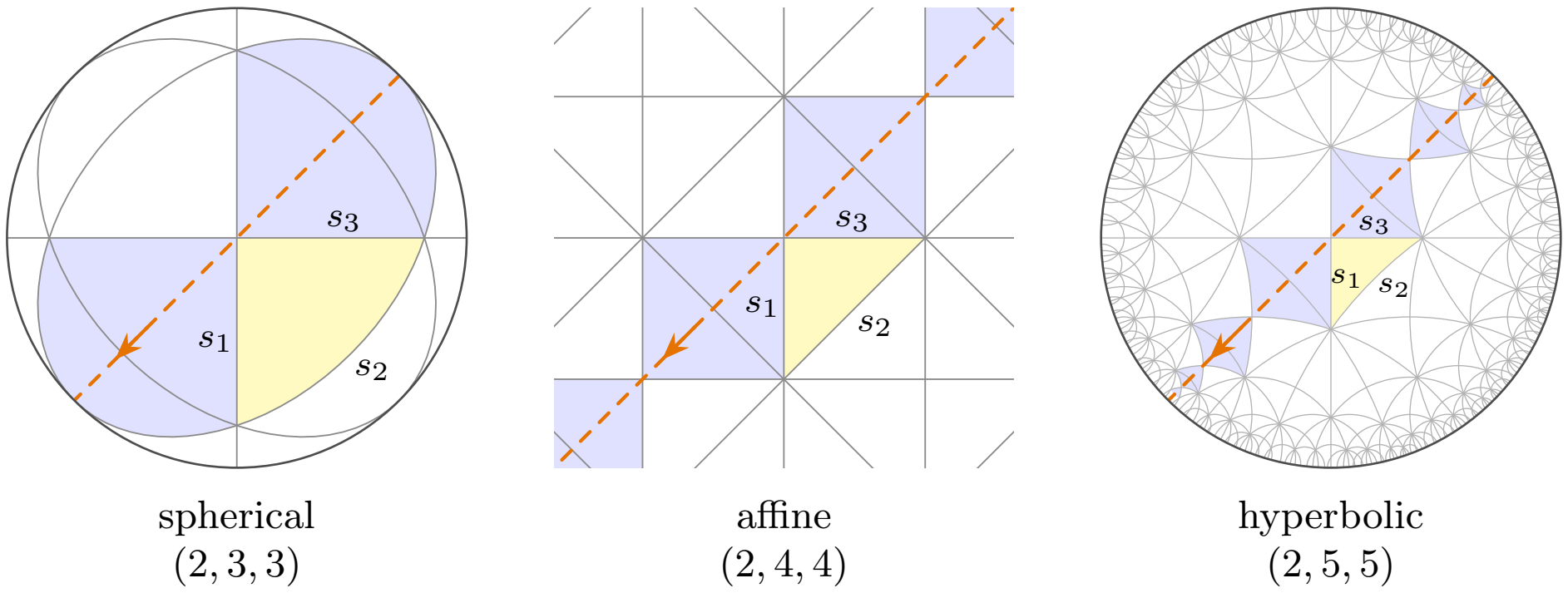}
\caption{The axis (dashed) of $w=s_1s_2s_3$ in the triangle groups $(2,3,3)$, $(2,4,4)$ and $(2,5,5)$, where the triple lists $m(s_1,s_3)$, $m(s_1,s_2)$ and $m(s_2,s_3)$; the hyperbolic plane is drawn in the Poincar\'e disk.
The arrow shows the direction in which $w$ moves the axis.
In these examples, the fundamental chamber $C_0$ (yellow) is not axial; the axial chambers are blue.}
\label{fig:axes}
\end{figure}

\Cref{fig:axes} shows the axis in three examples of rank three.
A chamber is \emph{axial} if the axis meets its interior (as in \cite{mccammond2015dual,delucchi2024dual}).
The walls of the fundamental chamber $C_0$ give the factorization $w=s_1s_2\cdots s_n$, but $C_0$ need not be axial, as \cref{fig:axes} shows.
In \cref{sec:axial-chambers}, we show that axial chambers exist and that each of them yields such a factorization, answering \cite[Question~2.3]{paolini2025dual}.

\subsection{The axis in infinite non-affine Coxeter groups}
\label{sec:hyperbolic-axis}

In this subsection, assume that $W$ is infinite and not affine.
We recall Krammer's construction of the axis \cite[Section~6.5]{krammer2009conjugacy}, specialized to the Coxeter element $w$.

There, the bilinear form is assumed to be nondegenerate.
To also cover the degenerate case, consider the quotient $\bar V=V/\rad B$ with the bilinear form induced by $B$, where $\rad B$ denotes the radical of $B$.
The images of the simple roots span $\bar V$ and form a \textit{root basis} for $(W,S)$ \cite[Definition~1.2.1 and Proposition~6.1.3]{krammer2009conjugacy}.
Since $W$ fixes $\rad B$ pointwise, it acts on $\bar V$, and the action is faithful \cite[Theorem~1.2.2(a)]{krammer2009conjugacy}.
For a nonzero covector $f\in V^*$, we write $[f]$ for the ray $\R_{>0}f$.%

\begin{theorem}\label{thm:axis}
The spectral radius $\lambda$ of $w$ satisfies $\lambda>1$, and $\lambda$ and $\lambda^{-1}$ are algebraically simple eigenvalues of $w$ on $V$.
There are eigenvectors $\varepsilon_+,\varepsilon_-\in V$, with $w\varepsilon_+=\lambda \varepsilon_+$ and $w\varepsilon_-=\lambda^{-1}\varepsilon_-$, such that the covectors $f_+=B(\varepsilon_+,\cdot)$ and $f_-=B(\varepsilon_-,\cdot)$ have the following properties.
\begin{enumerate}
\item The rays of $\mathcal T$ in the plane $\Span(f_+,f_-)$ are the rays $[af_++bf_-]$ with $a,b>0$, and they lie in $\mathcal T^\circ$.
They form the \emph{axis}
\[
  \ell=\{[af_++bf_-]\mid a,b>0\}
\]
of $w$, in the space of rays of $\mathcal T^\circ$.
\item In particular, the covectors $f_+$ and $f_-$ lie in the boundary of $\mathcal T$, but not in $\mathcal T$.
\end{enumerate}
\end{theorem}

\begin{proof}
For $\xi\in V$, we write $\bar\xi$ for its projection in $\bar V$.
The form $\bar B$ induced by $B$ on $\bar V$ is nondegenerate, so $\bar\xi\mapsto\bar B(\bar\xi,\cdot)$ is a $W$-equivariant isomorphism from $\bar V$ onto $\bar V^*$.
Composition with the projection $V\to\bar V$ identifies $\bar V^*$ with the $W$-invariant subspace of $V^*$ of the covectors that vanish on $\rad B$; under this identification, the isomorphism above is $\bar\xi\mapsto B(\xi,\cdot)$.

The intersections $C_0 \cap \bar V^*$ and $\mathcal T \cap \bar V^*$ yield Krammer's chamber $C$ and Tits cone $U$, respectively \cite[Section~1.2]{krammer2009conjugacy}.
The points of the interior $U^\circ$ of $U$ in $\bar V^*$ have finite stabilizers \cite[Corollary~2.2.5]{krammer2009conjugacy}, so $U^\circ\subseteq\mathcal T^\circ$.
Since $\mathcal T^\circ\cap\bar V^*$ is open in $\bar V^*$ and contained in $U$, it is contained in $U^\circ$, so $U^\circ=\mathcal T^\circ\cap\bar V^*$.%

By \cite[Section~6.5]{krammer2009conjugacy}, the spectral radius $\lambda$ of $w$ on $\bar V^*$ satisfies $\lambda>1$, and $\lambda$ and $\lambda^{-1}$ are algebraically simple eigenvalues of $w$ on $\bar V^*$, with eigenvectors $f_+$ and $f_-$ such that the cone $Q_0(w):= \R_{>0} f_+ + \R_{>0} f_-$ lies in $U^\circ$.
In addition, $Q_0(w) = p_w(U \setminus \{0\})$, where $p_w$ is the projection onto $\Span(f_+,f_-)$ along the other generalized eigenspaces of $w$.
Thus every ray of $U \cap \Span(f_+, f_-)$ lies in $Q_0(w)$.
This proves that $f_+$ and $f_-$ satisfy (1) and (2).

Since $W$ fixes $\rad B$ pointwise, the eigenvalues of $w$ on $V$ are those on $\bar V$ (hence on $\bar V^*$), together with $1$.
In particular, $\lambda$ is also the spectral radius of $w$ on $V$, and $\lambda$ and $\lambda^{-1}$ are algebraically simple eigenvalues, with eigenvectors $\varepsilon_+$ and $\varepsilon_-$.
Clearly, $B(\varepsilon_+, \cdot)$ and $B(\varepsilon_-, \cdot)$ are eigenvectors of $w$ on $V^*$ associated with $\lambda$ and $\lambda^{-1}$; up to rescaling $\varepsilon_+$ and $\varepsilon_-$, we obtain precisely $f_+$ and $f_-$, as desired.
\end{proof}

\begin{lemma}\label{lem:sign-e}
We have $B(\varepsilon_+,\varepsilon_+)=B(\varepsilon_-,\varepsilon_-)=0$ and $B(\varepsilon_+,\varepsilon_-)<0$.
In particular, the restriction of $B$ to the plane $\Span(\varepsilon_+,\varepsilon_-)$ is nondegenerate of signature $(1,1)$.
\end{lemma}

\begin{proof}
Consider the linear functional $\xi\colon f\mapsto f(\varepsilon_-)$ on $\bar V^*$ (that is, $\bar \varepsilon_-$ seen as an element of the bidual $\bar V^{**} = \bar V$).
It vanishes on the kernel of the projection $p_\lambda$ onto $\R f_+$ along the other generalized eigenspaces of $w$: indeed, $\ker p_\lambda$ is $w$-invariant without eigenvalue $\lambda$, so it lies in the image of $w - \lambda \id$, and
\[ \big((w - \lambda \id )f \big)(\varepsilon_-) =  f(w^{-1} \varepsilon_-) - \lambda f(\varepsilon_-) = 0 \qquad\text{for every } f\in\bar V^*. \]
In particular, the functional $\xi$ vanishes on $f_-$, which means that $B(\varepsilon_-, \varepsilon_-) = 0$.
Similarly, $B(\varepsilon_+, \varepsilon_+) = 0$.

Since $p_w(U\setminus\{0\}) =  \R_{>0}f_++\R_{>0}f_-$ (see the proof of \Cref{thm:axis}), we have $p_\lambda(U\setminus\{0\}) = \R_{>0} f_+$.
Then $U\setminus\{0\}$ lies in the open half-space, bounded by the hyperplane $\ker p_\lambda$, that contains $f_+$.
Since $\xi$ vanishes on $\ker p_\lambda$, its sign is constant on each of the two open half-spaces bounded by $\ker p_\lambda$.
Therefore, the sign of $f_+(\varepsilon_-)=B(\varepsilon_+,\varepsilon_-)$ is the same as the sign of $f(\varepsilon_-)$ for any $f \in U\setminus\{0\}$.

Since the $\alpha_s$ form a basis of $V$, there exists an $s \in S$ with $f_-(\alpha_s) \neq 0$.
Then
\[
  (sf_-)(\varepsilon_-)=f_-(s\varepsilon_-)=f_-\bigl(\varepsilon_--2f_-(\alpha_s)\alpha_s\bigr)=-2f_-(\alpha_s)^2<0.
\]
For $a > 0$, we have $f_- + a f_+ \in U$ and therefore $f := s(f_- + a f_+) \in U$ because $U$ is $W$-invariant.
For $a$ small enough, we have $f(\varepsilon_-) < 0$, hence $B(\varepsilon_+, \varepsilon_-) < 0$ as desired.
\end{proof}

\begin{notation}\label{rescalepsilon}
From now on, rescale $\varepsilon_+$ or $\varepsilon_-$ by a positive factor so that $B(\varepsilon_+,\varepsilon_-)=-1$.
\end{notation}

\subsection{Horizontal and vertical reflections}
\label{sec:horizontal-vertical}

Let $W$ be irreducible of rank $n\ge2$, so that the Coxeter element $w$ has an axis.

\begin{definition}
A reflection is \emph{vertical} if its reflection hyperplane crosses the axis, that is, meets the axis without containing it, and \emph{horizontal} if its reflection hyperplane does not meet the axis.
A root or a reflection hyperplane is vertical or horizontal if its reflection is.
\end{definition}

This terminology is taken from the affine case \cite{mccammond2015dual}, and we used it in rank three in \cite{delucchi2024dual}.
For infinite non-affine $W$, our horizontal and vertical reflections are Krammer's even and odd reflections \cite{krammer2009conjugacy}.

A priori, a reflection hyperplane could also contain the axis; the following result rules this out, answering the second part of \cite[Question~2.2]{paolini2025dual} and ensuring that every reflection is either horizontal or vertical.

\begin{theorem}\label{thm:axis-no-hyperplane}
No reflection hyperplane contains the axis of $w$.
\end{theorem}

\begin{proof}
If $W$ is finite, this result is classical \cite{steinberg1959finite}.
Assume now that $W$ is infinite; we will only use that the axis $\ell$ is a non-empty $w$-invariant set of rays of $\mathcal T^\circ$.
Suppose by contradiction that the reflection hyperplane of a positive root $\alpha$ contains the axis, and fix any $[f_0] \in \ell$.
For every $j\in\Z$, the reflection hyperplane of $w^j\alpha$ also contains the axis.
Since $f_0 \in \mathcal T^\circ$, only finitely many reflection hyperplanes contain $f_0$, and therefore the set of roots $\{w^j \alpha \mid j \in \Z\}$ is finite.
Let $k \geq 1$ be such that $w^k \alpha = \alpha$.

We claim that the roots $w^j\alpha$ are all positive.
Otherwise, let $j \geq 1$ be the smallest power such that $\beta := w^j \alpha < 0$.
Then $\beta$ is negative on $C_0$ and positive on $wC_0$, so its reflection hyperplane separates $C_0$ from $wC_0$.
By \cref{speyer}, the word $(s_1s_2\cdots s_n)^k$ is $S$-reduced.
Its gallery reaches $wC_0$ after $n$ steps, so every reflection hyperplane separating $C_0$ from $wC_0$ also separates $C_0$ from $w^kC_0$.
Hence $\beta$ is positive on $w^kC_0$, that is, $w^{-k}\beta>0$, which contradicts $w^{-k}\beta=\beta<0$.

Now, the vector $\nu=\alpha+w\alpha+\cdots+w^{k-1}\alpha$ satisfies $\nu>0$ and $w\nu=\nu$.
By \cref{lem:euler}(1), we have $E(\nu,\xi)=E(w\nu,\xi)=-E(\xi,\nu)$ for every $\xi\in V$; therefore, $2B(\nu,\xi)=E(\nu,\xi)+E(\xi,\nu)=0$.
So $\nu\in\rad B$, and in particular $W$ fixes $\nu$.

Since $\nu>0$, we have $f(\nu)\ge0$ for all $f\in\overline{C_0}$; and since $W$ fixes $\nu$, we have in fact that $f(\nu)\ge0$ for all $f\in\mathcal{T}$.
On the other hand, recall that earlier in the proof we fixed $f_0 \in \mathcal T^\circ$ on the axis and noted that $f_0$ vanishes on every $w^j \alpha$, hence on $\nu$.
Therefore, the linear functional on $V^*$ given by $f \mapsto f(\nu)$ is $\geq 0$ on a neighborhood of $f_0$ and vanishes at $f_0$, so it is zero; this is the same as saying that $\nu = 0$, which contradicts $\nu > 0$.
\end{proof}

Note that a vertical hyperplane intersects the axis in two antipodal points if $W$ is finite, and in exactly one point if $W$ is infinite.
The following proposition clarifies the geometry of the intersection points, extending known results in the finite and affine cases.

\begin{proposition}\label{prop:axis-crossings}
For every point $[f]$ of the axis, exactly $n$ reflection hyperplanes meet the oriented arc from $[f]$, included, to $[wf]$, excluded.
\end{proposition}

\begin{proof}
The finite and affine cases are well known \cite{steinberg1959finite, mccammond2015dual, paolini2021proof}, so assume that $W$ is infinite non-affine.
Then $w$ acts on the axis as a translation by $\log \lambda$.
Therefore, for every vertical reflection $r$, exactly one conjugate $\varphi^k(r)$ fixes a point of the oriented arc from $[f]$ to $[wf]$.
The number of reflection hyperplanes that meet this arc is the number of $\varphi$-orbits of vertical reflections, which does not depend on $f$; so we can assume that $f$ lies in no reflection hyperplane.
Then, the reflection hyperplanes that meet the arc are those that separate $f$ from $wf$.
By \cite[Proposition~5.5.7 and Corollary~5.6.6]{krammer2009conjugacy}, their number is $\lim_{m\to\infty}\ell_S(w^m)/m$, which is $n$ by \cref{speyer}.
\end{proof}

\begin{remark}
If $W$ is finite or affine, the points of the axis that lie on reflection hyperplanes are equally spaced \cite{steinberg1959finite, mccammond2015dual, paolini2021proof}.
This fails in general, already in rank three.
\end{remark}

In the three geometries, the two kinds of reflections look as follows.
If $W$ is finite, every reflection is vertical, because every hyperplane of $V^*$ contains a line of the Coxeter plane.
If $W$ is affine, a reflection is vertical if and only if its reflection hyperplane is not parallel to the axis.
If $W$ is infinite and not affine, the type of a reflection $r_\alpha$ depends on the sign of the endpoint values $f_\pm(\alpha)$, as we now show.

\begin{lemma}\label{lem:endpoint-signs}
Let $W$ be infinite and not affine, and let $\alpha$ be a root.
\begin{enumerate}
\item The endpoint values $f_+(\alpha)$ and $f_-(\alpha)$ are nonzero; that is, the reflection hyperplane of $\alpha$ contains neither endpoint of the axis.
\item The root $\alpha$ is vertical if $f_+(\alpha)$ and $f_-(\alpha)$ have opposite signs, and horizontal if they have the same sign.
\item The reflection $r_\alpha$ commutes with no power $w^k$ with $k\neq0$; equivalently, the reflections $\varphi^k(r_\alpha)$ with $k\in\Z$ are pairwise distinct.
\end{enumerate}
\end{lemma}

\begin{proof}
If both endpoint values of $\alpha$ vanished, the reflection hyperplane of $\alpha$ would contain $\ell$, contradicting \cref{thm:axis-no-hyperplane}.
Suppose that $f_-(\alpha)=0$; replacing $\alpha$ by $-\alpha$, we may assume that $f_+(\alpha)>0$.
We have
\[ f_+(w^k \alpha) = B(\varepsilon_+, w^k \alpha) = B(w^{-k} \varepsilon_+, \alpha) = \lambda^{-k} f_+(\alpha) \]
for all $k\in\Z$, and similarly $f_-(w^k \alpha) = \lambda^k f_-(\alpha) = 0$.
If we set $f = f_+ + f_- \in \mathcal{T}^\circ$, we obtain $f(w^k \alpha) = \lambda^{-k} f_+(\alpha)$.
For $k \geq 0$, these values are between $0$ and $f_+(\alpha)$, and they are pairwise distinct.
So there are infinitely many roots $\beta$ satisfying $0 \leq f(\beta) \leq f_+(\alpha)$, contradicting \cite[Lemma~5.7.1]{krammer2009conjugacy}.
A similar argument rules out $f_+(\alpha) = 0$, so we proved (1).

A point $[af_++bf_-]$ of $\ell$, with $a, b > 0$, lies in the reflection hyperplane of $\alpha$ if and only if $af_+(\alpha)+bf_-(\alpha)=0$.
This can happen if and only if $f_+(\alpha)$ and $f_-(\alpha)$ have opposite signs, proving (2).

For (3), suppose that $r_\alpha$ commutes with $w^k$ for some $k\neq 0$.
Then $w^k\alpha=\pm\alpha$ and $w^{2k}\alpha=\alpha$.
Hence $f_-(\alpha)=f_-(w^{2k}\alpha)=\lambda^{2k}f_-(\alpha)$, so $f_-(\alpha)=0$, which contradicts (1).
\end{proof}

\subsection{Axial chambers}
\label{sec:axial-chambers}

By \cref{thm:axis-no-hyperplane}, all points of the axis except a discrete set lie in the interior of some chamber; in particular, axial chambers exist.
We now show that each axial chamber yields a factorization of $w$, answering \cite[Question~2.3]{paolini2025dual}.
This was already known in the finite, affine, and rank-three cases \cite{steinberg1959finite, mccammond2015dual, paolini2021proof, delucchi2024dual}.

\begin{theorem}\label{thm:axial-factorization}
Let $C$ be an axial chamber.
Then $w$ is the product of the reflections in the walls of $C$, each taken once, in some order.
\end{theorem}

\begin{proof}
Write $C=uC_0$ with $u\in W$, so that the reflections in the walls of $C$ are the elements $usu^{-1}$ with $s\in S$, and let $v=u^{-1}wu$.
It suffices to show that $v$ is the product of the elements of $S$ in some order, because conjugating by $u$ then gives the claim.

Choose a point $[f]$ of the axis with $f\in C$.
By \cref{prop:axis-crossings}, there are exactly $n$ reflection hyperplanes separating $f$ from $wf$.
On the other hand, $wf$ lies in $wC=uvC_0$, so the reflection hyperplanes separating $f$ from $wf$ are those separating $uC_0$ from $uvC_0$, and there are $\ell_S(v)$ of them.
This shows that $\ell_S(v)=n$.

Since $w$ is essential, so is its conjugate $v$, hence $\supp(v) = S$.
A shortest expression of $v$, which has $n$ letters, must contain each element of $S$ exactly once.
\end{proof}

\subsection{The Coxeter gallery}
\label{sec:gallery}

In this subsection, we study the gallery through $C_0$ obtained by repeating the word $s_1s_2\cdots s_n$ in both directions.
Listing first the reflections whose reflection hyperplanes it crosses after $C_0$, then those whose reflection hyperplanes it crosses before $C_0$, gives a total order $\prec$ on vertical reflections which plays the role of the axial orderings of \cite{paolini2021proof, delucchi2024dual} without requiring $C_0$ to be axial.

\begin{definition}\label{def:initial-reflections} For $i=1,\ldots,n$, let
$$t_i:=(s_1\cdots s_{i-1}) s_i (s_1\cdots s_{i-1})^{-1}.$$
We say that the elements of $I:=\{t_1,\ldots,t_n\}$ are the {\em initial reflections}.
\end{definition}

\begin{lemma}\label{support_criterion}
Let $u\in [1,w]$ and $i\in \{1,\ldots,n\}$. Then $t_i\leq u$ if and only if $s_i\not \in\supp(u^{-1}w)$. In particular, $u$ lies in a proper standard parabolic subgroup if and only if $I\cap [1,wu^{-1}] \neq \emptyset$.
\end{lemma}
\begin{proof}
Recall that right complementation is an anti-isomorphism of $[1,w]$. Thus, $t_i\leq u$ if and only if $t_i^{-1}w \geq u^{-1}w$. Since  $t_i^{-1}w = w_{S\setminus\{s_i\}}$, by \Cref{lem:parabolic-interval} the latter inequality is equivalent to $u^{-1}w\in W_{S\setminus \{s_i\}}$. This proves the first claim. For the second claim note that $u$ is in the standard parabolic $W_T$ if and only if $\supp(u)\subseteq T$.
\end{proof}

From now on in this subsection, assume that $W$ is infinite.

\begin{definition}\label{def:gallery}
For every $j\in \mathbb Z$, write $j=kn + i$ for $k\in \mathbb Z$ and $1\leq i \leq n$, and let
$$u_j:=w^ks_1\cdots s_i,\qquad C_j:= u_jC_0,\qquad
t_j:=\varphi^{-k}(t_i).$$
The bi-infinite sequence $(C_j)_{j\in \mathbb Z}$ is the {\em Coxeter gallery}.
\end{definition}

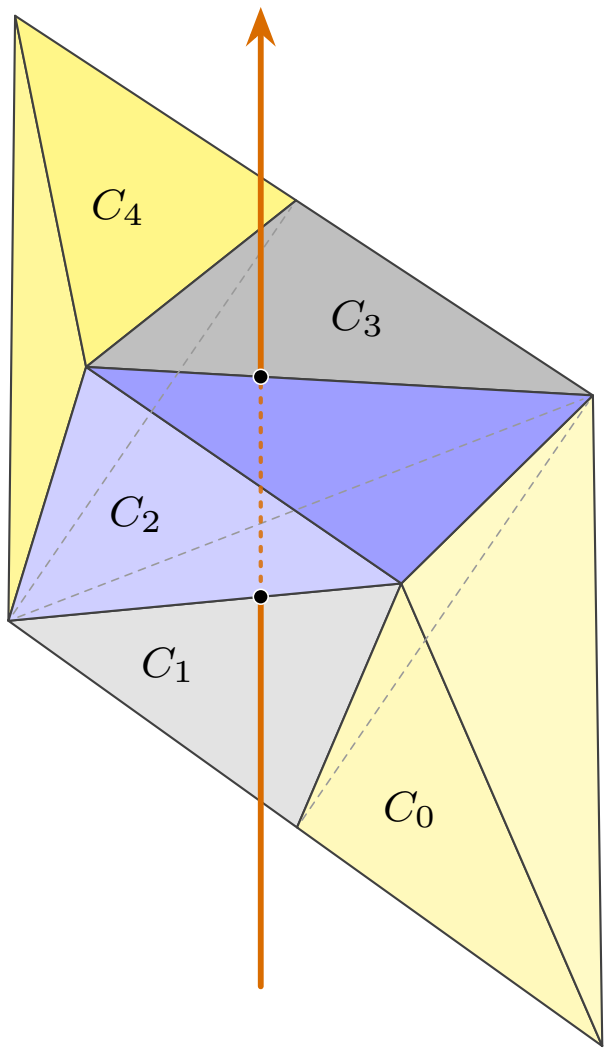
\begin{figure}[t]
\centering
\begin{tikzpicture}[line cap=round,line join=round,baseline=(current bounding box.center)]
\filldraw[fill=yellow!50,draw=black!75,line width=0.4pt] (-1.669,-0.890) -- (-1.155,0.789) -- (-1.625,3.112) -- cycle;
\filldraw[fill=yellow!59,draw=black!75,line width=0.4pt] (-1.155,0.789) -- (0.234,1.891) -- (-1.625,3.112) -- cycle;
\filldraw[fill=black!25,draw=black!75,line width=0.4pt] (-1.155,0.789) -- (0.234,1.891) -- (2.197,0.601) -- cycle;
\filldraw[fill=black!11,draw=black!75,line width=0.4pt] (-1.669,-0.890) -- (0.240,-2.257) -- (0.930,-0.643) -- cycle;
\filldraw[fill=blue!19,draw=black!75,line width=0.4pt] (-1.669,-0.890) -- (-1.155,0.789) -- (0.930,-0.643) -- cycle;
\filldraw[fill=yellow!33,draw=black!75,line width=0.4pt] (2.259,-3.703) -- (0.240,-2.257) -- (0.930,-0.643) -- cycle;
\filldraw[fill=yellow!28,draw=black!75,line width=0.4pt] (2.259,-3.703) -- (0.930,-0.643) -- (2.197,0.601) -- cycle;
\filldraw[fill=blue!38,draw=black!75,line width=0.4pt] (-1.155,0.789) -- (0.930,-0.643) -- (2.197,0.601) -- cycle;
\draw[black!40,line width=0.3pt,dash pattern=on 1.4pt off 1.3pt] (0.273,-2.209) -- (2.165,0.554);
\draw[black!40,line width=0.3pt,dash pattern=on 1.4pt off 1.3pt] (-1.606,-0.866) -- (2.131,0.576);
\draw[black!40,line width=0.3pt,dash pattern=on 1.4pt off 1.3pt] (-1.637,-0.844) -- (0.202,1.845);
\draw[orange!85!black,line width=1.1pt] (0.000,-3.308) -- (0.000,-0.734);
\draw[orange!85!black,line width=1.1pt] (0.000,-0.734) -- (0.000,-0.725);
\draw[orange!85!black,opacity=0.85,line width=0.8pt,dotted] (0.000,-0.725) -- (-0.000,0.718);
\draw[orange!85!black,opacity=0.85,line width=0.8pt,dotted] (-0.000,0.718) -- (0.000,0.727);
\draw[orange!85!black,line width=1.1pt,-{Stealth[length=2.6mm]}] (0.000,0.727) -- (0.000,3.171);
\filldraw[fill=black,draw=white,line width=0.3pt] (0.000,-0.731) circle (1.4pt);
\filldraw[fill=black,draw=white,line width=0.3pt] (-0.000,0.724) circle (1.4pt);
\node[font=\scriptsize,inner sep=0.5pt] at (0.989,-2.139) {$C_{0}$};
\node[font=\scriptsize,inner sep=0.5pt] at (-0.612,-1.182) {$C_{1}$};
\node[font=\scriptsize,inner sep=0.5pt] at (-0.824,-0.189) {$C_{2}$};
\node[font=\scriptsize,inner sep=0.5pt] at (0.641,1.110) {$C_{3}$};
\node[font=\scriptsize,inner sep=0.5pt] at (-0.943,1.843) {$C_{4}$};
\end{tikzpicture}
\caption{A Coxeter gallery of the affine group $\widetilde C_3$.
The axis misses the closures of $C_0$ and $C_4 = wC_0$ (yellow); it meets the interior of the axial chamber $C_2$ (blue) between the two marked points; it meets the boundaries of $C_1$ and $C_3$ (gray) in the same two marked points.}
\label{fig:gallery}
\end{figure}

\Cref{fig:gallery} shows the chambers $C_0,\dots,C_4$ in an affine example of rank four, in which the axis misses the closure of $C_0$.%

\begin{lemma} \label{gallerywalls}
For every $j\in \mathbb Z$, the following hold.
\begin{enumerate}
\renewcommand{\labelenumi}{{(\theenumi)}}
\item \label{g1} The wall between $C_{j-1}$ and $C_j$ is the fixed space $\Fix(t_j)$.
\item \label{g2} The Coxeter element $w$ has a reduced expression using every reflection in $S_{C_j}$ exactly once, in an order that starts with $t_{j+1}$ and ends with~$t_j$.
\end{enumerate}
\end{lemma}
\begin{proof}
Item \eqref{g1} is straightforward from the discussion in \Cref{sec:roots-chambers}.
For item \eqref{g2}, write $j=kn+i$ as in the definition of the Coxeter gallery, and consider
\begin{align*}
w =u_j (u_j^{-1} w u_j) u_j^{-1} & = u_j(s_{i}\cdots s_1 w s_1 \cdots s_{i})u_j^{-1} \\ &= u_j (s_{i+1}\cdots s_n s_1\cdots s_{i})u_j^{-1} \\ &=
(u_js_{i+1}u_j^{-1}) \cdots (u_j s_nu_j^{-1})(u_j s_1u_j^{-1})\cdots (u_js_{i}u_j^{-1}).
\end{align*}
This is an expression of $w$ using every reflection of $S_{C_j}=u_j S u_j^{-1}$ exactly once, starting with $u_js_{i+1}u_j^{-1}=t_{j+1}$ (with $u_js_1u_j^{-1}=t_{j+1}$ if $i=n$) and ending with $(u_js_{i}u_j^{-1})=t_j$.
\end{proof}

\begin{lemma}\label{lem:vertical}
The reflections $t_j$, with $j\in\Z$, are pairwise distinct, and they are exactly the vertical reflections.
In other words, the Coxeter gallery crosses every vertical hyperplane exactly once, and no horizontal hyperplane.
\end{lemma}

\begin{proof}
For $k\ge1$, the chambers $C_{-kn},\dots,C_{kn}$ are the images under $w^{-k}$ of the gallery of the word $(s_1\cdots s_n)^{2k}$, which is $S$-reduced by \cref{speyer}.
So the reflection hyperplanes $\Fix(t_j)$ with $-kn<j\le kn$ are exactly the hyperplanes separating $w^{-k}C_0 = C_{-kn}$ and $w^k C_0 = C_{kn}$, and they are all distinct.
For $k \to \infty$, we get that all reflections $t_j$ are pairwise distinct.

Fix an axial chamber $C$, and let $r$ be any reflection such that the conjugates $\varphi^h(r)$ are pairwise distinct for $h \in \Z$.
Since only finitely many reflection hyperplanes separate $C_0$ from $C$, for sufficiently large $k$ we must have that $\Fix(r)$ separates neither $w^{-k} C_0$ from $w^{-k} C$ nor $w^k C_0$ from $w^k C$.
So $\Fix(r)$ separates $w^{-k} C_0$ from $w^k C_0$ if and only if it separates $w^{-k} C$ from $w^k C$.
This observation applies to all reflections $t_j$ and to all vertical reflections.

By the previous two paragraphs, each hyperplane $\Fix(t_j)$ separates $w^{-k} C$ from $w^k C$ for sufficiently large $k$, so $t_j$ is vertical.
Conversely, if $r$ is a vertical reflection, then $\Fix(r)$ separates $w^{-k} C$ from $w^k C$ for sufficiently large $k$. Therefore it separates $w^{-k} C_0$ from $w^k C_0$ for sufficiently large $k$. By the first paragraph, $r = t_j$ for some $j$.
\end{proof}

\def\Rpos{R^{\textrm{pos}}}
\def\Rneg{R^{\textrm{neg}}}
\newcommand{\first}[1]{\operatorname{first}(#1)}
\newcommand{\last}[1]{\operatorname{last}(#1)}

We now introduce a total order $\prec$ on vertical reflections
that plays the role of the axial orderings of
\cite{paolini2021proof, delucchi2024dual}.

\begin{definition}\label{Rposneg}
Define positive and negative vertical reflections as
$$\Rpos:=\{t_j \mid j\geq 1\},\qquad
\Rneg:=\{t_j \mid j\leq 0\}.$$
On each of these sets, define $t_i\prec t_j$ if and only if $i<j$.
Extend this to a total order on the set of all vertical reflections $\Rpos\uplus\Rneg$ by imposing $r\prec r'$ whenever $r\in \Rpos$ and $r'\in \Rneg$.
\end{definition}

We end this section with a useful lemma on horizontal roots that we prove using the Coxeter gallery.

\begin{lemma}\label{lem:horizontal}
Let $\beta$ be a positive horizontal root.
\begin{enumerate}
\item The root $\beta$ is positive on every chamber of the Coxeter gallery; in particular, $w^k\beta>0$ for every $k\in\Z$.
\item The root $\beta$ is positive on every point of the axis $\ell$.
\item If $W$ is not affine, then $f_+(\beta)>0$ and $f_-(\beta)>0$.
\end{enumerate}
\end{lemma}

\begin{proof}
By \cref{gallerywalls}(1), for every $j\in\Z$ the only wall separating $C_{j-1}$ from $C_j$ is that of $t_j$, which is a vertical reflection by \cref{lem:vertical}.
Thus, $\Fix(r_\beta)$ does not separate any two chambers of the Coxeter gallery, hence all of them lie on the same side of it as $C_0$, on which $\beta$ is positive. In particular, for every $k\in\Z$ the root $\beta$ is positive on $C_{-kn}=w^{-k}C_0$, that is, $w^k\beta>0$.

For~(2), suppose first that $W$ is affine.
Some positive power $w^m$ is a translation in the positive direction of the Coxeter axis $\ell$ \cite[Lemma~3.28]{paolini2021proof}.
Let $p\in C_0$ and let $b$ be the barycenter of the points $p,wp,\ldots,w^{m-1}p$, which belong to chambers of the Coxeter gallery.
Then
\[
  wb-b = \textstyle\frac1m (w^mp-p)
\]
is the translation vector of $w$ along $\ell$, hence $b \in \ell$.
By part~(1), we have that $\beta$ is positive at $b$, hence on all of $\ell$ because $\beta$ is horizontal.

Suppose now that $W$ is not affine.
For~(3), fix an axial chamber $C$ (\cref{sec:axial-chambers}).
The reflection hyperplanes of the roots $w^j\beta$, with $j\in\Z$, are pairwise distinct by \cref{lem:endpoint-signs}(3), and only finitely many reflection hyperplanes separate $C_0$ from $C$ (\cref{sec:roots-chambers}).
So there is $m\in\Z$ such that the reflection hyperplane of $w^{-m}\beta$ does not separate $C_0$ from $C$, that is, the reflection hyperplane of $\beta$ does not separate $w^mC_0$ from $w^mC$.
By~(1), $\beta$ is positive on $w^mC_0$, and hence on $w^mC$, which is axial because $w$ preserves the axis.
Therefore $\beta$ is positive at a point $[af_++bf_-]$ of the axis, with $a,b>0$; that is, $af_+(\beta)+bf_-(\beta)>0$.
Since $f_+(\beta)$ and $f_-(\beta)$ are nonzero and have the same sign by \cref{lem:endpoint-signs}(1) and~(2), both are positive.

For~(2), notice that every point of the Coxeter axis is of the form $[af_++bf_-]$ for positive $a,b$. By~(3) we have that $f_+(\beta)$ and $f_-(\beta)$ are both positive, and the value of $\beta$ on such a point is $af_+(\beta)+bf_-(\beta)>0$.
\end{proof}

\section{Rank-three geometry}
\label{sec:rank3}

In this section, we prove some geometric results on reduced reflection factorizations of Coxeter elements in rank three, and then apply them to obtain useful information in the general case.

\subsection{The axial order}
\label{sec:axial-order}

Throughout this subsection and the next one, let $(W,S)$ be an irreducible Coxeter system of rank three, with $S=\{s_1,s_2,s_3\}$ and Coxeter element $w=s_1s_2s_3$.

The axis of $w$ is a line in the sphere, the Euclidean plane, or the hyperbolic plane.
Let $P\subseteq V^*$ be the plane that it spans: this is the Coxeter plane if $W$ is finite, and $\Span(f_+,f_-)$ if $W$ is infinite and not affine.
We can regard the projective line $\tilde\ell := \mathbb{P}P$ as an extended axis (with the same orientation as $\ell$); every reflection hyperplane intersects $\tilde\ell$ in exactly one point (\cref{thm:axis-no-hyperplane}).
If the fundamental chamber $C_0$ is axial, it intersects $\ell$ in a non-empty open line segment; otherwise, the simple reflections $s_1$ and $s_3$ commute, and the closure $\bar C_0$ intersects $\ell$ in exactly one point (see \cref{fig:axes}).
Either way, the axis leaves $\bar C_0$ at a single point, which we call the \emph{cut point}.
For $f\in P \setminus \{0\}$, we also write $[f]$ for the point $\R f$ of $\tilde\ell$.

\begin{figure}[t]
\centering
\input{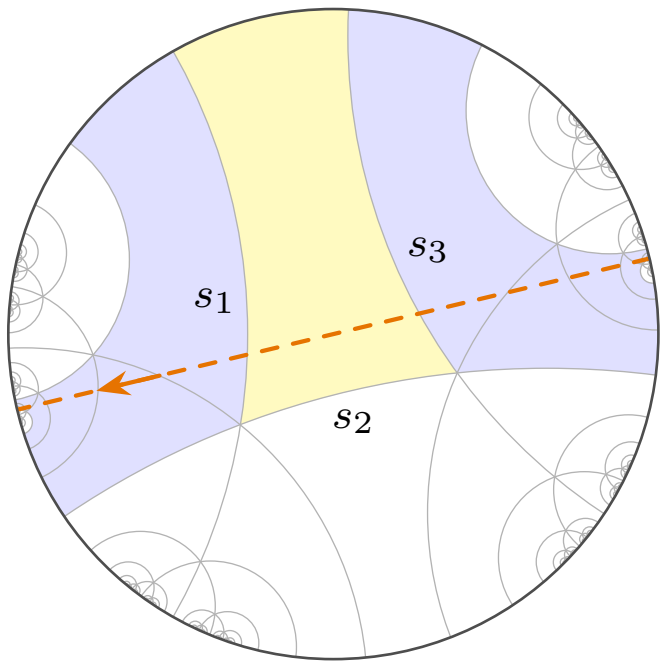}
\caption{The axis (dashed) of $w=s_1s_2s_3$ for a representation of the triangle group $(\infty,3,3)$ with $B(\alpha_1,\alpha_3)=-3/2$.
This representation occurs as that of a subgroup $W_u$ of a Coxeter group of rank four.
The reflection hyperplanes of $s_1$ and $s_3$ are ultraparallel, the axial chamber $C_0$ is yellow, and the other axial chambers are blue.}
\label{fig:ultraparallel}
\end{figure}

The same picture holds for every representation of $W$ by a root basis spanned by its simple roots \cite[Definition~1.2.1]{krammer2009conjugacy}, in which $B(\alpha_s, \alpha_t)$ can be $<-1$ when $m(s,t) = \infty$; if it is, then $B$ has signature $(2,1)$, the two reflection hyperplanes are ultraparallel in the hyperbolic plane, and the chambers still tile this plane \cite[Proposition~4.6.1]{krammer2009conjugacy} (\cref{fig:ultraparallel}).
Nevertheless, our proofs outside of the present subsection will not rely on this.

The following definition extends the definition of axial orders of \cite{paolini2021proof, delucchi2024dual, paolini2025dual} in rank three to the case where $C_0$ is not necessarily axial.

\begin{definition}\label{def:axial-order}
Traverse the extended axis once, starting from the cut point and going in the direction of~$w$.
We say that a reflection $r$ precedes a reflection $r'$ in the axial order (or $\alpha_r$ precedes $\alpha_{r'}$) if $\Fix(r)$ is met before $\Fix(r')$.
A~reflection hyperplane through the cut point is met at the start if and only if it separates $C_0$ from the points in the positive direction of the axis.
\end{definition}

We now show that the alternating bilinear form $\omega$ gives exactly the axial order, with one exception when $s_1$ and $s_3$ commute.
Write $\alpha_i=\alpha_{s_i}$ and $\omega_{ij}=\omega(\alpha_i,\alpha_j)$.
For $i<j$, \cref{lem:euler}(2), applied to the factorization $w=s_1s_2s_3$, gives $\omega_{ij}=-2B(\alpha_i,\alpha_j)\ge0$, with equality exactly when $s_i$ and $s_j$ commute.
Since $W$ is irreducible, we have $\omega \neq 0$; and since the rank of an alternating form is even, the rank of $\omega$ is $2$.
The radical of $\omega$ is the line spanned by
\[
  \zeta=\omega_{23}\,\alpha_1-\omega_{13}\,\alpha_2+\omega_{12}\,\alpha_3.
\]
The covector $f_1=\omega(\alpha_1,\cdot)$ vanishes on $\zeta$ and takes the values $f_1(\alpha_1) = 0$, $f_1(\alpha_2) = \omega_{12}$, and $f_1(\alpha_3) = \omega_{13}$; so it is an element of $\overline{C_0} \setminus\{0\}$, and its stabilizer is generated by $s_1$ and by the simple reflection that commutes with $s_1$ (if any).
The stabilizer is finite, so $f_1 \in \mathcal T^\circ$.

\begin{lemma}\label{lem:cut-point}
\leavevmode
\begin{enumerate}
\item The plane $P$ consists of the covectors that vanish on $\zeta$.
\item The cut point is $[f_1]$; there, the axis crosses $\Fix(s_1)$ in the direction that leaves the side containing $C_0$.
\item If $s_1$ and $s_3$ do not commute, then $C_0$ is axial.
If they commute, then the axis meets $\overline{C_0}$ only at $[f_1]$, the vertex on the walls of $s_1$ and $s_3$, where it passes from $s_3C_0$ to $s_1C_0$.
\end{enumerate}
\end{lemma}

\begin{proof}
Since $\zeta$ belongs to the radical of $\omega$, we have $E(\zeta,\cdot)=E(\cdot,\zeta)$;
additionally, $E(w\zeta,\cdot)=-E(\zeta,\cdot)$ by \cref{lem:euler}(1).
Therefore, we have $E(w\zeta + \zeta, \cdot) = 0$, hence $w\zeta + \zeta = 0$ because $E$ is nondegenerate.

Let $[f]$ be a point on the axis. Then $g = f + wf$ also yields a point $[g]$ on the axis.
Additionally, we have that $g(\zeta) = f(\zeta) + f(w^{-1} \zeta) = 0$.
Now, the covectors $g$ and $wg$ span the plane $P$ and they both vanish on $\zeta$.
Point (1) follows.

In particular, $[f_1]$ is precisely the intersection point between the axis and $\Fix(s_1)$.
Note that $w^{-1}\alpha_1=-s_3s_2\alpha_1 < 0$ and therefore $(wf_1)(\alpha_1)=f_1(w^{-1}\alpha_1) \leq 0$ because $f_1 \in \overline{C_0}$.
In addition, the point $[wf_1]$ is not on $\Fix(s_1)$, and so we have the strict inequality $(wf_1)(\alpha_1) < 0$.
This means that $wf_1$ and $C_0$ lie on opposite sides of $\Fix(s_1)$, proving (2).

For point (3), if $s_1$ and $s_3$ do not commute, then $\omega_{13}>0$, and $\zeta$ has coefficients of both signs, because also at least one of $\omega_{12}$ and $\omega_{23}$ is strictly positive; so $P$ meets $C_0$ by~(1).
If they commute, then $\zeta=\omega_{23}\alpha_1+\omega_{12}\alpha_3$.
So $P = \{ f\in V^* \mid \omega_{23}f(\alpha_1) + \omega_{12}f(\alpha_3) = 0\}$, and $P\cap\overline{C_0}=\R_{\ge0}f_1$ because $\omega_{23},\omega_{12}>0$.
Therefore the axis meets $\overline{C_0}$ only at $[f_1]$, and, by~(2), near $[f_1]$ it runs from $s_3C_0$, where $f(\alpha_1)>0>f(\alpha_3)$, to $s_1C_0$, where $f(\alpha_1)<0<f(\alpha_3)$.
\end{proof}

A reflection hyperplane $\Fix(r_\alpha)$ intersects the extended axis at $[\omega(\alpha,\cdot)]$: indeed, the covector $\omega(\alpha,\cdot)$ lies in $P$ by \cref{lem:cut-point}(1), vanishes on $\alpha$, and is nonzero, as otherwise $\alpha$ would lie in $\R\zeta$ and its reflection hyperplane would contain $P$.

The reflections fixing $f_1$ are $s_1$ and at most one of $s_2$ and~$s_3$ (when one of these commutes with $s_1$).
The reflection $s_1$ always occurs at the start of the axial order by \cref{lem:cut-point}(2).
If $s_2$ commutes with $s_1$, then $s_2$ also occurs at the start of the axial order by \cref{lem:cut-point}(3).
On the other hand, if $s_3$ commutes with $s_1$ as in \cref{fig:axes}, then $s_3$ occurs at the end of the axial order.

\begin{theorem}\label{thm:axial-order}
Let $r$ and $r'$ be reflections, with positive roots $\alpha$ and $\alpha'$.
\begin{enumerate}
\item The reflection hyperplanes of $r$ and $r'$ intersect the extended axis at the same point if and only if $\omega(\alpha,\alpha')=0$.
\item Otherwise, one of $r$ and $r'$ precedes the other in the axial order, and $\omega(\alpha,\alpha')>0$ if and only if $r$ precedes $r'$.
\item Hence $r$ precedes $r'$ if and only if $\omega(\alpha,\alpha')>0$, unless $s_1$ and $s_3$ commute and $\{r,r'\}=\{s_1,s_3\}$; in that case, $s_1$ precedes $s_3$, and $\omega(\alpha_1,\alpha_3)=0$.
\end{enumerate}
\end{theorem}

\begin{proof}
If $\Fix(r)$ and $\Fix(r')$ intersect the extended axis at the same point, then $\omega(\alpha,\cdot)$ is a multiple of $\omega(\alpha',\cdot)$, so $\omega(\alpha, \alpha')$ is a multiple of $\omega(\alpha', \alpha') = 0$.
Conversely, if $\omega(\alpha, \alpha') = 0$, then the point $[\omega(\alpha,\cdot)]$, where $\Fix(r)$ intersects the extended axis, also lies on $\Fix(r')$.
This proves (1).

As the cut point is $[f_1]$, the hyperplane $\Fix(r)$ passes through it if and only if $f_1(\alpha)=0$; otherwise $f_1(\alpha)>0$, as $f_1\in\overline{C_0}$.
By (1), $\Fix(r)$ and $\Fix(r')$ intersect the extended axis at different points, so one of $r$ and $r'$ precedes the other; up to exchanging $r$ and $r'$, assume that $\Fix(r')$ does not pass through the cut point, i.e., $f_1(\alpha')>0$.
Then $\Fix(r')$ is met at $[g]\ne[f_1]$, where $g=\omega(\alpha',\cdot)$.

Right after the cut point, the traversal passes through the points $[f_1+tg]$ with $t>0$, by \cref{lem:cut-point}(2), because $(f_1+tg)(\alpha_1)=t\,\omega(\alpha',\alpha_1)=-tf_1(\alpha') < 0$;
the traversal then approaches $\Fix(r')$ for $t \to \infty$.
On this arc, we have $(f_1+tg)(\alpha)=f_1(\alpha)-t\,\omega(\alpha,\alpha')$.
Hence, if $f_1(\alpha)>0$, then $\Fix(r)$ is met on this arc exactly when $\omega(\alpha,\alpha')>0$.
If $f_1(\alpha)=0$, then $\Fix(r)$ separates $C_0$ from the points $[f_1+tg]$ with $t>0$ exactly when $\omega(\alpha,\alpha')>0$.
This proves~(2).
Point (3) follows immediately.
\end{proof}

\begin{corollary}\label{cor:B-signs}
Let $r$ and $r'$ be reflections occurring in a reduced reflection factorization of $w$, with $r$ before $r'$.
If $B(\alpha_r,\alpha_{r'})<0$, then $r$ precedes $r'$ in the axial order; if $B(\alpha_r,\alpha_{r'})>0$, then $r'$ precedes $r$; and if $B(\alpha_r,\alpha_{r'})=0$, then their reflection hyperplanes intersect the extended axis at the same point.
\end{corollary}

\begin{proof}
By \cref{lem:euler}(2), we have $\omega(\alpha_r,\alpha_{r'})=-2B(\alpha_r,\alpha_{r'})$, so the claims follow from \cref{thm:axial-order}.
\end{proof}

Geometrically, $B(\alpha_r,\alpha_{r'})\le0$ means that $\alpha_r$ and $\alpha_{r'}$ are the canonical simple roots of the dihedral subgroup $\langle r,r'\rangle$, so that $\Fix(r)$ and $\Fix(r')$ are walls of the chamber of $\langle r,r'\rangle$ containing $C_0$.
So \cref{cor:B-signs} says that a reduced reflection factorization of a rank-two element of $[1,w]$ is canonical exactly when its factors come in the axial order or commute; see also \cite[Theorem~4.15]{delucchi2024dual}.

\begin{remark}[The axial order and the order $\prec$]\label{rem:rank3}
Let $W$ be infinite.
Traversing the extended axis from the cut point, one meets first the vertical reflection hyperplanes from $\Rpos$, then the horizontal reflection hyperplanes, and finally the vertical reflection hyperplanes from $\Rneg$; and $\prec$ refines the axial order on vertical reflections.
See also \cite[Remark~4.8]{delucchi2024dual}.
\end{remark}

\subsection{Reduced factorizations}
\label{sec:three-letters}

In this subsection, we study reduced reflection factorizations $w=r_1r_2r_3$ through the signs of the values $B(\beta_i,\beta_j)$, where $\beta_i=\alpha_{r_i}$.
By \cref{cor:B-signs}, these signs give the relative positions of the points where the three reflection hyperplanes intersect the extended axis, and this picture guides the results below.
Their proofs, however, are algebraic, so that they also apply in \cref{sec:rank3-subgroups}. They use $\omega$ through the following lemma, which is the algebraic counterpart of the transitivity of the axial order.

\begin{lemma}\label{lem:length-three}
Let $\xi,\xi',\xi''\ge0$ be three vectors in $V$ with $\omega(\xi,\xi')>0$ and $\omega(\xi',\xi'')>0$.
Then $\omega(\xi,\xi'')\ge0$.
\end{lemma}

\begin{proof}
In the plane $V/\R\zeta$, the alternating form $\omega$ is nondegenerate, so it is a nonzero multiple of the determinant (with respect to any fixed basis).
Since $\omega(\xi, \xi') \neq 0$, the (projections of the) vectors $\xi$ and $\xi'$ form a basis of $V/\R\zeta$, and Cramer's rule allows us to write $\xi''$ in this basis:
$\omega(\xi, \xi') \xi'' = \omega(\xi'', \xi') \xi + \omega(\xi, \xi'') \xi'$, which can be rewritten as
$\omega(\xi,\xi'')\,\xi'=\omega(\xi',\xi'')\,\xi+\omega(\xi,\xi')\,\xi''$.
Applying $f_1$, which vanishes on $\zeta$, we get
\[
  \omega(\xi,\xi'')\,f_1(\xi')=\omega(\xi,\xi')\,f_1(\xi'')+\omega(\xi',\xi'')\,f_1(\xi).
\]
Both terms on the right are nonnegative.
If $f_1(\xi')=0$, then both vanish, so $f_1(\xi) = f_1(\xi'')=0$;
this means that $\xi,\xi',\xi''$ all lie in the kernel of $f_1$, which is spanned by $\alpha_1$ and $\zeta$, so $\omega(\xi,\xi')= \omega(\xi', \xi'') = 0$, a contradiction.
So $f_1(\xi')>0$, and $\omega(\xi,\xi'')\ge0$.
\end{proof}

\begin{corollary}\label{cor:sign-cycles}
Let $w=r_1r_2r_3$ be a reduced reflection factorization with positive roots $\beta_1, \beta_2, \beta_3$.
Suppose that $\omega(\beta_i,\beta_j)>0$ and $\omega(\beta_j,\beta_k)>0$ for some permutation $i, j, k$ of the indices $1,2,3$.
Then, $\omega(\beta_i,\beta_k)\ge0$.
\end{corollary}

\begin{proof}
    By \cref{lem:length-three}, we have $\omega(\beta_i,\beta_k)\ge0$.
\end{proof}

Geometrically, \cref{cor:sign-cycles} is the transitivity of the axial order.
By \cref{thm:axial-order}(3), the equality case $\omega(\beta_i, \beta_k) = 0$ corresponds to $r_i = s_1$ and $r_k = s_3$ commuting and fixing the cut point $[f_1]$; here $s_1$ occurs at the beginning of the axial order and $s_3$ occurs at the end.
The three factors are then the reflections in the walls of one of the four chambers at the vertex $[f_1]$.
This chamber is $C_0$ or $s_1s_3C_0$ if $j=2$, $s_1C_0$ if $j=1$, and $s_3C_0$ if $j=3$; the last two are the axial chambers at $[f_1]$.

\begin{lemma}\label{lem:separating-hyperplanes}
Let $w=r_1r_2r_3$ be a reduced reflection factorization with positive roots $\beta_1, \beta_2, \beta_3$.
\begin{enumerate}
\item At least one of $r_1\beta_2$ and $r_3\beta_2$ is positive.
\item If $B(\beta_1,\beta_2)<0$, then $r_3\beta_1$ is positive; symmetrically, if $B(\beta_2,\beta_3)<0$, then $r_1\beta_3$ is positive.
\end{enumerate}
\end{lemma}

\begin{proof}
Suppose by contradiction that $r_1\beta_2$ and $r_3\beta_2$ are both negative.
Then the reflection $t=r_1r_2r_1$ has the positive root $\gamma=-r_1\beta_2$, whereas $w^{-1}\gamma=-r_3r_2\beta_2=r_3\beta_2$ is negative.
As each $s_j$ maps every positive root other than $\alpha_j$ to a positive root, the first negative root among $s_1\gamma$, $s_2s_1\gamma$, and $s_3s_2s_1\gamma=w^{-1}\gamma$ is obtained by applying some $s_j$ to $\alpha_j$.
So $\gamma$ is either $\alpha_1$, $s_1\alpha_2$, or $s_1s_2\alpha_3$; then $t$ is either $s_1$, $s_1s_2s_1$, or $s_1s_2s_3s_2s_1$, and $r_1r_3=tw$ is either $s_2s_3$, $s_1s_3$, or $s_1s_2$, respectively.
Since $r_1r_3$ is a reduced reflection factorization of $tw$, the reflection $r_1$ lies in the standard parabolic subgroup generated by these two simple reflections.
Let $\alpha_i$ be the third simple root.
Each generator of this subgroup changes a vector only by a multiple of its own simple root, so the elements of the subgroup do not change the coefficient of $\alpha_i$.
This coefficient is $1$ in $\gamma$, hence also in $r_1\gamma=-\beta_2$, which contradicts the positivity of $\beta_2$.
This proves~(1).

To prove (2), write $b_{ij}=B(\beta_i,\beta_j)$ and suppose that $b_{12}<0$.
By~(1), applied to the reduced reflection factorization $w=(r_1r_2r_1)r_1r_3$, at least one of $(r_1r_2r_1)\beta_1$ and $r_3\beta_1$ is positive.
Since $b_{12}\le -\frac12$ by \cref{cor:pairings}, the root $(r_1r_2r_1)\beta_1=(1-4b_{12}^2)\beta_1+2b_{12}\beta_2$ is negative.
Therefore $r_3\beta_1$ is positive.
The second part of (2) follows by applying the first part to the reduced reflection factorization $w^{-1}=r_3r_2r_1$ of the Coxeter element $w^{-1}=s_3s_2s_1$.
\end{proof}

\begin{figure}[t]
\centering
\input{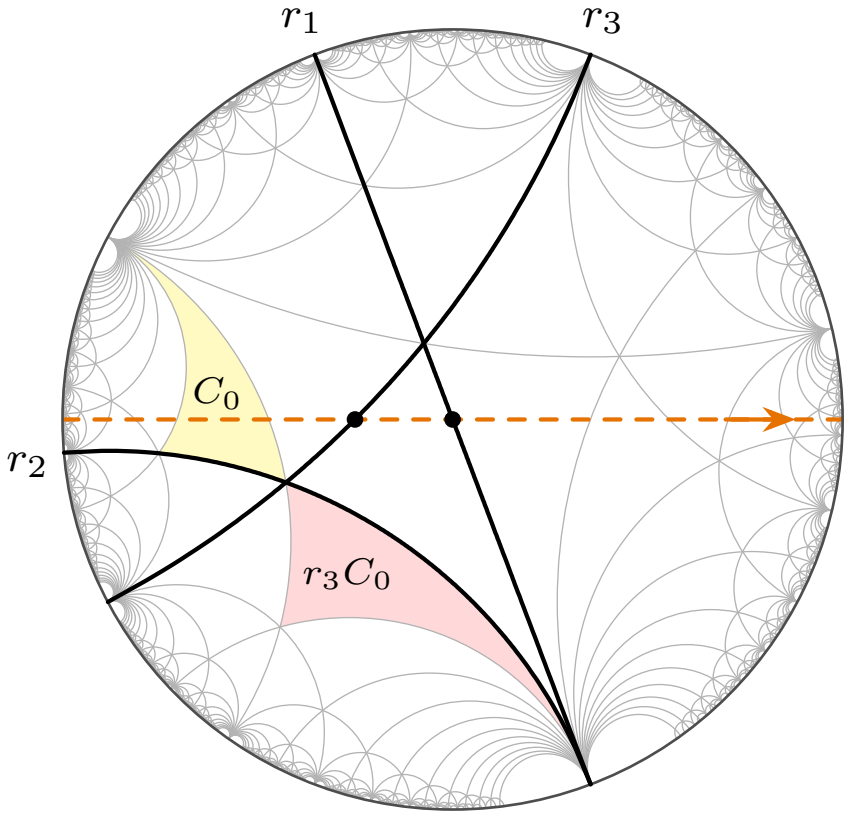}
\caption{The two items of \cref{lem:separating-hyperplanes} for the triangle group $(\infty,3,3)$.
The axis is dashed; the reflection hyperplanes of the factors are black; the fundamental chamber $C_0$ is yellow, and the chambers $r_iC_0$ are red.
Left: $\Fix(r_2)$ separates $C_0$ from $r_1C_0$ but not from $r_3C_0$.
Right: $r_1$ precedes $r_2$ in the axial order, and $\Fix(r_1)$ does not separate $C_0$ from $r_3C_0$.}
\label{fig:separating-hyperplanes}
\end{figure}

In the geometric picture, item (1) of \cref{lem:separating-hyperplanes} says that $\Fix(r_2)$ separates $C_0$ from at most one of $r_1C_0$ and $r_3C_0$;
item (2) says that, if $r_1$ precedes $r_2$ in the axial order, then $\Fix(r_1)$ does not separate $C_0$ from $r_3 C_0$.
See \cref{fig:separating-hyperplanes}.

\begin{corollary}\label{cor:triples}
Let $w=r_1r_2r_3$ be a reduced reflection factorization with positive roots $\beta_1, \beta_2, \beta_3$.
\begin{enumerate}
\item If $B(\beta_1,\beta_2)>0$ and $B(\beta_2,\beta_3)>0$, then $\beta_2>\beta_1$ or $\beta_2>\beta_3$.
\item If $B(\beta_1,\beta_2)<0$ and $B(\beta_1,\beta_3)>0$, then $\beta_1>\beta_3$; symmetrically, if $B(\beta_2,\beta_3)<0$ and $B(\beta_1,\beta_3)>0$, then $\beta_3>\beta_1$.
\end{enumerate}
\end{corollary}%

\begin{proof}
For $i\neq j$, if $B(\beta_i,\beta_j)>0$ and $r_j\beta_i>0$, then $\beta_i>\beta_j$: indeed, $2B(\beta_i,\beta_j)\ge1$ by \cref{cor:pairings}, so $\beta_i-\beta_j=r_j\beta_i+(2B(\beta_i,\beta_j)-1)\beta_j>0$.
So items (1) and (2) follow from the corresponding items of \cref{lem:separating-hyperplanes}.
\end{proof}%

Geometrically, the hypotheses of the previous corollary can be stated in terms of the axial order: in item (1) the reflections are in the axial order $r_3, r_2, r_1$; in item (2), they are in the axial order $r_3, r_1, r_2$ (respectively $r_2, r_3, r_1$).
As for the conclusions, $\beta_i>\beta_j$ means that every point of $C_0$ is closer to $\Fix(r_j)$ than to $\Fix(r_i)$.
Again, see \cref{fig:separating-hyperplanes}.

\subsection{Reflection subgroups of rank three}
\label{sec:rank3-subgroups}

Now let $(W,S)$ be any Coxeter system, with $w=s_1s_2\cdots s_n$.
In a reduced reflection factorization of $w$, any three reflections form a reduced reflection factorization of an element $u\in[1,w]$ with $\ell_R(u)=3$, to which the following applies.

\begin{proposition}\label{prop:rank3-transfer}
Let $u=r_1r_2r_3$ be a reduced reflection factorization of an element $u\in[1,w]$ in which no factor commutes with both of the other two.
Then $W_u$ is an irreducible Coxeter group of rank three, with simple roots $\Delta_u$ and Coxeter element~$u$, and the results of \cref{sec:three-letters} hold for $u=r_1r_2r_3$.
\end{proposition}

\begin{proof}
By (D1) and \cref{thm:canonical}, the reflection subgroup $W_u$ is a Coxeter group with simple roots $\Delta_u$ and Coxeter element~$u$, and its positive roots are its roots that are positive in $W$.
Let $u=s_1' s_2' s_3'$ be a reduced factorization of $u$ into simple reflections of $W_u$.
By the transitivity of the Hurwitz action, every reduced reflection factorization of $u$ is obtained from the factorization $u=s_1' s_2' s_3'$ with Hurwitz moves.
If $W_u$ is reducible, then one of the simple reflections $s_i'$ commutes with both of the other two, so every reduced reflection factorization of $u$ includes $s_i'$ and two reflections that commute with $s_i'$; this is not true for $u=r_1 r_2 r_3$, and so $W_u$ is irreducible.

By (D2), the values of $B$ on $\Delta_u$ can be smaller than $-1$, so the representation of $W_u$ on the span of $\Delta_u$ need not be its geometric representation (see \cref{fig:ultraparallel}).
However, the proofs in \cref{sec:three-letters} are algebraic, and they go through for this representation, with the restrictions of $B$ and $\omega$.
Since $\Delta_u$ consists of positive roots, a nonnegative combination of $\Delta_u$ is $\ge0$ in $V$, so the comparisons of roots in \cref{sec:three-letters} also hold in~$V$.
\end{proof}

We end with two results about reduced reflection factorizations of $w$.

\begin{lemma}\label{lem:negative-chain}
Let $w = r_1r_2\cdots r_n$ be a reduced reflection factorization, with positive roots $\beta_1,\dots,\beta_n$.
If we have indices $i_1<i_2<\dots<i_m$ with $m \geq 2$ such that $B(\beta_{i_{t}},\beta_{i_{t+1}})<0$ for $1\le t< m$, then $B(\beta_{i_1},\beta_{i_m})\le0$.
\end{lemma}

\begin{proof}
We proceed by induction on $m$.
The first nontrivial case is $m=3$, which is given by \cref{cor:sign-cycles} for $(i,j,k)=(1,2,3)$, through \cref{lem:euler}(2) and \cref{prop:rank3-transfer}.

Now, let $m \geq 4$.
To simplify our notation, move the relevant reflections to the beginning of the factorization via Hurwitz moves, so that $i_t = t$ for all $t$.
By induction, we have $B(\beta_1, \beta_{m-1}) \leq 0$ and $B(\beta_{m-2}, \beta_m) \leq 0$.
We can in fact assume that $B(\beta_1, \beta_{m-1}) = 0$, because from $B(\beta_1, \beta_{m-1}) < 0$ together with $B(\beta_{m-1}, \beta_m) < 0$ we would deduce $B(\beta_1, \beta_m) \leq 0$ by induction.
Apply a Hurwitz move to replace $r_{m-1}r_m$ by $r'r_{m-1}$, where $r' = r_{m-1} r_m r_{m-1}$.
The positive root associated with $r'$ is $\beta' = \beta_m-2B(\beta_{m-1},\beta_m)\beta_{m-1}$; indeed, $\beta'$ is positive because it is a positive combination of two positive roots.
We have
\[
  B(\beta_{m-2}, \beta') = B(\beta_{m-2}, \beta_m) - 2B(\beta_{m-1},\beta_m) B(\beta_{m-2}, \beta_{m-1}) < 0,
\]
so we can apply the induction hypothesis on $\beta_1, \dots, \beta_{m-2}, \beta'$ and deduce that $B(\beta_1, \beta') \leq 0$.
On the other hand, we have
\[ B(\beta_1, \beta') = B(\beta_1, \beta_m) - 2B(\beta_{m-1},\beta_m) B(\beta_1, \beta_{m-1}) = B(\beta_1, \beta_m), \]
so we conclude that $B(\beta_1, \beta_m) \leq 0$.
\end{proof}

\begin{corollary}\label{lem:adjacent-positive}
Let $w=r_1\cdots r_n$ be a reduced reflection factorization, with positive roots $\beta_1,\dots,\beta_n$, and let $i<j$ be indices with $B(\beta_i,\beta_j)>0$.
Then, after some exchanges of adjacent commuting factors among $r_i,\dots,r_j$, two factors $r_k$ and $r_l$ with $i\le k<l\le j$ and $B(\beta_k,\beta_l)>0$ are adjacent.
\end{corollary}

\begin{proof}
The factors are pairwise distinct (\cref{sec:coxeter-elements}), so two of them commute if and only if the value of $B$ on their roots is $0$.
Replacing $i$ and $j$ by such a pair with $j-i$ as small as possible, we may assume that $B(\beta_k,\beta_l)\le0$ for all other pairs of indices $i\le k<l\le j$.
Let $\mathcal A$ be the set of indices $k$ with $i<k<j$ for which there are indices $i=i_0<i_1<\cdots<i_m=k$ with $B(\beta_{i_{t-1}},\beta_{i_t})<0$ for $1\le t\le m$.
For $k\in\mathcal A$, we have $B(\beta_k,\beta_j)\le0$, and $B(\beta_k,\beta_j)<0$ would give $B(\beta_i,\beta_j)\le0$ by \cref{lem:negative-chain}; so $r_k$ and $r_j$ commute.
For $i<k<j$ with $k\notin\mathcal A$, the factor $r_k$ commutes with $r_i$ and with every $r_l$ such that $l\in\mathcal A$ and $l<k$.
So we can move the factors $r_k$ with $i<k<j$ and $k\notin\mathcal A$, from left to right, to just before $r_i$, and then $r_j$ to just after $r_i$.
\end{proof}

\section{The interval complex and its subcomplexes}
\label{sec:interval-complex}

In this section we introduce the core topological objects needed in this work, following \cite{paolini2021proof, delucchi2024dual}.

\subsection{The interval complex}

The \emph{interval complex} $K_W$ is the $\Delta$-complex associated with the interval $[1,w]$; see \cite[Definition~2.8]{paolini2021proof}.
We denote its $k$-cells by $\sigma=[x_1|\cdots|x_k]$, where $x_1x_2\cdots x_k$ is a reduced factorization of an element $\pi(\sigma) \in [1,w]$ with all $x_i \neq 1$. The elements $x_i$ are called {\em blocks} of the cell $\sigma$.
In particular, $K_W$ has one $0$-cell, denoted by $[\,]$.
The codimension-one faces of a cell $\sigma$ are
\begin{gather*}
  [x_2|\cdots|x_k],\qquad
  [x_1|\cdots|x_{k-1}],\\
  [x_1|\cdots|x_ix_{i+1}|\cdots|x_k]\quad \text{for } 0<i<k.
\end{gather*}
For a CW complex $X$, we denote by $\F(X)$ its \emph{face poset}: the set of cells of $X$, partially ordered by $\tau\le\sigma$ if $\tau$ is a face of $\sigma$.
We write $\tau\lessdot\sigma$ if $\tau$ is a codimension-one face of $\sigma$.%

We say that $\sigma$ is an \emph{upper cell} if $\pi(\sigma)=w$, and a \emph{lower cell} otherwise.
This terminology is visually justified by the way these cells alternate in fiber components, which we recall in \cref{sec:fiber-component}.

The fundamental group of $K_W$ is the \emph{dual Artin group} $G^*_{W, w}$ \cite{bessis2003dual,mccammond2015dual,mccammond2017artin,paolini2025dual}.
It has one generator $[x]$ for every $x\in[1,w]\setminus\{1\}$, the class of the loop formed by the $1$-cell $[x]$, and one relation $[x][y]=[xy]$ for every $2$-cell $[x|y]$.%

For $T\subseteq S$, the interval complex $K_{W_T}$ of $[1, w_T]$ is the subcomplex of $K_W$ formed by the cells $\sigma$ such that $\pi(\sigma) \in W_T$.
Let
\[
  X'_W=\bigcup_{\substack{T\subseteq S\\ W_T\text{ finite}}}K_{W_T}.
\]
\begin{theorem}[{\cite[Theorem~5.5]{paolini2021proof}}]\label{thm:xprime}
There is a homotopy equivalence $Y_W\to X'_W$ that induces the isomorphism $G_W\to\pi_1(X'_W)$ mapping every $s\in S$ to the class of the loop $[s]$.
\end{theorem}

We define the {\em sparse subcomplex} as
\[\Ksparse:=\bigcup_{T\subsetneq S}K_{W_T}.
\]
So a cell $\sigma$ is in $\Ksparse$ if and only if $\pi(\sigma)$ lies in a proper standard parabolic subgroup $W_T$.
In particular, $[\,]$ is in $\Ksparse$, and no upper cell is.
If $W$ is infinite, then every finite standard parabolic subgroup is proper, and $X'_W\subseteq\Ksparse$.
If $W$ is irreducible and affine, or compact hyperbolic in the sense of \cite{humphreys1992reflection}, then $X'_W = \Ksparse$.

\begin{lemma}\label{sparsesupport}
A cell $\sigma\in K_W$ belongs to $\Ksparse$ if and only if $\supp(\pi(\sigma))\neq S$. For any $\sigma,\tau\in K_W$ such that $\pi(\tau)\leq \pi(\sigma)$, if $\sigma$ belongs to $\Ksparse$, then so does $\tau$.
\end{lemma}
\begin{proof}
Let $T\subsetneq S$.
The fact that $\sigma\in K_{W_T}$ is equivalent to $\pi(\sigma)\in [1,w_T]$ and, by \Cref{lem:parabolic-interval}, to $\pi(\sigma)\in W_T$, i.e., $\supp(\pi(\sigma))\subseteq T$.
This proves the first claim.
For the second claim, since $\sigma\in\Ksparse$, we can choose $T \subsetneq S$ so that $\sigma\in K_{W_T}$.
If $\tau\in K_W$ is such that $\pi(\tau)\leq \pi(\sigma)$, then $\pi(\tau)\in W_T$ (see the discussion in \Cref{sec:parabolic}), so $\tau\in K_{W_T}\subseteq\Ksparse$.
\end{proof}

\subsection{Fiber components}\label{sec:fiber-component}

\newcommand{\fc}[1]{\mathcal C(#1)}

Following \cite[Section~7]{paolini2021proof} and \cite[Section~5.2]{delucchi2024dual}, for a cell $\sigma=[x_1|\cdots|x_k]$ of $K_W$ let
\[
  \eta(\sigma)=
  \begin{cases}
    k & \text{if $\sigma$ is an upper cell},\\
    k+1 & \text{if $\sigma$ is a lower cell}.
  \end{cases}
\]
This defines an order-preserving map $\eta\colon\F(K_W)\to\mathbb N$.
For $d\ge1$, a \emph{$d$-fiber component} is the set of vertices of a connected component of the subgraph of the Hasse diagram of $\F(K_W)$ induced by $\eta^{-1}(d)$.

\begin{definition}[Periodic sequence]\label{def:periodicsequence}
A \emph{$d$-periodic sequence} is a sequence $(x_j)_{j\in\Z}$ of nonidentity elements of $[1,w]$ such that $x_1x_2\cdots x_d$ is a reduced factorization of $w$ and $$x_{j+d}=\varphi(x_j) \textrm{ for all } j\in\Z.$$
Its \emph{upper cells} and \emph{lower cells} are
\[
  [x_{j+1}|\cdots|x_{j+d}]
  \qquad\text{and}\qquad
  [x_{j+1}|\cdots|x_{j+d-1}]
  \qquad\text{for } j\in\Z.
\]
They form a $d$-fiber component, and every $d$-fiber component arises in this way from a $d$-periodic sequence, unique up to a shift of the indices, which we call its \emph{block sequence}.
\end{definition}

In light of the boundary relations in $K_W$, a fiber component forms the following zigzag in the Hasse diagram of $\F(K_W)$.
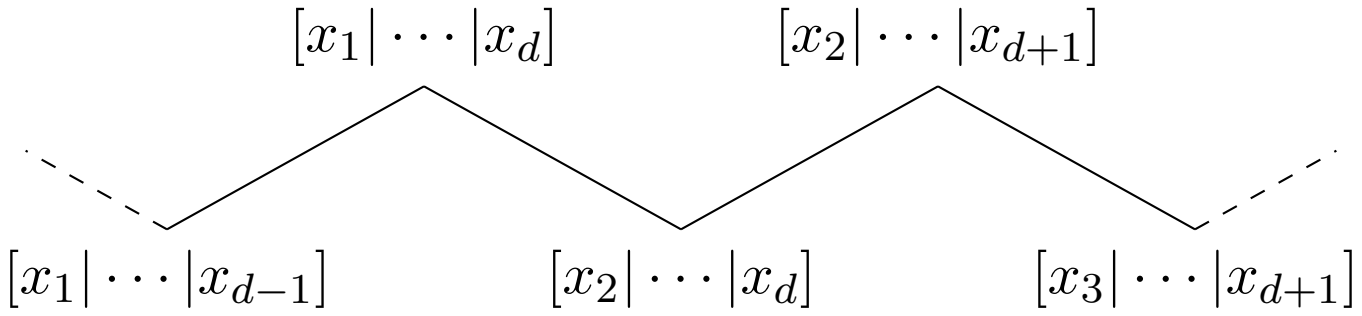
\begin{center}
\begin{tikzpicture}[x=1.7cm,y=1.6cm]
  \node (t0) at (0,0) {$[x_1|\cdots|x_{d-1}]$};
  \node (s0) at (1,1) {$[x_1|\cdots|x_d]$};
  \node (t1) at (2,0) {$[x_2|\cdots|x_d]$};
  \node (s1) at (3,1) {$[x_2|\cdots|x_{d+1}]$};
  \node (t2) at (4,0) {$[x_3|\cdots|x_{d+1}]$};
  \foreach \a/\b in {s0/t0,s0/t1,s1/t1,s1/t2} \draw (\a.south) -- (\b.north);
  \draw[dashed] (t0.north) -- ($(t0.north)!0.55!([shift={(-2,0)}]s0.south)$);
  \draw[dashed] (t2.north) -- ($(t2.north)!0.55!([shift={(2,0)}]s1.south)$);
\end{tikzpicture}
\end{center}
The block sequence of a cell $\sigma$ is that of its fiber component, indexed so that $\sigma=[x_1|\cdots|x_d]$ or $\sigma=[x_1|\cdots|x_{d-1}]$, where $d=\eta(\sigma)$.

A fiber component may be finite, and then its zigzag closes up; this happens, for example, for the fiber component $\{[\,],[w]\}$ of $[\,]$.
For $d\ge2$, \emph{merging} two consecutive terms $x_j$ and $x_{j+1}$ of a $d$-periodic sequence means replacing $x_{j+md}$ and $x_{j+md+1}$ by their product, for every $m\in\Z$. The result is a $(d-1)$-periodic sequence.

\begin{remark}\label{lem:merges}
If $\sigma$ and $\tau$ are cells in different fiber components and $\tau\lessdot\sigma$, then the block sequence of $\tau$ is obtained from the block sequence of $\sigma$ by merging two consecutive terms.
\end{remark}

\subsection{The subcomplexes $\Kshort$ and $\Klong$}

As in  \cite[Definition~5.3]{delucchi2024dual}, we define $\Kshort$ as the subcomplex of $K_W$ consisting of all cells $\sigma$ whose fiber component contains some cell of $\Ksparse$ weakly to the left and weakly to the right of $\sigma$.
Also, let $\Klong$ be the subcomplex of $K_W$ given by the union of the fiber components that meet $\Ksparse$. A cell is \emph{exterior} if it is not in~$\Klong$.

The fact that $\Kshort$ and $\Klong$ are subcomplexes of $K_W$ follows from the proof of \cite[Lemma~5.4]{delucchi2024dual}.
If $W$ is infinite, we have the following chain of inclusions:
\[
  X'_W\subseteq\Ksparse\subseteq\Kshort\subseteq\Klong\subseteq K_W.
\]

\medskip
\noindent{\bf Standing assumption.} Until \cref{sec:proof-main-theorem}, we will assume that $W$ is irreducible and infinite.

\medskip

We now give a characterization of the cells in the sparse subcomplex in terms of the set $I$ of initial reflections (introduced in \cref{def:initial-reflections}).

\begin{lemma}\label{sparsepositions}
Let $(x_i)_{i\in \mathbb Z}$ be the block sequence of a $d$-fiber component.
For every $j\in \mathbb Z$, the lower cell $\tau=[x_{j}\vert \cdots \vert x_{j+d-2}]$ is in $\Ksparse$ if and only if $I\cap [1,x_{j-1}]\neq \emptyset$.
\end{lemma}
\begin{proof}
This follows from \Cref{sparsesupport,support_criterion}, since $w\pi(\tau)^{-1} = x_{j-1}$.
\end{proof}

\begin{corollary}\label{sparseboundaries}
Let $\sigma=[x_1\vert \cdots \vert x_d]\in K_W$ be an upper cell.
Then $\sigma$ has a cell of $\Ksparse$ strictly to its left in its fiber component if and only if $\Rneg\cap[1,x_i]\neq\emptyset$ for some $i\in\{1,\ldots,d\}$.
Analogously, it has a cell of $\Ksparse$ strictly to its right in its fiber component if and only if $\Rpos\cap[1,x_i]\neq\emptyset$ for some $i\in\{1,\ldots,d\}$.
\end{corollary}

\begin{proof}
Let $(x_j)_{j\in\Z}$ be the block sequence of $\sigma$.
Every cell of $\Ksparse$ is a lower cell, and the lower cells strictly to the left of $\sigma$ are the cells $\tau=[x_{j+1}\vert\cdots\vert x_{j+d-1}]$ with $j\le0$.
Write $j=i+md$ with $i\in\{1,\ldots,d\}$, so that $x_j=\varphi^m(x_i)$, and $j\le0$ if and only if $m<0$.
By \Cref{sparsepositions}, $\tau\in\Ksparse$ if and only if $I\cap[1,x_j]\neq\emptyset$, or equivalently, $\varphi^{-m}(I)\cap[1,x_i]\neq\emptyset$.
Since $\Rneg$ is the union of the sets $\varphi^{k}(I)$ with $k\ge1$, this proves the first claim.
The second claim follows in the same way.
\end{proof}

We now give a characterization of the {\em exterior fiber components}, i.e., those that lie outside of~$\Klong$.

\begin{definition}\label{def:exterior}
We will say that $u\in[1,w] \setminus \{1\}$ is \textit{exterior} if every reflection below $u$ is horizontal.
\end{definition}

\begin{proposition}\label{prop:exterior}
A fiber component of $K_W$ is contained in $\Klong$ if and only if some term $x_i$ of its defining block sequence has a vertical reflection below it.
Equivalently, a fiber component is exterior if and only if every term of its block sequence is exterior.
\end{proposition}

\begin{proof}
Let $(x_i)_{i\in\Z}$ be the block sequence of a $d$-fiber component, so that $\sigma=[x_1|\cdots|x_d]$ is one of its upper cells.
The cell $\sigma$ is not in $\Ksparse$, and every other cell of the fiber component lies strictly to its left or strictly to its right.
So, by \Cref{sparseboundaries}, the fiber component is in $\Klong$ if and only if some element of $\Rneg\cup\Rpos$ is below one of $x_1,\dots,x_d$.
The claim follows with \Cref{lem:vertical}, where it is shown that the vertical reflections are exactly all $t_j$ with $j\in \mathbb Z$, i.e., the elements of $\Rneg\cup \Rpos$.
\end{proof}

\begin{remark}\label{rem:affine-long}
If $W$ is affine, then every reduced reflection factorization of $w$ has at least one vertical reflection, so $\Klong=K_W$ (see \cite{mccammond2017artin,paolini2021proof}).
\end{remark}

\begin{lemma}\label{sec6:horizontal-canonical}
Suppose that $W$ is infinite and not affine, and let $u\in [1,w] \setminus \{1\}$. Then, the following are equivalent:
\begin{enumerate}
\item $u$ is exterior;\label{uHor}
\item every root in $\Delta_u$ is horizontal. \label{DHor}
\end{enumerate}
If either condition holds, then every root of $W_u$ is horizontal, and
\begin{equation}
  \Delta_{\varphi^k(u)}=w^{-k}\Delta_u
  \qquad\text{for every }k\in\mathbb Z.
  \nonumber
\end{equation}
\end{lemma}

\begin{proof} By \Cref{thm:canonical}, if $\alpha\in\Delta_u$ then  $r_\alpha\leq u$: thus  \eqref{uHor} implies \eqref{DHor}. For the reverse implication, assume \eqref{DHor}. Since $W$ is not affine, by \cref{lem:horizontal}(3) we have $f_+(\alpha)>0$ and $f_-(\alpha)>0$ for all $\alpha\in\Delta_u$. Now by (D1) every positive root $\beta$ of $W_u$ is a nonnegative linear combination of the roots in~$\Delta_u$.
Thus $f_+(\beta)>0$ and $f_-(\beta)>0$ and by \Cref{lem:endpoint-signs}(2) we have that $\beta$ is horizontal. This shows that every root (hence every reflection) in $W_u$ is horizontal and, in particular, \eqref{uHor} holds.

We are left to show the final claim.
By definition, $\varphi^k$ defines a bijection between the reflections of $W_u$ and those of $W_{\varphi^k(u)}$. Now, as discussed in \Cref{sec:roots-chambers}, if $\alpha\in \Phi^+(W_u)$ then $\varphi^k(r_\alpha)=r_{w^{-k}\alpha}$, and the signs of $\alpha$ and $w^{-k}\alpha$ agree by \Cref{lem:horizontal}(1).  Thus, multiplication by $w^{-k}$  maps $\Phi^+(W_u)$ to $\Phi^+(W_{\varphi^{k}(u)})$. This map is orthogonal with respect to $B$ and so condition (D2) for pairs of elements of $\Delta_u$ implies condition (D2) for pairs of elements of $w^{-k}\Delta_{u}\subseteq \Phi^+(W_{\varphi^{k}(u)})$. By  (D3) we conclude  $w^{-k}\Delta_{u}=\Delta_{\varphi^{k}(u)}$.
\end{proof}

\begin{proposition}\label{sec6:no-identifications}
Every exterior fiber component is infinite,
and its cells are pairwise distinct.
\end{proposition}
\begin{proof}
A lower cell cannot be identical to an upper cell, and if two lower cells are equal, then the upper cells immediately to their left inside the given fiber component must be equal.
Thus it is enough to show that in the zigzag diagram of any given exterior fiber component, the upper cells are pairwise distinct.
Let $(x_i)_{i\in \mathbb Z}$ be the $d$-periodic block sequence of an exterior fiber component, and suppose that $\sigma=[x_1\vert \cdots \vert x_d] =[x_{k+1}\vert \cdots \vert x_{k+d}]$ for some $k\geq 1$.
In particular, by periodicity we have $\varphi^k(x_1) = x_1$.
By \Cref{prop:exterior}, $x_1$ is exterior, so by \Cref{sec6:horizontal-canonical} we have that $w^{-k}\Delta_{x_1}=\Delta_{\varphi^{k}(x_1)}=\Delta_{x_1}$. Thus, $w^{-k}$ is a permutation of the finite non-empty set $\Delta_{x_1}$ and as such has finite order $N$. Then $w^{-kN}$ fixes all roots in $\Delta_{x_1}$, contradicting \Cref{lem:endpoint-signs}(3).
\end{proof}

\subsection{Discrete Morse theory}
\label{sec:morse}

Let $Y$ be a subcomplex of a finite-dimensional CW complex $X$.
A \emph{matching} of $\F(X)\setminus \F(Y)$ is a set $M$ of pairs $(\tau,\sigma)$ of cells of $X\setminus Y$, where $\tau$ is a codimension-one face of $\sigma$, such that every cell lies in at most one pair. This corresponds to a matching of the Hasse diagram of $\F(X)\setminus \F(Y)$.
Given a matching of this graph, we orient the edge associated to a codimension-one face incidence $\tau\lessdot\sigma$
from $\tau$ to $\sigma$ if $(\tau,\sigma)\in M$, and from $\sigma$ to $\tau$ otherwise.
A \emph{directed path} is then a finite or infinite sequence of cells, each joined to the next one by an incidence oriented toward it.
A directed path is \emph{alternating} if it is a sequence $\sigma_1,\tau_1,\sigma_2,\tau_2,\dots$ with $\tau_j\lessdot\sigma_j$ and $(\tau_j,\sigma_{j+1})\in M$ for every $j$.

We use graph theory terminology and say that the matching $M$ is \emph{complete} if it matches every element of $\F(X)\setminus \F(Y)$, \emph{acyclic} if no directed path of positive length returns to its first cell, \emph{proper} if only finitely many cells can be reached by directed paths from any given cell, and \emph{regular} if $\tau$ is a regular face of $\sigma$ for every pair $(\tau,\sigma)$ in $M$.

\begin{remark}\label{rem-reg}
In the interval complex $K_W$, every codimension-one face incidence is regular, except the incidences of $[\,]$ in the $1$-cells \cite[Section~2.3]{delucchi2024dual}.
\end{remark}

\begin{theorem}[{\cite{forman1998morse,chari2000discrete,batzies2002discrete}}]\label{thm:morse}
If $M$ is a complete, regular, acyclic and proper matching of $\F(X)\setminus \F(Y)$, then $X$ deformation retracts onto $Y$.
\end{theorem}

In the situation of \Cref{thm:morse}, we say that $X$ {\em collapses onto} $Y$ and write $X\searrow Y$.
In order to apply \Cref{thm:morse} in our arguments we will have use for the following criterion.

\begin{lemma}\label{auto-proper}
Let $Y\subseteq X\subseteq K_W$ be subcomplexes and let $M$ be an acyclic matching on $X\setminus Y$ without infinite alternating paths. Then $M$ is proper.
\end{lemma}
\begin{proof}
Consider the directed graph obtained by orienting the edges of the Hasse diagram of $\F(X)\setminus \F(Y)$ as described above. Fix a cell $\sigma$ of $X\setminus Y$ and consider the graph $\mathcal T$ whose vertices are the finite-length directed paths exiting from $\sigma$, with an oriented edge from path $p_1$ to path $p_2$ if and only if $p_2$ contains $p_1$ and the length of $p_2$ is one more than the length of $p_1$. Then $\mathcal T$ is a directed tree, rooted at the empty path, and has finite degrees: each of its vertices $p$ has exactly one in-edge (the first edge of the unique path toward the root) and finitely many out-edges:  prolonging a path ending in a cell $\tau$ can be done in at most one way with an upward-directed arrow (namely in case $\tau$ is matched from above), and in finitely many ways with down-arrows (of which there are as many as the number of codimension-one faces of $\tau$).

By König's lemma, if (the underlying undirected graph of)  $\mathcal T$ is infinite then it must have an infinite path $p_1,p_2,\ldots$. But in that case the end-points of the $p_i$ would form an infinite directed path in the matching. Such a directed path does not contain two consecutive up-steps, but may contain consecutive down-steps. Thus, the sequence of the dimensions of the cells that are matched from above is weakly decreasing and, since the dimension of $\sigma$ is finite, it must eventually become constant. This means that our infinite directed path ends with an infinite alternating path,  counter to our assumption. Thus $\mathcal T$ is finite, and thus there are only finitely many cells reachable from $\sigma$ by directed paths.
\end{proof}

\section{The weight of an exterior component}
\label{sec:filtering}

Throughout this section, $W$ is irreducible, infinite and non-affine, of
finite rank $n$, and $w=s_1\cdots s_n$. Recall that {\em exterior} cells are those that are not contained in the complex $\Klong$.

\subsection{The weight}\label{sec:weight}

The goal of this section is to study the stratification of the exterior cells according to the following {weight} function.

\begin{definition}[Weights of exterior elements and exterior cells]\label{sec6:weight-definition}
For a horizontal reflection $r$, define the reflection-weight as
\[
  \psi(r)=f_+(\alpha_r)f_-(\alpha_r)
\]
where $f_+$ and $f_-$ are the covectors defined in \Cref{thm:axis}.
For an exterior element $u$, define
\[
  \psi(u)=\sum_{\alpha\in\Delta_u}\psi(r_\alpha).
\]
For an exterior cell $\sigma$, let $d=\eta(\sigma)$ and let $(x_j)$ be its
associated $d$-periodic sequence. Then let
\begin{equation}\label{sec6:weight-definition-formula}
  \psi(\sigma)=\sum_{j=1}^{d}\psi(x_j).
\end{equation}
\end{definition}

\begin{lemma}\label{psi-invariantfibers} The function $\psi$ takes positive values. Moreover,
 the weight is $\varphi$-invariant on horizontal reflections and, thus, constant along (exterior) fiber components.
\end{lemma}
\begin{proof} \Cref{lem:horizontal}(3) ensures that $\psi(r)>0$ for every horizontal reflection $r$, and positivity follows. Moreover, if $r$ is a horizontal reflection with positive root $\alpha_r$ then by \Cref{lem:horizontal}(1) $\varphi(r)$ is a horizontal reflection with positive root $w^{-1}\alpha_r$. Moreover,
\begin{equation}\label{sec6:endpoint-scaling}
 f_+(w^{-1}\alpha_r)=\lambda f_+(\alpha_r),
 \qquad
 f_-(w^{-1}\alpha_r)=\lambda^{-1}f_-(\alpha_r)
\end{equation}
and so $\psi(\varphi(r))= \psi(r)$.

Now if $u\in [1,w]$ is exterior
then $\Delta_{\varphi(u)}=w^{-1}\Delta_u$ by \Cref{sec6:horizontal-canonical}, and so \begin{equation}\label{psi-phiinvariant}\psi(\varphi(u))=\sum_{\alpha'\in\Delta_{\varphi(u)}} \psi(r_{\alpha'}) = \sum_{\alpha\in\Delta_{u}} \psi(\varphi(r_\alpha)) = \sum_{\alpha\in\Delta_{u}} \psi(r_\alpha) = \psi(u)\end{equation}
where we used the fact that  $w^{-1}\alpha$ is a root of the reflection $\varphi(r_\alpha)$ (and it is positive if $\alpha$ is horizontal by \Cref{lem:horizontal}(1)).

For the last claim, let $[x_1\vert \cdots \vert x_d]$ be an upper cell in an exterior fiber component and consider the associated $d$-periodic block sequence $(x_i)_{i\in \mathbb Z}$. \Cref{prop:exterior} shows that all reflections below every block $x_i$ are horizontal, so $\psi$ is indeed defined for all cells in the fiber component at hand. We have to prove that for every $k\in \mathbb Z$ we have $\psi([x_1\vert \cdots \vert x_d])=\psi([x_{k+1}\vert \cdots \vert x_{k+d}])$ and by recursion it is enough to prove it for $k=1$. But then the equality to be proved reduces to $\psi(x_1)+\ldots + \psi(x_d) = \psi(x_2) + \ldots +\psi(x_d) + \psi (x_{d+1})$, which is evident since $x_{d+1}=\varphi(x_1)$ by definition and
$\psi(\varphi(x_1))=\psi(x_1)$ by  \eqref{psi-phiinvariant}.
\end{proof}

\begin{lemma}\label{triangle-horizontal} Let $x,y$ be nonidentity group elements such that $xy\in[1,w]$ is exterior. If
$\ell_R(x)+\ell_R(y)=\ell_R(xy)$, then
\begin{equation}\label{block-inequality}
  \psi(x)+\psi(y)\geq \psi(xy),
\end{equation}
with equality if and only if $\Delta_{xy}=\Delta_x\sqcup\Delta_y$.
\end{lemma}
\begin{proof}
Both $x$ and $y$ lie below $xy$ in absolute order;
 hence they
are exterior. Choose canonical factorizations of $x$ and $y$ (see \Cref{can-fac}), and list
their positive roots as $\beta_1,\ldots,\beta_m$, where
$m=\ell_R(xy)$. The concatenation $r_{\beta_1}\cdots r_{\beta_m}$ is then a reduced reflection factorization
of $xy$. By \Cref{thm:canonical}, the list $\beta_1,\ldots,\beta_m$ and any list
$\gamma_1,\ldots,\gamma_m$ of the elements of $\Delta_{xy}$ are bases of the same space.
In particular, $\Delta_x$ and $\Delta_y$ are disjoint. Moreover, the change of basis matrix $M$ with
\[
 \beta_j=\sum_{i=1}^{m}M_{ij}\gamma_i
\]
is invertible, so the alternating expansion of its determinant must have a nonzero term: by re-indexing the $\gamma_i$ we may assume that $M_{jj}\neq 0$ for all $j$. Since all $\beta_j$ are positive roots of $W_{xy}$, a result by Brink (see \cite[Lemmas~3.3 and~3.5]{bonnafe2010semidirect}) implies that nonzero coefficients of their expansion into the $\gamma_i$s must be at least $1$. Thus, $M_{ij}\geq 0$ for all $i,j$ and  $M_{jj}\geq 1$ for all $j$.

In particular, setting $\delta_j=\beta_j-\gamma_j$ we have that $\delta_j$ is a nonnegative combination of the $\gamma_i$. By \Cref{lem:horizontal}(3), both $f_+$ and $f_-$ are strictly positive
on every $\gamma_i$ and thus nonnegative on each $\delta_j$. A straightforward computation shows
\begin{align*}
 \psi(r_{\beta_j})-\psi(r_{\gamma_j})
   &=f_+(\gamma_j)f_-(\delta_j)
     +f_-(\gamma_j)f_+(\delta_j)
     +f_+(\delta_j)f_-(\delta_j)\\
   &\geq0,
\end{align*}
with equality precisely when $\delta_j=0$, i.e., when $\beta_j=\gamma_j$. Summing over $j$ gives the inequality \eqref{block-inequality}, with equality precisely when $\beta_j=\gamma_j$ for all $j$, i.e., $\Delta_x \cup \Delta_y=\Delta_{xy}$.
\end{proof}

\begin{lemma}\label{psi-otherfiber}
If $\sigma$ and $\tau$ are exterior cells in different fiber components and $\tau\lessdot \sigma$, then $\psi(\tau)\leq \psi(\sigma)$, with equality if and only if $\Delta_{xy}=\Delta_x\sqcup\Delta_y$, where  $x,y$ are the consecutive terms of the block sequence of $\sigma$ that are
merged in $\tau$, as in  \Cref{lem:merges}.
\end{lemma}
\begin{proof} Since $\psi$ is constant on fiber components by \Cref{psi-invariantfibers}, without loss of generality we may suppose that $\sigma=[x\vert y \vert x_3\vert \cdots \vert x_d]$ and $\tau=[xy \vert x_3\vert \cdots \vert x_d]$. Then
$$
\psi(\sigma)-\psi(\tau) = \psi(x)+\psi(y)-\psi(xy)
$$
and, by \Cref{triangle-horizontal}, this quantity is nonnegative, with equality precisely when $\Delta_{xy}=\Delta_x\sqcup\Delta_y$.
\end{proof}

\begin{proposition}[Weight change along boundary relations]\label{sec6:weight-properties}
If $\sigma,\tau$ are exterior cells with $\tau< \sigma$, then
$\psi(\tau)\leq\psi(\sigma)$.
\end{proposition}
\begin{proof}
Let $\sigma,\tau$ be as in the claim and consider any chain of codimension-one boundary incidences $\sigma=\sigma_1\gtrdot\sigma_2\gtrdot\ldots \gtrdot \sigma_k=\tau$. If $\sigma_i\in \Klong$ for some $i$, then $\tau\in \Klong$ since $\Klong$ is a subcomplex. Therefore all $\sigma_i$ are exterior, and using \Cref{psi-invariantfibers,psi-otherfiber} we have $\psi(\sigma_i)\geq \psi(\sigma_{i+1})$ for all $i=1,\ldots,k-1$. The claim follows by transitivity.
\end{proof}

\begin{proposition}\label{sec6:finitely-many-values}
For every $c\in\mathbb R$, the set of all horizontal reflections $r$ with $\psi(r)\leq c$ is a finite union of $\varphi$-orbits. In particular, only finitely many values of
$\psi$ on $K_W\setminus \Klong$ are at most $c$.
\end{proposition}
\begin{proof} It is enough to consider the case of positive $c$. Thus let $c>0$ and
let $r$ be horizontal with $\psi(r)\leq c$. Setting
$$
t(r):=\frac{f_+(\alpha_r)}{f_-(\alpha_r)}
$$
we have that $t(\varphi(r))=\lambda^2 t(r)$ by
\eqref{sec6:endpoint-scaling}.
Since $\lambda>1$,
up to applying $\varphi$ we can suppose that $1\leq t(r)<\lambda^2$. Consider the point $p=f_++f_- \in\mathcal T^\circ$. We have
\begin{equation}\label{sec6:bounded-root}
 0<p(\alpha_r)
 =\sqrt{\psi(r)}\bigl(\sqrt t+1/\sqrt t\bigr)
 <\sqrt c\,(\lambda+\lambda^{-1}).
\end{equation}
The bounded-root property
recalled at the end of Section~\ref{sec:roots-chambers}
\cite[Lemma~5.7.1]{krammer2009conjugacy} implies that only finitely many
roots $\alpha_r$ satisfy \eqref{sec6:bounded-root}. Hence the horizontal reflections
with $\psi\leq c$ belong to finitely many $\varphi$-orbits. Since
$\varphi$ sends horizontal reflections to horizontal reflections and preserves the weight, the set of all horizontal reflections with weight at most $c$ is a
finite union of whole orbits.

For the second claim notice that by \Cref{sec6:weight-definition} the weight of any exterior cell $\sigma$ is the sum of the weights of $n$ horizontal reflections.
If $\psi(\sigma)\leq c$, each summand is at most $c$ and, by the first claim, there are only
finitely many possible values of these summands,
and hence only finitely many possible sums.
\end{proof}

\subsection{Equal-weight components and marked reflections}
\label{sec:equal-weight}
\begin{definition}[Equal-weight components] An \emph{equal-weight component} $\E$ of $K_W$ is the set of vertices of a connected component of the graph whose vertices are the exterior cells, and whose edges are the codimension-one face incidences $\tau\lessdot\sigma$ between exterior cells with $\psi(\tau)=\psi(\sigma)$.
\end{definition}
\begin{remark}\label{ewfibers}
By \cref{psi-invariantfibers}, any equal-weight component $\E$ is a union of fiber components. Moreover, if $\sigma,\tau\in\E$ are in different fiber components, and $\sigma\gtrdot \tau$, then there are consecutive terms $x,y$ of the block sequence of $\sigma$ that are merged in $\tau$, and $\Delta_{xy}=\Delta_x\sqcup\Delta_y$ by \Cref{psi-otherfiber}, and so canonical factorizations of $x$ and $y$ concatenate to a canonical factorization of $xy$.
\end{remark}
\begin{remark}\label{allsplit}
The equal-weight component of an exterior cell $\sigma=[x_1\vert \cdots \vert x_k]$ with $d$-periodic block sequence $(x_i)_{i\in \mathbb Z}$ contains the cell $\tau:=[r_1\vert \cdots \vert r_n]$, where $r_1,\ldots, r_n$ is obtained by choosing a canonical factorization of each of $x_1,\ldots,x_d$ and concatenating these factorizations in the order of the index $i$.
The cell $\tau$ is exterior by \Cref{prop:exterior}. Moreover, by successively merging adjacent blocks of $\tau$, one reflection at a time, we obtain a decreasing path of exterior cells from $\tau$ to $\sigma':=[x_1\vert \cdots \vert x_d]$ in the Hasse diagram of $K_W$, which we can further prolong to $\sigma$ by deleting $x_d$, if $\sigma$ is a lower cell. By definition of the weight $\psi(\tau)=\psi(\sigma)$, and by \Cref{sec6:weight-properties} every cell in this path has the same weight. So all cells in the path, including $\tau$, are in the same equal-weight component as $\sigma$.
\end{remark}
\begin{definition}[The initial word]
For any equal-weight component $\E$, fix once and for all a cell of $\E$, consider its block sequence $(x_j)_{j\in\mathbb Z}$ and write $d$ for the period. For every $i=1,\ldots,d$ choose a canonical factorization of $x_i$, as in \cref{can-fac}. Concatenating those factorizations gives a reduced factorization
 \[
   w=y_1y_2\cdots y_{n}
 \]
 into horizontal reflections (\Cref{prop:exterior}). The {\em initial word} is the $n$-periodic sequence $(y_i)_{i\in\Z}$
 given by
 \[
y_{j+kn}=\varphi^k(y_j)\qquad\text{for } 1\le j\leq n \text{ and } k\in\Z.
 \]

\end{definition}
\begin{remark}\label{window-factorization}
Any $n$ consecutive terms of the initial word form a reduced reflection factorization of $w$.  Since $w$ preserves the axis, all terms of the initial word are horizontal reflections.
\end{remark}
\begin{remark}[Marked reflections] A reflection can occur several times in the initial word (see \cite[Remark~6.3]{delucchi2024dual} for an example in rank three).
This means that two terms $y_i$, $y_j$ of the initial word may represent the same reflection: we will refer to each $y_i$ as a \emph{marked reflection}, i.e., the reflection $y_i$ together with its \emph{mark} $i$.
\end{remark}
\begin{definition}[Orbits of marked reflections]
The {\em orbit} of a marked reflection $y_{i}$ is the set $\{y_{i+kn}\}_{k\in \mathbb Z}$ of all its translates.
\end{definition}

Below we will consider bi-infinite words that are obtained from some initial word by a certain type of permutations of the marked reflections. In particular,  two marked reflections that are adjacent in a word do not necessarily have consecutive marks. We now make this precise.

\begin{definition}\label{def:reachable}
Consider a bi-infinite, $n$-periodic word of marked reflections.
\begin{enumerate}
\item A \emph{periodic commuting swap} of the given word exchanges two adjacent marked reflections whose reflections are different and commute, together with all their translates.
\item The given word is \emph{reachable} if it is obtained from the initial word by finitely many periodic commuting swaps.
\item Two marked reflections
\emph{appear in the order of their marks}
if $y_i$ precedes $y_j$ in the given word, and $i<j$.
\item A \emph{window} of a reachable word is a sequence of $n$ consecutive marked reflections in it.
\end{enumerate}
\end{definition}

\begin{lemma}\label{lem:reachable}
In every reachable word, the following hold.
\begin{enumerate}
\item The translate of every marked reflection in the word appears $n$ positions to the right of it.
In particular, every window contains exactly one marked reflection of each orbit.
\item Two marked reflections whose reflections do not commute appear in the order of their marks. The same holds for pairs of marked reflections with equal reflections.
\item Every window is a reduced reflection factorization of $w$; in particular, the reflections of a window are pairwise distinct.
\end{enumerate}
\end{lemma}

\begin{proof}
All three properties hold for the initial word, and a periodic commuting swap preserves~(1) and~(2).
A reachable word contains every marked reflection exactly once, so, by~(1), two distinct marked reflections in the same orbit are a nonzero multiple of $n$ positions apart; hence a window, which has $n$ positions, contains exactly one marked reflection of each orbit.

We now prove that property (3) is preserved under a periodic commuting swap. Consider a window $y_{i_1},y_{i_2},\ldots,y_{i_n}$ of a reachable word satisfying (3). Thus, $y_{i_0}y_{i_1}\cdots y_{i_{n-1}}=y_{i_1}y_{i_2}\cdots y_{i_{n}}=w$ and, by (1), $y_{i_{n+1}}=\varphi(y_{i_1})$. A periodic commuting swap does not change the product of the chosen window, unless the window contains just one of the two exchanged marked reflections, i.e., the swap exchanges $y_{i_1}$ with $y_{i_0}$ (and $y_{i_n}$ with $y_{i_{n+1}}$). We can compute:
\begin{align*}
w &=y_{i_0}y_{i_1}\cdots y_{i_{n-1}}=
y_{i_1}y_{i_0}y_{i_2}\cdots y_{i_{n-1}}\\ 
&=y_{i_0}y_{i_2}\cdots y_{i_{n-1}}\varphi(y_{i_1})
 = y_{i_0}y_{i_2}\cdots y_{i_{n-1}}y_{i_{n+1}}
\end{align*}
and the product after the swap is again a reduced reflection factorization of $w$. The second assertion of (3) follows from  \cref{sec:coxeter-elements}.
\end{proof}

\begin{lemma}\label{splitcells}
Let $y_{i_1},\ldots, y_{i_n}$ be a window of a reachable word. Then $\tau=[y_{i_1}\vert\cdots \vert y_{i_n}]\in \E$.
\end{lemma}
\begin{proof}
By items (1) and (3) of \Cref{lem:reachable}, the cells obtained by two windows of the same reachable word are in the same fiber component. By \Cref{ewfibers} it is enough to prove the claim for a specific window. If the reachable word is the initial word, the claim then follows from \Cref{allsplit}.

Now by induction it is enough to prove that $\tau$ is in the same equal-weight component as every cell $\tau'$ with blocks of length $1$ whose block sequence is obtained by a single periodic commuting swap from the reachable word generated by $y_{i_1},\ldots,y_{i_n}$. Up to a shift in the respective fiber components, we may suppose that the block sequence of $\tau'$ is obtained from $(y_{i_j})_{j\in \mathbb Z}$ by the periodic commuting swap that exchanges $y_{i_1}$ and $y_{i_2}$. Let $\overline{y}=y_{i_1}y_{i_2}$. Since commutativity implies vanishing of the bilinear form $B$ on the pair of positive roots associated to $y_{i_1},y_{i_2}$, by \Cref{cor:canonical-subword} we have that the set of reflections associated to the roots in $\Delta_{\overline{y}}$ is $\{y_{i_1},y_{i_2}\}$.
Then, by \Cref{sec6:horizontal-canonical,sec6:weight-definition}, $\tau'':=[\overline{y}\vert y_{i_3}\vert\cdots \vert y_{i_n} ]$ is an exterior cell in the same equal-weight component as $\tau$ and $\tau'$, hence $\tau$ and $\tau'$ are in the same equal-weight component, as was to be shown.
\end{proof}

\begin{lemma} \label{recoveringmarks}
Let $(y_{i_j})_{j\in \mathbb Z}$ be a reachable word of marked reflections and let $(r_{j})_{j\in \mathbb Z}$ be the underlying bi-infinite sequence of  reflections (so that $r_j$ is the reflection of $y_{i_j}$). Then the marks $i_j$ can be uniquely recovered from the sequence of reflections $(r_{j})_{j\in \mathbb Z}$.
\end{lemma}
\begin{proof}
Fix a reflection $r$ among those in $(r_{j})_{j\in \mathbb Z}$.
The initial word contains $l\leq n$ marked occurrences of $r$, say $y_{m_1},\ldots,y_{m_l}$, since otherwise there would be two occurrences within the same orbit, contradicting the fact that any two $\varphi$-translates of a horizontal reflection are distinct. By \Cref{def:reachable}(1), two marked occurrences of $r$ are never swapped. Clearly the sequence $(r_j)_{j\in \mathbb Z}$ contains $l$ appearances of the reflection $r$ as well. Now if $r_j$ is the $k$-th appearance of that reflection, its mark must be $i_j=m_k$.
\end{proof}

\begin{definition}\label{can-exp}
A \emph{canonical expansion} of an exterior cell with $d$-periodic block sequence $(x_j)_{j\in \mathbb Z}$ is the bi-infinite $n$-periodic sequence of reflections obtained from the sequence $(x_j)_{j\in \mathbb Z}$ by choosing a canonical factorization of each $x_j$ so that the factorization of $x_{j+d}$ is the image under $\varphi$ of the factorization of $x_j$, and replacing every term of the block sequence by the corresponding factorization. Just as block sequences, also this sequence of reflections is defined up to an index shift.
\end{definition}

\begin{lemma}\label{lem:marks}
Let $\sigma$ be an exterior cell.
\begin{enumerate}
\item If $\sigma\in \E$ then, after a suitable index shift, every canonical expansion of $\sigma$ is the sequence of reflections of a reachable word. \label{lem:marks1}
\item If some canonical expansion of $\sigma$ is the sequence of reflections of a reachable word, then $\sigma\in\E$. \label{lem:marks2}
\end{enumerate}
\end{lemma}
\def\ws{\widehat{\sigma}}
\begin{proof} Let $(y_i)_{i\in\mathbb Z}$ denote the initial word of $\E$ and let $\ws=[y_1\vert \cdots \vert y_n]$. By \Cref{allsplit} $\ws$ is in $\E$,
and its only canonical expansion is the initial word itself, hence reachable. Thus all claims hold for $\ws$.

 We first prove claim \eqref{lem:marks1}. Let $\sigma=[x_1\vert \cdots \vert x_k]\in \E$. In the Hasse diagram of $K_W$ there is a finite-length path from $\ws$ to $\sigma$ with all vertices in $\E$ and we argue by induction on the length of such a shortest path, where the base case of length zero holds trivially since $\sigma=\ws$. Suppose then that this path has positive length and, by induction hypothesis, that claim \eqref{lem:marks1}  holds for $\sigma'$, the last cell before $\sigma$ in the path. If $\sigma$ is in the same fiber component as $\sigma'$ then they have the same block sequence, so every canonical expansion of $\sigma$ is also a canonical expansion of $\sigma'$ and, by induction hypothesis, it is the sequence of reflections of a reachable word. Otherwise, $\sigma$ and $\sigma'$ are in different fiber components.
 If $\sigma'\lessdot \sigma$ then the block sequence of $\sigma'$ is obtained from that of $\sigma$ by merging every translate of a pair of consecutive blocks $x_j,x_{j+1}$ of $\sigma$ into (the corresponding translate of) a single block $x_jx_{j+1}$. Now \Cref{psi-otherfiber} gives $\Delta_{x_jx_{j+1}}=\Delta_{x_j}\sqcup\Delta_{x_{j+1}}$, so that any choice of canonical factorizations of $x_j$ and $x_{j+1}$ concatenates to a canonical factorization of $x_jx_{j+1}$. This shows that, once again, every canonical expansion of $\sigma$ is also a canonical expansion of $\sigma'$ hence, by induction hypothesis, it is the sequence of reflections of a reachable word. If $\sigma'\gtrdot \sigma$, the block sequence of $\sigma'$ is obtained from that of $\sigma$ by splitting every translate of a block $x_j$ of $\sigma$ into the corresponding translates of two consecutive blocks $y$, $z$, with $\Delta_{x_j}=\Delta_{y}\sqcup\Delta_{z}$. Thus, some canonical factorizations of $x_j=yz$ are obtained by concatenating canonical factorizations of $y$ and $z$. By \cref{cor:canonical-subword} any two canonical factorizations of $x_j$ are related by permutations of commuting reflections, so that  every canonical expansion of $\sigma$ can be reached from a canonical expansion of $\sigma'$ by a finite number of commuting swaps. Again, now claim \eqref{lem:marks1} holds by induction hypothesis.

In order to prove claim \eqref{lem:marks2} let $\sigma=[x_1\vert \cdots \vert x_k]$ be an exterior cell and
choose a canonical factorization of each term of the block sequence of $\sigma$ so that the resulting canonical expansion of $\sigma$ is the $n$-periodic sequence of reflections of a reachable word $(y_{i_j})_{j\in \mathbb Z}$, where we choose indices so that  the concatenation of the chosen canonical factorizations of the $x_i$ forms a segment starting at $y_{i_1}$. Consider $\tau=[y_{i_1}\vert \cdots \vert y_{i_n}]$. By \Cref{allsplit} $\tau$ is an exterior cell in the same equal-weight component as $\sigma$, and by \Cref{splitcells} $\tau\in \E$.
\end{proof}

\begin{remark}[The canonical partition] \label{lem:marks3} Let $\sigma=[x_1\vert \cdots \vert x_k]$ be a cell in $\E$ with associated $d$-periodic sequence $(x_i)_{i\in \mathbb Z}$. By \Cref{lem:marks}\eqref{lem:marks1} every canonical expansion of $\sigma$ is the sequence of reflections of a reachable word. This sequence of reflections  naturally splits into segments, each segment containing the members of the sequence that belong to the chosen canonical factorization of a certain $x_i$,
and the indices $i$ define a natural order on the blocks of this partition. By \Cref{cor:canonical-subword} the set of reflections in each segment is well-defined and does not depend on the chosen canonical factorizations, and the reflections in every segment are all distinct.
With \Cref{recoveringmarks}, we obtain an ordered partition of the set of marked reflections which is independent of the chosen canonical factorizations. We call this the \emph{canonical partition} associated to the block sequence $(x_i)_{i\in \mathbb Z}$. Each member of the block sequence indexes one of the partition blocks: we will say that \emph{the block $x_i$ contains the marked reflection $y_j$} if the latter is an element of the partition block indexed by $x_i$.
\end{remark}

\subsection{Base cells}
\label{sec:base-cells}
Recall that in an equal-weight component $\E$ we have a fixed initial word and, in particular, a fixed marked reflection $y_0$.

\begin{definition}[Base cell]\label{def:base-cell}
The \emph{base cell} of a fiber component in $\E$ with block sequence $(x_i)_{i\in \mathbb Z}$ of period $d$ is its lower cell $[x_{j+1}|\cdots|x_{j+d-1}]$ such that $x_j$ contains $y_0$. It is well-defined by \Cref{lem:marks3}.
We index the block sequence of the fiber component so that its base cell is $[x_1|\cdots|x_{d-1}]$, that is, so that $x_0$ contains~$y_0$.
\end{definition}

\begin{lemma}\label{lem:base}
Let $\CC$ and $\CC'$ be two distinct fiber components in $\E$ such that some cell of $\CC'$ is a codimension-one face of some cell of $\CC$.
Then the base cell of $\CC$ has a unique codimension-one face that lies in $\CC'$, and this is the base cell of $\CC'$.
\end{lemma}
\newcommand{\orb}[1]{\mathbf{o}_{#1}}
\begin{proof}
Let $(x_j)_{j\in\Z}$ be the block sequence of $\CC$, of period $d$, indexed as in \cref{def:base-cell}.
By \cref{lem:merges}, $\CC'$ is the fiber component of the sequence obtained by merging every translate of the pair of  consecutive terms $x_j$ and $x_{j+1}$, for some $0\le j\le d-1$.
Since all cells of $\E$ have the same weight, \cref{psi-otherfiber} gives $\Delta_{x_jx_{j+1}}=\Delta_{x_j}\sqcup\Delta_{x_{j+1}}$, so any canonical expansion of $\CC$ is also a canonical expansion of $\CC'$ in which the set of marked reflections of $x_jx_{j+1}$ is the union of those of $x_j$ and $x_{j+1}$.
Depending on the index of the merged blocks, we define a codimension-one face $\tau_0'$ of the base cell $\tau_0=[x_1|\cdots|x_{d-1}]$ of $\CC$ such that the block sequence of $\tau_0'$ is that of $\CC'$.
\begin{itemize}
\item If $j=0$, let $\tau_0':=[x_2|\cdots|x_{d-1}]$, whose product has left complement equal to $x_0x_1$;
\item if $1\le j\le d-2$, let $\tau_0':=[x_1|\cdots|x_jx_{j+1}|\cdots|x_{d-1}]$, whose product has left complement equal to $x_0$;
\item if $j=d-1$, let $\tau_0':=[x_1|\cdots|x_{d-2}]$, whose product has left complement equal to $x_{-1}x_0$.
\end{itemize}
In each case,
the left complement of $\pi(\tau_0')$ is the term of the merged sequence that contains $y_0$. Thus, $\tau_0'$ is the base cell of $\CC'$.
All other codimension-one faces of $\tau_0$ have block sequences that are obtained from $(x_i)_{i\in \mathbb Z}$ by merging a different orbit of pairs of consecutive terms: they cannot be contained in $\CC'$ because otherwise uniqueness of the canonical partition would be violated (\cref{lem:marks3}).
Faces of $\tau_0$ of higher codimension do not lie in $\CC'$, because $\eta$ takes smaller values on them.
\end{proof}

\begin{remark}[Matching inside exterior fiber components]
 Having defined a distinguished lower cell inside each fiber component $\CC\subseteq \E$, we can match all other cells of $\CC$ as in \cite[Section~7, proof of Theorem~7.9]{paolini2021proof} and \cite[Section~5.2 and Figure~11]{delucchi2024dual},
matching each upper cell with its face in $\CC$ farther from $\tau_0$. By \Cref{sec6:no-identifications}
\label{rem:fiber-matching}every directed path inside the fiber component moves toward $\tau_0$, so it is finite.
\end{remark}

\begin{definition}\label{def:poset-basecells}
The \emph{poset of base cells} of an equal-weight component $\E$ is the set of base cells of its fiber components, with the partial order generated by the codimension-one face incidences between them.
\end{definition}

\subsection{Transported roots and the polytope}
\label{sec:polytope}

We now give a criterion for when two adjacent orbits of marked reflections in a reachable word can be swapped.

Recall that reachable words are $n$-periodic, and so the marked reflections are partitioned into $n$  {\em orbits} so that every window contains one representative of each orbit. In particular, the window $y_1,\ldots,y_n$ of the initial word is a system of representatives for the orbits.
Note that the set of marked reflections in each orbit does not change with a periodic commuting swap, so the partition into orbits is invariant across $\E$.

\begin{definition}\label{def:transported}
The \emph{transported roots} are
\[
\gamma_1:=\alpha_{y_1},\qquad
  \gamma_i=y_1\cdots y_{i-1}\,\alpha_{y_i}\qquad\text{for } 1< i\le n.
\]
\end{definition}

\begin{lemma}
 We have the reduced factorization $w=r_{\gamma_{n}}\cdots r_{\gamma_1}$, and the $\gamma_i$ form a basis of $V$.
\end{lemma}
\begin{proof}
For every $1\leq i \leq n$ the reflection with root $\gamma_i$ is
$$
r_{\gamma_i}=(y_1\cdots y_{i-1})y_i(y_1\cdots y_{i-1})^{-1}.
$$
Thus $r_{\gamma_n}\cdots r_{\gamma_1}=y_1\cdots y_n=w$ is a reduced factorization.
The second claim follows from \Cref{rem:redced_is_basis}.
\end{proof}

\begin{definition}[The matrix $H$ and the graph $\Gamma$] For $i,j\in \{1,\ldots,n\}$ let
$$
H_{ij}:= B(\gamma_i,\gamma_j)
$$
i.e., $H$ is the matrix of $B$ in the basis of the transported roots.

Moreover, let $\Gamma$ denote the simple graph on the vertex set $\{1,\ldots,n\}$ with an edge $ij$ between vertices $i$ and $j$ if and only if $H_{ij}\neq 0$.
\end{definition}

\begin{lemma}\label{GammaConnected}
The graph $\Gamma$ is connected.
\end{lemma}
\begin{proof}
Suppose that the vertex set of $\Gamma$ is the union of two disjoint non-empty sets $A$ and $A'$, with no edge between them.
 Then $V$ is the $B$-orthogonal direct sum of the spans of the transported roots $\gamma_i$ with $i\in A$ and with $i\in A'$. Each reflection $r_{\gamma_i}$ preserves both summands, and so does their product $w$. Since $\lambda$ is a simple eigenvalue of $w$ (\cref{thm:axis}), the eigenvector $\varepsilon_+$ lies in one of the two summands, say in that of $A$. Then $f_+(\gamma_j)=B(\varepsilon_+,\gamma_j)=0$ for $j\in A'$, which contradicts \cref{lem:endpoint-signs}(1).
\end{proof}

\begin{lemma}\label{lem:transported}
Let $y_{i'}$ and $y_{j'}$ be two marked reflections that are adjacent in a reachable word. Then
$$
B(\alpha_{y_{i'}}, \alpha_{y_{j'}}) = -H_{{i}{j}},
$$
where $1\leq i,j\leq n$ and $y_{i'}$ is in the orbit of $y_i$, $y_{j'}$ in the orbit of $y_j$.
In particular, two adjacent marked reflections can be exchanged by a periodic commuting swap if and only if the entry of $H$ corresponding to their orbits vanishes.
\end{lemma}
\begin{proof}
Consider a reachable word $(y_{i_m})_{m\in \mathbb Z}$. We claim that there are elements $u_m\in W$ for $m\in\mathbb Z$ such that
$$
\textrm{(1)} \; u_{m+1}=u_m y_{i_m},\qquad
\textrm{(2)} \; u_m\alpha_{y_{i_m}}=\gamma_{\overline{i_m}}$$
where for an integer $i\in \mathbb Z$ we write $\overline{i}\in \{1,\ldots,n\}$ for the representative of the class of $i$ modulo $n$ and $k_i$ for the unique integer with $i=\overline{i}+k_i n$.

Once this claim is proved, for two consecutive marked reflections $y_{i_m}$ and $y_{i_{m+1}}$ we will have
\begin{align*}
B(\alpha_{y_{i_m}},\alpha_{y_{i_{m+1}}}) &=
-B(y_{i_{m}}\alpha_{y_{i_m}},\alpha_{y_{i_{m+1}}})=
-B(\alpha_{y_{i_m}},y_{i_{m}}\alpha_{y_{i_{m+1}}})\\
&=
-B(u_m\alpha_{y_{i_m}},u_my_{i_{m}}\alpha_{y_{i_{m+1}}})\\
&=-B(u_m\alpha_{y_{i_m}},u_{m+1}\alpha_{y_{i_{m+1}}})=
-B(\gamma_{\overline{i_m}},\gamma_{\overline{i_{m+1}}})\\ &=
-H_{\overline{i_m}\,\overline{i_{m+1}}}
\end{align*}
as required, where we use orthogonality of elements of $W$ with respect to $B$ and, in the third line, properties (2) and (1).

We are left with proving the claim, which we will do by induction on the number of periodic commuting swaps necessary to reach the given reachable word. If $(y_{i_m})_{m\in \mathbb Z}$ is the initial word, i.e., $i_m=m$ for all $m\in \mathbb Z$, then, by \Cref{lem:horizontal} for every $m$ we can take $u_m=w^{k_m}$ if $\overline{m}=1$ and $u_m=y_1\cdots y_{\overline{m}-1}w^{k_m}$ otherwise. Now suppose (1) and (2) hold
and let the reachable word $(y_{j_m})_{m\in \mathbb Z}$ be obtained from $(y_{i_m})_{m\in \mathbb Z}$ by a periodic commuting swap. We can choose indexing such that $j_1=i_{2}$ and $j_{2}=i_1$, so that $y_{j_m}=y_{i_{m+1}}$ if $\overline{m}=1$, $y_{j_m}=y_{i_{m-1}}$ if $\overline{m}=2$, and $y_{j_m}=y_{i_{m}}$ otherwise.
Let $\widetilde{u}_{m+1}:=u_{m}y_{i_{m+1}}$ if $\overline{m}=1$ and $\widetilde{u}_{m+1}=u_{m+1}$ otherwise. We complete the proof by showing that the sequence of elements $\widetilde{u}_m$ satisfies (1) and (2) for the word $(y_{j_m})_{m\in \mathbb Z}$. This is clear if $\overline{m}\not \in \{1,2\}$.

If $\overline{m}=1$, using the definitions we see immediately
$\widetilde{u}_{m}y_{j_{m}}=u_my_{i_{m+1}}=:\widetilde{u}_{m+1}$, and we can compute
$$\widetilde{u}_{m}\alpha_{y_{j_{m}}}=u_m\alpha_{y_{i_{m+1}}}=u_my_{i_m}y_{i_m}\alpha_{y_{i_{m+1}}}=u_{m+1}\alpha_{y_{i_{m+1}}}=\gamma_{\overline{i_{m+1}}}=\gamma_{\overline{j_{m}}},$$
where the third equality uses orthogonality of the roots of $y_{i_{m}}$ and $y_{i_{m+1}}$.

If $\overline{m}=2$, using commutativity of $y_{i_{m-1}}$ and $y_{i_{m}}$ we have
$$\widetilde{u}_{m}y_{j_{m}}=u_{m-1}y_{i_{m}}y_{i_{m-1}}=
u_{m-1} y_{i_{m-1}}y_{i_{m}}
= u_{m+1} = \widetilde{u}_{m+1}$$
and again with orthogonality of the roots of $y_{i_{m-1}}$ and $y_{i_{m}}$:
$$\widetilde{u}_{m}\alpha_{y_{j_{m}}} = u_{m-1}y_{i_{m}}\alpha_{y_{i_{m-1}}}
= u_{m-1}\alpha_{y_{i_{m-1}}}
= \gamma_{\overline{i_{m-1}}}=\gamma_{\overline{j_{m}}},
$$
completing the required check.
\end{proof}

\def\nonso{\mathcal H}
\def\aba{\widetilde{\mathcal A}_{n-1}}

\begin{definition}[Heights and words]
\label{heights-words}
Any given point $h=(h_1,\ldots,h_n)\in \mathbb R^n$ with $h_1+\ldots +h_n=0$ assigns to every marked reflection $y_{i+kn}$ the {\em height} $h_i+k$, where $1\leq i \leq n$ and $k\in \mathbb Z$.
We say that two marked reflections \emph{tie at $h$} if they have the same height.

Any choice of $h$ defines a bi-infinite word of marked reflections, called the \emph{$h$-word}, defined uniquely  by listing the marked reflections so that $y_{i+kn}$ precedes $y_{j+ln}$ if  their heights are ordered accordingly, i.e., $h_i+k<h_j+l$, or if they tie at $h$ and $i+kn < j+ln$ (i.e., they are listed in the order of their marks).
\end{definition}

Recall the \emph{affine Coxeter arrangement of type $\widetilde{A}_{n-1}$}, which we will denote by $\aba$, defined on the subspace $\nonso$ of all $h\in \mathbb R^n$ with $h_1+\ldots+h_n=0$ by the hyperplanes of equation $h_i-h_j = k$ for $1\leq i<j\leq n$ and $k\in \mathbb Z$. The chambers of this arrangement are called \emph{alcoves}: they are $(n-1)$-dimensional simplices and they triangulate the subspace $\nonso$.

\begin{definition}[Word of the alcove]
Let $h=(h_1,\ldots,h_n)\in \mathbb R^n$ be contained in the interior of an alcove. Then the heights of all marked reflections are pairwise distinct, and the $h$-word is called the \emph{word of the alcove}. It is apparent that different choices of $h$ in the interior of the same alcove give the same word.
\end{definition}

\begin{remark}[Alcove of the word] \label{AOW}
Consider a bi-infinite, $n$-periodic word $(y_{i_j})_{j\in \mathbb Z}$ (i.e., ${i_{j+n}}=i_j+n$ for all $j$ and every mark $1\leq i\leq n$ appears exactly once).
For $1\leq i \leq n$ let $m_i$ be the position of $y_i$ in the word (i.e., $i_{m_i}=i$) and write $M=\frac{1}{n}(m_1+\ldots + m_n)$ for the average of the $m_i$. Consider the point $h$ defined by
$$
h_i:=\textstyle\frac{1}{n}(m_i - M)
$$
for all $i=1,\ldots,n$. The induced heights of marked reflections are all distinct, so $h$ lies in the relative interior of an alcove, which we call the \emph{alcove of the word} $(y_{i_j})_{j\in \mathbb Z}$. We claim that the word of the alcove containing $h$ is $(y_{i_j})_{j\in \mathbb Z}$. To this end suppose that for some $1\leq i,j\leq n$ and some $k,l\in \mathbb Z$ the marked reflection $y_{i+kn}$ comes before $y_{j+ln}$ in the given word, i.e.,  $m_{i}+kn<m_j +ln$. This is equivalent to the inequality of the following computation
$$
h_i + k < h_i + \textstyle\frac{m_j-m_i}{n} + l = \textstyle\frac{1}{n}(m_i - M) + \textstyle\frac{m_j-m_i}{n} + l =
\textstyle\frac{1}{n}(m_j - M) +l=h_j+l
$$
and, thus, to the fact that at $h$ (and hence in the interior of the alcove of the word) the height of $y_{i+kn}$ is less than the height of $y_{j+ln}$.
\end{remark}

\begin{lemma}[Crossing a wall]\label{lem:wcross}
For all $1\leq i<j\leq n$, $k,m\in \mathbb Z$, the reflections $y_{i+kn}$ and $y_{j+(k+m)n}$ tie at a point $h\in \nonso$ if and only if $h$ is a point of the hyperplane $h_i-h_j=m$ of $\aba$. If $h$ is generic in this hyperplane, then:
\begin{enumerate}
\item The words of the two alcoves that contain $h$ in their closure differ by a periodic swap of all $y_{i+kn}$ and $y_{j+(k+m)n}$ for $k\in \mathbb Z$. Moreover, $y_{i+kn}$ and $y_{j+(k+m)n}$ are adjacent in the words of both alcoves.
\item If the word of either of the alcoves containing $h$ in their closure is reachable, then the value of $B$ on the positive roots of $y_{i+kn}$ and $y_{j+(k+m)n}$ equals $-H_{ij}$.
\end{enumerate}
\end{lemma}
\begin{proof}
By \Cref{heights-words}, the height of $y_{i+kn}$ is smaller than or equal to the height of $y_{j+(k+m)n}$ if and only if $h_i\leq h_j+m$. From this the first claim follows immediately. By genericity the point $h$ is contained only in the hyperplane $h_i-h_j=m$. Passing to an alcove on either side of this hyperplane resolves the tie in the two possible ways and keeps all other inequalities between heights. This proves (1), from which (2) follows by \Cref{lem:transported}.
\end{proof}

\begin{lemma}[An alcove's walls]\label{lem:awalls}
Fix a pair of consecutive terms of the word of some alcove.

Then, there is a wall of the alcove of the word on which the given pair of terms ties. Moreover,  the alcove is on the same side as the alcove of the initial word with respect to the wall if and only if the chosen terms appear in the order of their marks.
\end{lemma}
\begin{proof}
Let $y_{i+kn}$, $y_{j+ln}$ be two
terms in the given word, where $1\leq i,j\leq n$ and $k,l\in\mathbb Z$, let $h$ be the point defined in \Cref{AOW}
in the interior of the alcove of the given word. A computation similar to that in
\Cref{AOW} shows that $h_j-h_i+l-k\geq\frac{1}{n}$, with equality if and only if $y_{i+kn}$, $y_{j+ln}$ are consecutive.

Thus, if $y_{i+kn}$ and $y_{j+ln}$ are consecutive,  the point
$h(t)$ obtained from $h$ by adding $\frac{t}{2n}$ to $h_i$ and subtracting it from $h_j$
is in the interior of the alcove of the given word for $0\leq t<1$. Moreover, $h(1)$  lies on no hyperplane of $\aba$ except
the hyperplane $h_j-h_i=k-l$, which then must support
a wall of the alcove on which $y_{i+kn}$ and $y_{j+ln}$ tie.
By \Cref{lem:wcross}, the line segment from $h$ to any point in the alcove of the initial word misses the hyperplane $h_j-h_i=k-l$ if and only if $y_{i+kn}$ precedes $y_{j+ln}$, i.e., these marked reflections appear in the order of their marks at $h$.
\end{proof}

\begin{proposition}\label{wall-bijection}
Let $A$ be an alcove. The map sending each pair of consecutive terms of the word of $A$ to the wall on which they tie induces a bijection between orbits of pairs of consecutive terms of the word and walls of $A$.
\end{proposition}
\begin{proof}
By \Cref{lem:awalls} for every pair of consecutive terms in the word there is a wall of $A$ on which these terms (and all their translates) tie: so the map is well-defined from orbits of adjacent pairs to walls of $A$. Moreover, by Lemma~\ref{lem:wcross} different orbits of adjacent pairs tie on
different hyperplanes, so the map is injective. Bijectivity follows from cardinality reasons, since $A$ has as many walls as there are orbits of pairs of adjacent terms in the word (namely $n$).
\end{proof}

We now proceed toward a geometric model for the poset of base cells, which will allow us to apply the theory of shellability in order to complete the proof of the collapse of $K_W$ onto $\Klong$. This model is based on the polytope we define next, which is an {\em alcoved polytope} in the sense of Lam and Postnikov \cite{lam2018alcoved}.

\begin{definition}
Let $Q$ be the subset of all points $h\in\nonso$ such that
\begin{equation}\label{eq:polytope}
  0\le h_j-h_i\le1\qquad\text{for every edge } ij \text{ of } \Gamma \text{ with } i<j.
\end{equation}
\end{definition}

\begin{lemma}\label{prop:polytope}
The set $Q$ is a convex polytope of dimension $n-1$.
It is the union of the closed alcoves of the reachable words, and these closed alcoves are the maximal simplices of a triangulation of $Q$.
\end{lemma}
\begin{proof}
The set $Q$ is convex.
It is bounded, because $\Gamma$ is connected by \Cref{GammaConnected}, so that $|h_i-h_j|$ is at most the distance from $i$ to $j$ in $\Gamma$, and $\sum_ih_i=0$.

Let $ij$ be an edge of $\Gamma$ with $i<j$. By \cref{lem:transported}, no periodic commuting swap can exchange any pair of reflections from the orbits of $y_i$ and $y_j$. Thus $y_{i+kn}$, $y_{j+kn}$ and $y_{i+(k+1)n}$ appear in this order in every reachable word, as in the initial word. This means that $h_i<h_j<h_i+1$ for every $h$ in the interior of the alcove of any reachable word. So the alcoves of all reachable words lie in $Q$. In particular, since the initial word is reachable, $Q$ contains at least one alcove and thus has dimension $n-1$.

Since the defining hyperplanes for $Q$ are a subset of the hyperplanes of $\aba$,
$Q$ is a union of closed alcoves. We have to prove that $Q$ only contains alcoves of reachable words. It is enough to show that, for any chosen point $h$ in the interior of an alcove in $Q$, the $h$-word is reachable. To this end, consider a point $h'$ in the interior of the alcove of the initial word. The  line segment $L$ joining $h$ to $h'$ meets only finitely many hyperplanes of $\aba$ and, by perturbing $h'$ if necessary, we may assume that it meets every hyperplane in a distinct point. Thus, by \Cref{lem:wcross}(1) the words of the two alcoves traversed by $L$ before and after the intersection point $p$ of the line segment with a hyperplane with equation $h_i-h_j=m$  differ by a periodic swap.
Since $Q$ is convex, $L$ is contained in the interior of $Q$, and in particular so is $p$: this implies that $\Gamma$ has no edge from $i$ to $j$ (such an edge forbids $h_i-h_j$ from being an integer in the interior of $Q$). Thus $H_{ij}=0$ and, by \Cref{lem:wcross}(2), the swapped marked reflections commute, so that if either of the two words is reachable, then the other is as well. Now since the word at $h'$ is the initial word, reachable by definition, then so are all words of points in the segment and, in particular, the word of the alcove of $h$.
\end{proof}

\begin{definition}[Tied segments]
For every given $h\in \nonso$, the marked reflections of any fixed height form a segment of the $h$-word. We obtain an ordered partition $(Z_j)_{j\in\mathbb Z}$ of the set of marked reflections, indexed in increasing order of height and defined up to a shift in the indexing. The $Z_j$ are called {\em tied segments} of $h$. The {\em orbit} of a segment $y_{i_1},\ldots ,y_{i_l}$ is the set of all segments $(\varphi^{k}(y_{i_1}),\ldots ,\varphi^{k}(y_{i_l}))=(y_{i_1+kn},\ldots,y_{i_l+kn})$ where $k\in \mathbb Z$.
\end{definition}

\begin{lemma}\label{SegWin}
If $h\in Q$ then the $h$-word is reachable and the closure of its alcove contains $h$. Moreover, every tied segment of the $h$-word is contained in a window, and so the product of its marked reflections, in word order, is a reduced factorization.
\end{lemma}
\begin{proof}
Every tied segment of the $h$-word has at most $n$ elements, because the heights of two distinct marked reflections of the same orbit differ by a nonzero integer. Now let $h\in Q$. All claims follow once we prove that the $h$-word is reachable and the closure of its alcove contains $h$.

To this end consider the segment joining $h$ with any point $p$ in the interior of the alcove of the initial word. By local finiteness of $\aba$, this segment meets finitely many hyperplanes. Since $p$ is in an alcove, the segment is not contained in any hyperplane. Thus, all points close enough to $h$ in the open segment are contained in a common alcove that is on the same side as $p$ with respect to all hyperplanes containing $h$, and on the same side as $h$ with respect to every hyperplane not containing $h$. Hence the word of the new alcove keeps the ordering of the non-tied pairs in the $h$-word, and resolves all ties of the $h$-word according to their order in the initial word, i.e., in the order of their marks, which is the order in which the elements in tied segments are ordered in the $h$-word by definition. Thus, the word of the new alcove equals the $h$-word. Since $Q$ is a convex union of closed alcoves, the new alcove is in $Q$, hence its word is reachable by \Cref{prop:polytope}. By construction, the new alcove contains $h$ in its closure.
\end{proof}

\begin{definition}\label{TQP} Let $\tri{Q}$ denote the triangulation of $Q$ given by the closed alcoves. We regard $\tri{Q}$ as a set of closed simplices in $\mathbb R^n$, partially ordered by inclusion.

\end{definition}

\begin{remark} For all $F\in \tri{Q}$, every $h$ in the relative interior of $F$ gives the same $h$-word and the same tied segments. We can then speak of the sequence of tied segments ``of $F$.''
\end{remark}
\begin{lemma}\label{dim:F}
The dimension of every $F\in \tri{Q}$ is one less than the number of orbits of the associated tied segments.
\end{lemma}
\begin{proof}
Pick a point $h$ in the relative interior of $F$. By  Lemma~\ref{SegWin},
the $h$-word is the word of an alcove $A$ of which $F$ is a face.

Recall the bijection between walls of $A$ and orbits of pairs of consecutive marked reflections in the $h$-word (which is the word of $A$) from \Cref{wall-bijection}: a wall of $A$ contains $F$ if and only if the corresponding marked reflections tie at $h$, i.e., they lie in the same tied segment of $F$. If $F$ has $d$ orbits of tied segments, of sizes $m_1,\ldots,m_d$, then exactly $\sum (m_i-1) = (\sum m_i) - d = n-d$ orbits of consecutive pairs lie in the same tied segment of $F$.
So the codimension of $F$ in $\nonso$ is $n-d$, hence the dimension of $F$ is $(n-1)-(n-d)=d-1$.
\end{proof}

\begin{lemma}
\label{FfromZ} Every $F\in \tri{Q}$ is uniquely determined by its sequence of tied segments.
\end{lemma}
\begin{proof}

Let
$(Z_a)_{a\in\mathbb Z}$ be the sequence of tied segments of $F$. By definition, the sequence is
indexed so that the height at any $h$ in the relative interior of $F$ weakly increases along the sequence, and is constant in every $Z_a$.

For every $1\le i<j\le n$ and $m\in\mathbb Z$, the heights of
$y_i$ and $y_{j+mn}$ are $h_i$ and $h_j+m$, respectively.
Hence, if $y_i\in Z_a$ and $y_{j+mn}\in Z_b$, then
\[
  \operatorname{sgn}(h_i-h_j-m)
  =\operatorname{sgn}(a-b).
\]
Thus the sequence of tied segments determines, for every
hyperplane of $\aba$, whether $h$ lies
on the hyperplane or on either of its two sides. This uniquely determines the relatively open face of the
arrangement containing any $h$ in the relative interior of $F$, and hence $F$ itself.
\end{proof}

\begin{definition}\label{def:posF}
A face $F\in \tri{Q}$ is called {\em positive} if two marked reflections $y_i$, $y_j$ with $B(\alpha_{y_i},\alpha_{y_j})>0$ tie in the height associated to some $h$ in the relative interior of $F$. We let $\PP\subseteq \tri{Q}$  denote the subset of positive faces.
\end{definition}

\begin{remark}\label{rem:Psubcomplex}
The definition of positive face does not depend on the choice of $h$ in the relative interior of the face. Moreover, $\PP$ is a subcomplex of $\tri{Q}$. Indeed, if $F$ is positive then all faces of $F$ are positive as well, as points of the boundary of $F$ are contained in a strictly bigger set of hyperplanes of $\aba$, hence have a strictly bigger set of pairs of tied marked reflections.
\end{remark}

\begin{lemma}\label{lem:not-in-P}
Let $F\in \tri{Q}$. Then,
\begin{enumerate}
\item $F\in \tri{Q}\setminus \PP$ if and only if the marked reflections of each tied segment of $F$ form a canonical factorization of its product;
\item If $F\in \tri{Q}\setminus \PP$, then $F$ has at least two orbits of tied segments.
\end{enumerate}
\end{lemma}
\begin{proof}
For part (1), unwrapping the definition of $\PP$ we see that $F$ fails to be in $\PP$ if and only if $B(\alpha_{y_i},\alpha_{y_j})\leq 0$ for every pair $y_i,y_j$ of marked reflections in the same tied segment. Now \Cref{SegWin,cor:canonical-subword} prove the claim.

 For part (2) suppose by way of contradiction that $F$ has only one orbit of tied segments. Since the tied segments partition the marked reflections, each tied segment must contain one representative for every orbit of marked reflections, so each tied segment is a window. Thus,
 by (1) the elements of every segment give a canonical factorization of $w$ into horizontal reflections: by \Cref{sec6:horizontal-canonical,def:exterior} then {all} reflections below $w$ would be horizontal: but the first simple reflection $s_1$ is below $w$ and is vertical.
\end{proof}

\begin{lemma}\label{lem:pf}
Consider two marked reflections in different orbits and such that the associated reflections do not commute. Then the hyperplane on which they tie supports a facet of $Q$ if and only if there is a reachable word in which the two marked reflections
 appear in adjacent positions.
\end{lemma}
\begin{proof}
Without loss of generality write $y_{i+kn}$, $y_{j+ln}$, with $1\leq i,j\leq n$, $k,l\in \mathbb Z$ and $i+kn<j+ln$ for the two non-commuting marked reflections of the claim.
Suppose that there is a reachable word in which $y_{i+kn}$, $y_{j+ln}$
 appear in adjacent positions and in the order of their marks by \Cref{lem:reachable}(2). By \Cref{lem:transported} then $H_{ij}\neq 0$ and so $\Gamma$ has an edge $ij$.  The alcove of the word is contained in $Q$, and by \Cref{lem:awalls} the two given marked reflections tie on one of its walls. This wall is then part of the ($(n-2)$-dimensional) intersection of $Q$ with a hyperplane of the form $h_i-h_j=m$ for some $m$. Since $ij$ is an edge of $\Gamma$, by definition of $Q$ no such hyperplane cuts the interior of $Q$, therefore the interior of $Q$ is on one side of the hyperplane, i.e., the hyperplane supports a facet of $Q$.

 Conversely, suppose that $y_{i+kn}$, $y_{j+ln}$ tie on a hyperplane $L$ that supports a facet of $Q$. Then we can choose an alcove $A$ in $Q$ with a wall contained in $L$ and consider its (reachable) word. In this word the reflections $y_{i+kn}$, $y_{j+ln}$ are adjacent by \Cref{lem:wcross}(1).
\end{proof}
\begin{definition}\label{equiv-positive}
A facet of $Q$ is {\em positive} (resp. {\em negative}) if $B(\alpha_{y_i},\alpha_{y_j})>0$ (resp.~$B(\alpha_{y_i},\alpha_{y_j})<0$), where $y_i,y_j$ are  two marked reflections that tie on the hyperplane supporting the given facet.
\end{definition}
\begin{remark} There are infinitely many pairs of marked reflections that tie on any given hyperplane: indeed, a whole orbit of pairs. The sign statement of \Cref{equiv-positive} does not depend on the chosen pair, since $B$ is $w$-invariant.
\end{remark}

\begin{proposition}\label{lem:positive-facets}
The set $\PP$ consists of all simplices of $\tri{Q}$ that are contained in some positive facet of $Q$.  In particular, $\PP$ is a triangulation of part of the boundary of $Q$.
\end{proposition}
\begin{proof}
Let $F\in \tri{Q}$ and call a pair of marked reflections $y_i$, $y_j$ {\em positive} if $B(\alpha_{y_i},\alpha_{y_j})>0$.

If $F$ is contained in a positive facet of $Q$, then  $F\in\PP$ by \Cref{def:posF,TQP}. If $F\in \PP$ then fix a reachable word whose closed alcove contains $F$, and a tied segment $Z_m$ of $F$ that contains a positive pair of marked reflections. Since the tied segment is contained in a window, by \cref{lem:adjacent-positive} after a finite number of periodic commuting swaps of marked reflections in the segment we obtain a new reachable word in which some positive pair $y_i$, $y_j$ of marked reflections of $Z_m$ is adjacent. The alcove of this new word still contains $F$ in its closure, since  all members of $Z_m$ have the same height in $F$, and, by \Cref{lem:awalls} it has a wall on which $y_i$ and $y_j$ tie. Then $F$ is contained in this wall and, by \Cref{lem:pf}, in a positive facet of $Q$.
\end{proof}

\subsection{Faces of the polytope and base cells}
\label{sec:faces-base-cells}

Consider $F\in\tri{Q}\setminus\PP$, fix $h_F$ in the relative interior of $F$ and let $(Z_j)_{j\in \mathbb Z}$ be the sequence of tied segments associated to $h_F$, indexed so that $Z_0$ contains $y_0$. Note that neither the $h_F$-word nor the sequence of tied segments depends on the choice of $h_F$.
\begin{definition}[Block sequence of $F$]
For every $j\in \mathbb Z$ let $x_j$ be the product of the elements of $Z_j$ in the order of the $h_F$-word. We call $(x_j)_{j\in \mathbb Z}$ the {\em block sequence of $F$}.
\end{definition}

\begin{lemma}\label{lem:Fblocks} The block sequence of every $F\in \tri{Q}\setminus \PP$ is a $d$-periodic sequence of exterior elements,
where $d$ is the number of orbits of tied segments in the sequence $(Z_j)_{j\in \mathbb Z}$.
\end{lemma}
\begin{proof}
If $d$ is as in the claim, then for every $j\in \mathbb Z$ the segment  $Z_{j+d}$ is the translate of $Z_j$, thus  $x_{j+d}=\varphi(x_j)$. Consider a sequence $Z_{j},Z_{j+1},\ldots,Z_{j+d-1}$ of consecutive terms. This is a system of representatives of the orbits of tied segments, so its union
is a system of representatives for the orbits of marked reflections. In particular it has $n$ elements, one for each orbit, hence it contains the elements of a window of the $h_F$-word. Since $F\in \tri{Q}$, by \Cref{SegWin} the $h_F$-word is reachable and so every window in it is a reduced factorization of $w$.
 In particular, the product of any $d$ consecutive terms of $(x_i)_{i\in \mathbb Z}$ equals $w$. This shows that $(x_i)_{i\in \mathbb Z}$ is a $d$-periodic sequence. All $x_i$ are exterior by \cref{sec6:horizontal-canonical}, because their canonical simple systems consist of horizontal roots, by \cref{lem:not-in-P}(1).
\end{proof}

\begin{definition}[Cells over $F$, $\tau_0(F)$] The \emph{cells over $F$} are the cells in the fiber component $\CC_F$ defined from the block sequence of $F$ as in \Cref{def:periodicsequence}. We write $\tau_0(F)$ for the base cell of $\CC_F$.
\end{definition}

\begin{lemma}\label{lem:over-faces}
For every $F\in \tri{Q}\setminus\PP$, the fiber component of the cells over $F$ is in $\E$, and the  base cell $\tau_0(F)$ has the dimension of $F$.
Moreover, every fiber component in $\E$ arises in this way from exactly one $F$.
\end{lemma}
\begin{proof}
The fiber component $\CC_F$ is exterior by \cref{lem:Fblocks,prop:exterior}. The $h_F$-word is reachable by \Cref{SegWin}, and each tied segment $Z_j$ is a canonical factorization of $x_j$, by \Cref{lem:not-in-P}(1). Then, every cell in $\CC_F$ is in $\E$ by \cref{lem:marks}(2).
The dimension of $F$ is $d-1$ by \Cref{dim:F}, and this equals the dimension of $\tau_0(F)$ since the latter is a lower cell in a fiber component defined by a $d$-periodic block sequence.

Conversely, consider a cell $\sigma$ in $\E$ with block sequence $(x_i)_{i\in \mathbb Z}$ of period $d$. Then, $d>1$ since otherwise $x_i=w$ for all $i$ and $\sigma$ is not exterior.
Choose a canonical expansion of $\sigma$. By \cref{lem:marks}(1), up to an index shift this gives a reachable word of marked reflections: call $A$ the alcove of this word.
For every $j\in \mathbb Z$ let $Z_j$ be the segment of the word of $A$ given by the chosen canonical factorization of $x_j$.
The bijection of \Cref{wall-bijection}
sends orbits of pairs of consecutive terms contained in some $Z_j$ to a set of $n-d$ walls of $A$. Since $A$ is a simplex, these walls intersect in a
 face $F$ of $A$, which is non-empty since $d>1$, and no other wall contains $F$. By \Cref{prop:polytope}, $F\in \tri{Q}$ since $A$ is the alcove of a reachable word.

Now pick $h$ in the relative interior of $F$, so two consecutive terms of the word
of $A$ tie at $h$ if and only if they lie in the same $Z_j$. Heights at $h$
are weakly increasing along the word of $A$, so the tied segments of $F$ are exactly
the sets $Z_j$. The word of $A$ is reachable by definition and the $h$-word is reachable by \Cref{SegWin} since $F\subseteq Q$, so
non-commuting marked reflections appear in the same order in both words by
\Cref{lem:reachable}(2). This shows that the product of $Z_j$ is the same (and equals $x_j$) in the order of the $h$-word as in the order of the word of $A$. In the latter word, each $Z_j$ is a canonical factorization, hence
$F\notin\mathscr P$ by \Cref{lem:not-in-P}(1). Thus, $\sigma\in\CC_F$.

For the uniqueness claim note that the sequence $(Z_j)_{j\in \mathbb Z}$ of tied segments of
$F$ is the canonical partition of $\mathcal C_F$ as in \Cref{lem:marks3}, and in particular it is
determined by the fiber component. The claim now follows because by \Cref{FfromZ} the ordered sequence $(Z_j)_{j\in \mathbb Z}$ determines $F$.
\end{proof}

\begin{proposition}\label{prop:base-iso}
The assignment $F\mapsto\tau_0(F)$ from the poset of simplices of $\tri{Q}\setminus \PP$ to the poset of base cells of $\E$ preserves dimension and defines an isomorphism of posets.
In particular, $\E$ consists of finitely many fiber components.
\end{proposition}

\begin{proof}
By \cref{lem:over-faces}, the stated map is a bijection that preserves dimensions. This already implies that $\E$ has finitely many fiber components, because $\tri{Q}$ has finitely many simplices.

 We have to show that this map and its inverse are order-preserving. Let $F,G\in \tri{Q}\setminus \PP$. Since $\PP$ is a subcomplex (by \Cref{rem:Psubcomplex}), the interval $[F,G]$ in the poset of faces of $\tri{Q}$ does not meet $\PP$. Therefore, it is enough to consider the case of covering relations. Let $F,G\in\tri{Q}\setminus \PP$, let $(Z_i)_{i\in\mathbb Z}$ be the sequence of tied segments of $G$, let $(x_j)_{j\in \mathbb Z}$ be the block sequence of $\CC_G$, and let
 $d$ be their period (we have $d\geq 2$ by \cref{lem:not-in-P}(2)). We claim that
\begin{itemize}
\item[($*$)] $F\lessdot G$ if and only if, for some $j\in\mathbb Z$, the sequence
of tied segments of $F$ is obtained from $(Z_i)_{i\in\mathbb Z}$ by merging every
translate of the pair $Z_j$, $Z_{j+1}$.
\end{itemize}
Indeed, let $A\in\tri{Q}$ be an alcove containing $G$. Then $F\lessdot G$ if and only if $F$ is the intersection of $G$ with one further wall of $A$. By \Cref{wall-bijection}, such walls correspond bijectively to the orbits of pairs of consecutive terms of the word of $A$ that are contained in two consecutive segments $Z_j$, $Z_{j+1}$. Intersecting with one such wall merges this pair of segments (and all its translates). By dimension reasons, all codimension-one faces of $G$ arise this way. By \Cref{FfromZ} the claim follows.

 \begin{itemize}
 \item[-] Suppose $F\lessdot G$, let $j$ be as in ($\ast$) and pick $h_F$, $h_G$ in the relative interior of $F$, resp.\ $G$. Then the $h_F$-word and the $h_G$-word are both reachable by \Cref{SegWin}, so by \cref{lem:reachable}(2) the product of
$Z_j\cup Z_{j+1}$ in the order of the $h_F$-word is $x_jx_{j+1}$. Now the cell $[x_jx_{j+1}\vert \cdots \vert x_{j+d-1}]\in\CC_F$ is a codimension-one face of $[x_j\vert x_{j+1}\vert \cdots \vert x_{j+d-1}]\in \CC_G$, and $\CC_G\neq \CC_F$ since they have different periods. By \Cref{lem:base} we have $\tau_0(F)\lessdot \tau_0(G)$.
 \item[-] Suppose $\tau_0(F)\lessdot \tau_0(G)$. Since both are base cells, they lie in different fiber components.

 By \Cref{lem:merges} then there is $j\in \mathbb Z$ such that the block sequence of $\CC_F$ is obtained from  $(x_i)_{i\in \mathbb Z}$ by multiplying (every translate of) the pair $x_j$, $x_{j+1}$ into a new block. Since both cells are in $\E$, they have the same weight, so $\Delta_{x_jx_{j+1}}=\Delta_{x_j}\sqcup\Delta_{x_{j+1}}$ by \cref{psi-otherfiber}. Let $F'\lessdot G$ be the face whose tied segments are obtained by merging the
translates of $Z_j$ and $Z_{j+1}$.

By \cref{lem:not-in-P}(1), the roots of the marked reflections in $Z_j$ and $Z_{j+1}$ are the elements of $\Delta_{x_j}$ and $\Delta_{x_{j+1}}$, so those of $Z_j\cup Z_{j+1}$ are the elements of $\Delta_{x_jx_{j+1}}$. Hence $F'\notin\PP$, again by \cref{lem:not-in-P}(1). As
above, the block sequence of $\CC_{F'}$ is obtained by merging $x_j$ and $x_{j+1}$,
so $\CC_{F'}=\CC_F$, and $F'=F$ follows by \cref{lem:over-faces}.
\end{itemize}
 \end{proof}

\section{The collapse onto the long subcomplex}

\label{sec:collapse-long}

The aim of this section is to prove that $K_W \searrow K_W^{\mathrm{long}}$
when $W$ is irreducible, infinite, and non-affine. Fix an equal-weight
component $\mathcal E$ of the exterior cells. The matching constructed
in Section~6 leaves exactly one cell unmatched in each fiber component, namely
its base cell $\tau_0$, which is a lower cell. By
Proposition~\ref{prop:base-iso}, the poset of these base cells, ordered
by the face relation, is isomorphic to the poset of non-empty simplices
of the alcove triangulation of $Q$ that are not contained in $P$.
Here $P$ is the union of the closed positive facets of $Q$
(\cref{lem:positive-facets}).

To collapse this triangulation onto $P$, we seek a point $h^*$
outside $Q$ from which precisely the negative facets are visible.
These visibility conditions amount to a system of strict inequalities
in the height coordinates.
We prove the compatibility of these inequalities, as well as the existence of negative facets, in terms of certain conditions on the \textit{facet graph}.
The closed alcoves, ordered from back to front as seen from $h^*$, form a shelling of $Q$ relative to~$P$.
Removing them in reverse order gives the desired collapse and hence a complete acyclic matching on the simplices of $Q$ not contained in~$P$.
Lifting the matched pairs to the base cells completes
the matching on $\mathcal E$. Combining these matchings over all
equal-weight components gives the desired collapse.

\subsection{The activity and facet graphs}
\label{sec:activity-comparison-graph}

As in \cref{sec:filtering}, we fix an initial word of marked reflections $(y_i)_{i \in \Z}$ for the equal-weight component $\E$.
The reachable words are obtained from the initial word by finitely many periodic commuting swaps, and two marked reflections $y_i$ and $y_j$ with $i<j$ form an active pair $(y_i,y_j)$ if they are adjacent in some reachable word.
We first define a directed graph on the marked reflections that encodes information about active pairs.

\begin{definition}\label{def:activity-graph}
The \emph{activity graph} $\widetilde{\mathcal D}$ is the directed graph whose vertices are the marked reflections $(y_i)_{i \in \Z}$, with one arc for each active pair $(y_i,y_j)$ with $i<j$ and $B(\alpha_{y_i},\alpha_{y_j})\neq0$.
The arc is directed forward, namely $y_i \to y_j$, if $B(\alpha_{y_i},\alpha_{y_j})>0$ (\emph{positive arc}); it is directed backward, namely $y_i\leftarrow y_j$, if $B(\alpha_{y_i},\alpha_{y_j})<0$ (\emph{negative arc}).
\end{definition}

The following lemma records basic properties of $\widetilde{\mathcal{D}}$ that descend from results in \cref{sec:filtering}.

\begin{lemma}\label{lem:alternate}
Let $y_i$ and $y_j$, with $i<j$, be joined by an arc of $\widetilde{\mathcal D}$.
Then $y_i$ and $y_j$ lie in different orbits, which are joined by an edge of $\Gamma$, and the marked reflections $y_{j-n}$, $y_i$, $y_j$ and $y_{i+n}$ appear in this order in every reachable word.
In particular, we have $j-i<n$.
\end{lemma}

\begin{proof}
The first two claims follow from \cref{lem:reachable}(1) and \cref{lem:transported}.
As in the proof of \cref{prop:polytope}, the marked reflections of the orbits of $y_i$ and $y_j$ appear in every reachable word in the same relative order as in the initial word.
Since $y_i$ and $y_j$ are adjacent in some reachable word, the last claim follows.
\end{proof}

Since the two marked reflections joined by an arc of $\widetilde{\mathcal D}$ lie in a window, their reflections are distinct; also, they do not commute, because the value of $B$ on their roots is nonzero.
So, by \cref{lem:wcross,lem:pf,lem:alternate}, the arcs of $\widetilde{\mathcal D}$ join exactly the pairs of marked reflections that tie on the facets of $Q$, and each arc is positive or negative according to whether its facet is (\cref{equiv-positive}).
The graph $\widetilde{\mathcal{D}}$ is invariant under $\varphi$, which acts as the translation $y_i \mapsto y_{i+n}$, hence we can consider the quotient.

\begin{definition}\label{def:facet-graph}
The \emph{facet graph} $\mathcal D$ is the quotient of $\widetilde{\mathcal D}$ by the translation action of $\varphi$.
Its vertices are the $n$ orbits of marked reflections, and it has one directed arc for each facet $F$ of $Q$, which is \textit{positive} or \textit{negative} as $F$ is.
\end{definition}

Every facet $F$ of the polytope $Q$ spans one of the hyperplanes $h_j-h_i=0$ and $h_j-h_i=1$ of an edge $ij$ of $\Gamma$ with $i<j$, and it corresponds to an arc of $\mathcal{D}$ joining $i$ and $j$.
If both hyperplanes are spanned by facets, then these have the same sign as $-H_{ij}$ (\cref{lem:wcross}), so their arcs in $\widetilde{\mathcal D}$ both point forward or both point backward, and their arcs in $\mathcal D$ are $i\to j$ and $j\to i$.
Hence $\mathcal D$ has at most one arc from one vertex to another, and it has both arcs $i\to j$ and $j\to i$ exactly when both hyperplanes are spanned by facets; these two arcs form a \emph{two-cycle}, which is \emph{positive} if its arcs are positive.
Since $\varphi$ acts freely on $\widetilde{\mathcal D}$, the quotient map $\widetilde{\mathcal D}\to\mathcal D$ is a covering map, so every directed path in $\mathcal D$ lifts to a directed path in $\widetilde{\mathcal D}$ with arcs of the same signs.

\subsection{Directed paths and the visibility inequalities}
\label{sec:visibility-ineq}

We first show that directed paths of negative arcs in $\widetilde{\mathcal D}$ are short.
For an active pair $(y_i,y_j)$ with $i<j$, we say that the marked reflections $y_{i+1},\dots,y_{j-1}$ form its \emph{gap}.

\begin{lemma}\label{lem:gap}
Suppose that $y_i \leftarrow y_j$ is a negative arc in $\widetilde{\mathcal{D}}$, with $i < j$,
and let $x=y_{i+1}\cdots y_{i+m}$ for some $m$ with $0\le m<j-i$.
Then
\[
  x^{-1}\alpha_{y_i}>0
  \qquad\text{and}\qquad
  B(x^{-1}\alpha_{y_i},\alpha_{y_j})=B(\alpha_{y_i},\alpha_{y_j}).
\]
\end{lemma}

\begin{proof}
By \cref{lem:alternate}, we have that $y_i,\dots,y_j$ lie in a window of the initial word, so their reflections are pairwise distinct.
Choose a reachable word in which $y_i$ and $y_j$ are adjacent, and let $\mathcal L$ and $\mathcal R$ be the sets of marked reflections of the gap that stand to the left of $y_i$ and to the right of $y_j$ in it, respectively.

Since marked reflections change their relative order only if their reflections commute, every reflection of $\mathcal L$ commutes with $y_i$, every reflection of $\mathcal R$ commutes with $y_j$, and every marked reflection of $\mathcal R$ commutes with every marked reflection of $\mathcal L$ that follows it in the initial word.
Let $u$ and $v$ be the products of the marked reflections of $\mathcal L$ and of $\mathcal R$ among $y_{i+1},\dots,y_{i+m}$, in this order.
Then $x=uv$, the element $u$ fixes $\alpha_{y_i}$, and $v$ fixes $\alpha_{y_j}$.
So $B(x^{-1}\alpha_{y_i},\alpha_{y_j}) = B(v^{-1}\alpha_{y_i},\alpha_{y_j}) = B(\alpha_{y_i},v\alpha_{y_j})=B(\alpha_{y_i},\alpha_{y_j})$.

It remains to show that $v^{-1}\alpha_{y_i}>0$.
Among the reflections $y_i,\dots,y_j$, select $y_i$, those of $\mathcal R$ among $y_{i+1},\dots,y_{i+m}$, and $y_j$; they form a reduced reflection factorization of an element of $[1,w]$.
Move $y_i$ to the right across the selected reflections of $\mathcal R$ by Hurwitz moves, and track its root $\beta$, starting with $\alpha_{y_i}$;
passing the next reflection $r$ replaces $\beta$ by $r\beta$.
Since $r$ fixes $\gamma=\alpha_{y_j}$, the value $B(\beta,\gamma)$ remains negative throughout.

We show by induction that $\beta$ remains positive.
Suppose that $\beta > 0$ before passing a reflection $r$.
If $r$ commutes with $r_\beta$, then $r\beta=\beta$.
Otherwise, since $r$ commutes with $y_j$, we have that $r_\beta r y_j = r_\beta y_j r$ are reduced reflection factorizations of a rank-three element of $[1,w]$.
Additionally, $r_\beta$ does not commute with $y_j$, because $B(\beta, \gamma) < 0$; so no factor commutes with both of the other two.
By \cref{prop:rank3-transfer} and \cref{lem:separating-hyperplanes}(2), we obtain $r\beta>0$.
Hence $\beta$ remains positive, and it ends at $v^{-1}\alpha_{y_i}$.
\end{proof}

\begin{proposition}
\label{prop:negative-path-window}
Every directed path $y_{i_0}\leftarrow y_{i_1}\leftarrow\cdots\leftarrow y_{i_m}$ of negative arcs in $\widetilde{\mathcal D}$ (with $i_0<i_1<\cdots<i_m$) satisfies $i_m-i_0<n$.
\end{proposition}

\begin{proof}

By \cref{lem:gap}, if $y_i\leftarrow y_j$ is a negative arc, we can move $y_i$ to the right by Hurwitz moves until it stands just before $y_j$, keeping its root positive.
To bound $i_m-i_0$, we study how far to the right each reflection $y_i$ can be moved while keeping its root positive.

Since $y_iy_{i+1}\cdots y_{i+n-1}=w$ and $y_i$ is horizontal, \cref{lem:horizontal}(1) gives
\[
  y_{i+n-1}\cdots y_{i+1}\alpha_{y_i}=-w^{-1}\alpha_{y_i}<0.
\]
So the root of $y_i$ has become negative by the time $y_i$ has crossed $y_{i+n-1}$.
Let
\[
  k_i=\min\{l>i\mid y_l\cdots y_{i+1}\alpha_{y_i}<0\};
\]
we thus have $i<k_i<i+n$.
For a negative arc $y_i\leftarrow y_j$, \cref{lem:gap} gives $j\le k_i$.
We claim that in fact $k_j\le k_i$.
Once we know this inequality, we can apply it along the given path and deduce
\[
  i_m<k_{i_m}\le\cdots\le k_{i_0}<i_0+n,
\]
as desired.

To prove the claim, suppose by contradiction that there is a negative arc $y_i \leftarrow y_j$ with $k_i<k_j$.
Move $y_i$ to the right until it stands just before $y_j$.
By \cref{lem:gap}, the root $\beta$ with which it arrives is positive and satisfies $B(\beta,\gamma)<0$, where $\gamma=\alpha_{y_j}$.

Then, move the two reflections together past $y_{j+1},\dots,y_{k_i}$, continuing to denote their roots by $\beta,\gamma$.
Passing the next reflection $r$ replaces $(\beta,\gamma)$ by $(r\beta,r\gamma)$, so $B(\beta,\gamma)$ remains negative.
Since $k_i<k_j$, the root $\gamma$ stays positive.
Since $k_i<i+n$, these moves take place inside the window $y_i,\dots,y_{i+n-1}$ of the initial word, so the three reflections $r_\beta, r_\gamma,r$ are consecutive factors of a reduced reflection factorization of $w$.
Thus $\beta$ also stays positive, by the argument at the end of the proof of \cref{lem:gap}, with the reduced reflection factorization $r_\beta r_\gamma r$ in place of $r_\beta y_j r$.
Finally, move the first reflection past the second, obtaining the root
\[
  r_\gamma\beta = \beta-2B(\beta,\gamma)\gamma>0;
\]
this root coincides with $y_{k_i}\cdots y_{i+1}\alpha_{y_i}$, contradicting the definition of $k_i$.
\end{proof}

We now compare the roots along directed paths of length two in $\widetilde{\mathcal D}$, with the aim of ruling out directed cycles of length at least three in $\mathcal{D}$.

\begin{lemma}\label{lem:length-two-path}
Let $y_i\to y_j\to y_k$ be a directed path in $\widetilde{\mathcal D}$ such that $y_i$ and $y_k$ lie in different orbits.
If at least one of the two arcs is positive, then the root $\alpha_{y_j}$ is greater than the root at the other end of some positive arc of this path.
\end{lemma}

\begin{proof}
Suppose that $i<j$, so that the arc $y_i\to y_j$ is positive; the case where the other arc is positive is similar.

Choose a reachable word in which $y_j$ and $y_k$ are adjacent.
By \cref{lem:alternate}, the relative position of $y_j$ and $y_k$ is preserved, and furthermore $y_i$ precedes $y_j$ by fewer than $n$ positions.
If $j<k$, then $y_k$ stands right after $y_j$, hence at most $n$ positions to the right of $y_i$, and not exactly $n$, since $y_i$ and $y_k$ lie in different orbits.
If $k<j$, then $y_k$ stands right before $y_j$, hence between $y_i$ and $y_j$.
In both cases the three reflections lie in a window and form a reduced reflection factorization of an element of $[1,w]$.
Since $y_j$ commutes with neither $y_i$ nor $y_k$, \cref{prop:rank3-transfer} applies.

If $j<k$, the order is $y_i,y_j,y_k$ and both arcs are positive, so \cref{cor:triples}(1) gives $\alpha_{y_j}>\alpha_{y_i}$ or $\alpha_{y_j}>\alpha_{y_k}$.
If $k<j$, the order is $y_i,y_k,y_j$ and the second arc is negative, so \cref{cor:triples}(2) gives $\alpha_{y_j}>\alpha_{y_i}$.
\end{proof}

\begin{proposition}\label{prop:path-reduction}
Every directed cycle of $\mathcal D$ is a positive two-cycle.
\end{proposition}

\begin{proof}
Let $\mathcal P$ be a directed cycle of $\mathcal D$.
It contains at least one positive arc, since otherwise it would lift to a directed path of negative arcs in $\widetilde{\mathcal D}$ from some $y_i$ to $y_{i-kn}$ with $k\geq 1$, contradicting \cref{prop:negative-path-window}.
In particular, every two-cycle is positive.

Suppose that $\mathcal P$ has length at least three.
Among all lifts of the endpoints of positive arcs of $\mathcal P$, choose $y_j$ minimizing the sum of the coefficients of $\alpha_{y_j}$ in the basis of simple roots (a minimum exists by the last statement of \cref{sec:roots-chambers}).
The two arcs of $\mathcal P$ at the orbit of $y_j$ lift to a directed path $y_i\to y_j\to y_k$ with $y_i$ and $y_k$ in different orbits and at least one arc positive.
By \cref{lem:length-two-path}, one of $y_i$ and $y_k$ is joined to $y_j$ by a positive arc and has a root smaller than $\alpha_{y_j}$, hence a smaller sum of coefficients.
This contradicts the choice of $y_j$.
\end{proof}

We now construct a point $h^*$ in the affine span $\nonso$ of $Q$ at which the heights of the marked reflections strictly increase along every arc of $\widetilde{\mathcal D}$.
As we will see in \cref{sec:visibility-collapse}, this condition gives the desired visibility properties.
We specify heights up to a common additive constant: to obtain the corresponding point of $\nonso$, we subtract the mean of the heights of $y_1,\dots,y_n$ from every height.

The idea is to start from the heights $h_i = i/n$, which yield a point in the interior of $Q$, and modify them so that they increase by at least $1/2$ along every arc.
Define $h^*$ by assigning the following heights for $i \in \Z$:
\[
  h^*_i=\min\left\{ \textstyle\frac{j}{n} - \textstyle\frac{m}{2}\mid \text{there is a directed path of length }m\text{ from }y_i\text{ to }y_j\right\};
\]
note that there is always the trivial path, which yields an upper bound of $i/n$ on $h^*_i$.

To see that the minimum exists, project any such path to the facet graph~$\mathcal D$.
By \cref{prop:path-reduction}, we can delete positive two-cycles until no vertex is repeated.
Each deletion shortens the path by two and, upon lifting again from $y_i$, replaces the final reflection $y_j$ by $y_{j-n}$.
Thus the quantity $\frac jn - \frac m2$ is unchanged, and it suffices to minimize it over the finitely many paths of length less than $n$ starting at $y_i$.

Note that the definition of $h^*_i$ directly yields the equivariance property $h^*_{i+n}=h^*_i + 1$.
In addition, given an arc $y_i\to y_j$, prepending it to a path realizing the minimum for $y_j$ gives exactly the desired property
\[
  h^*_i\le h^*_j - \textstyle\frac12.
\]

We are now ready to show that negative arcs exist (and therefore, negative facets of $Q$ exist).

\begin{lemma}\label{lem:negative-arc}
The facet graph $\mathcal D$ has a negative arc.
\end{lemma}

\begin{proof}

Suppose by contradiction that every arc of $\mathcal D$ is positive.
We will use the above construction of $h^*$ to split a window of reflections into two segments, in each of which the reflections pairwise commute.

To this end, take the heights $h^*_i$ above and round each down to a multiple of $1/2$.
Since rounding down preserves weak inequalities and commutes with adding $1/2$, the resulting heights still increase by at least $1/2$ along every arc of $\widetilde{\mathcal D}$, and translation $i \mapsto i+n$ still increases heights by one.
Let $h\in\nonso$ be the point represented by these rounded heights.
Since every arc of $\widetilde{\mathcal D}$ points forward, all facet inequalities of $Q$ are strict at $h$ by \eqref{eq:polytope}.
Thus $h$ lies in the interior of $Q$, and the $h$-word is reachable by \cref{SegWin}.

Fix any edge $ij$ of $\Gamma$ with $i<j$.
The marked reflections of heights in $[h_i,h_i+1)$ form a window, since they are consecutive in the $h$-word and there is exactly one from each orbit.
By construction, their only possible heights are $h_i$ and $h_i + 1/2$; both occur since $h_j = h_i + 1/2$ due to the strict inequalities $0<h_j-h_i<1$ of \eqref{eq:polytope}.
Thus this window consists of two tied segments.
Additionally, the reflections in each segment pairwise commute, because a small perturbation of $h$ within $Q$ can put any two tied marked reflections in either order.
This yields a reduced factorization $w = uv$, where $u$ and $v$ are the products of the reflections in the two segments, respectively.

Note that $u$ and $v$ are involutions, and $uwu=w^{-1}$.
As $\lambda$ and $\lambda^{-1}$ are simple eigenvalues of $w$, it follows that $u$ interchanges their eigenspaces $\< f_+ \>$ and $\< f_- \>$. So $u$ preserves the Coxeter axis $\ell$.

The reflections in the first segment are horizontal and pairwise commute, so their reflection hyperplanes form a Boolean arrangement, and $\ell$ is contained in one of its chambers.
But $u$ maps this chamber to the opposite one, which contradicts the fact that $u$ preserves $\ell$.
\end{proof}

\subsection{The visibility collapse}
\label{sec:visibility-collapse}

Recall that a facet $F$ of $Q$ is \emph{visible} from a point $h^*\in \nonso$ if $h^*$ and the interior of $Q$ lie on different sides of the hyperplane spanned by $F$ \cite[Section~8.2]{ziegler2012lectures}.

\begin{proposition}\label{prop:visibility-point}
There exists a point $h^*\in \nonso$, outside $Q$ and on no hyperplane spanned by a facet of $Q$, from which exactly the negative facets of $Q$ are visible.
\end{proposition}

\begin{proof}

Consider the point $h^*$ constructed in \cref{sec:visibility-ineq}.
Let $F$ be a facet of $Q$ and lift its arc to an arc of $\widetilde{\mathcal D}$ between two marked reflections $y_i$ and $y_j$ with $i < j$.
These reflections tie on the hyperplane spanned by $F$, and by \eqref{eq:polytope} their heights in the interior of $Q$ satisfy $h_i < h_j$.
At $h^*$ the heights strictly increase along the lifted arc, thus preserving this order if $F$ is positive and reversing it if $F$ is negative.
Therefore $h^*$ lies on none of these hyperplanes and exactly the negative facets are visible from $h^*$.
Finally, $\mathcal D$ has a negative arc by \cref{lem:negative-arc}, so the corresponding facet of $Q$ is visible from $h^*$, and in particular $h^*\notin Q$.
\end{proof}

Using the point $h^*$ of \cref{prop:visibility-point}, we now show that $Q$ collapses onto~$P$.
Our construction is inspired by the proof that coherent triangulations are shellable, which uses a line shelling of a lifted polytope~\cite[Corollary~8.14]{ziegler2012lectures}.
The triangulation of $Q$ is coherent~\cite[Lemma~13.1]{lam2018alcoved}.
By Edelsbrunner's acyclicity theorem~\cite[Main Theorem]{edelsbrunner1990acyclicity}, one can therefore order the closed alcoves so that whenever a ray from $h^*$ meets two alcove interiors, it meets them in reverse order.
We construct such an order explicitly and show that it gives a shelling relative to $P$.

\begin{theorem}\label{thm:polytope-collapse}
The triangulated polytope $Q$ collapses onto $P$.
\end{theorem}

\begin{proof}

Perturb the point $h^*$ slightly within $\nonso$ so that it lies on no hyperplane of $\aba$, without changing which facets of $Q$ are visible.
Enumerate the closed alcoves $\sigma_1,\ldots,\sigma_m$ of $Q$ in order of decreasing number of hyperplanes of $\aba$ separating their interiors from $h^*$, breaking ties arbitrarily.
This way, if a ray from $h^*$ meets the interior of $\sigma_i$ before the interior of $\sigma_j$, we have $i>j$.
We will show that this order gives a shelling of $Q$ relative to $P$ and that removing the closed alcoves in reverse order gives the desired collapse.

For $0\le i\le m$, let
\[
    Q_i=P\cup\bigcup_{j \leq i}\sigma_j.
\]
We claim that $\sigma_i\cap Q_{i-1}$ is precisely the union of the facets of $\sigma_i$ that are not visible from $h^*$.

First, let $F$ be a facet of $\sigma_i$ not visible from $h^*$.
If $F$ lies on the boundary of $Q$, then $F\subseteq P$.
Otherwise, $F$ is shared with another closed alcove $\sigma_j$;
a ray from $h^*$ through the relative interior of $F$ passes from $\sigma_i$ into $\sigma_j$, so $j<i$.
In either case, $F\subseteq Q_{i-1}$.

To prove the reverse inclusion, let $h\in\sigma_i\cap Q_{i-1}$ and suppose by contradiction that every facet $F$ of $\sigma_i$ containing $h$ is visible from $h^*$.
Then the ray from $h^*$ through $h$ intersects the interior of $\sigma_i$ immediately after $h$.
In particular, $h\notin P$, since continuing the ray after a point of $P$ leads outside~$Q$; hence, $h\in\sigma_j$ for some $j<i$.
By slightly perturbing the ray so that it passes through the interior of $\sigma_j$ near $h$, we obtain a ray from $h^*$ that intersects the interior of $\sigma_j$ before that of $\sigma_i$.
Hence $j>i$, a contradiction.

We have thus proved that $\sigma_i\cap Q_{i-1}$ is the union of the facets of $\sigma_i$ that are not visible from $h^*$, so $\sigma_1, \dots, \sigma_m$ is a shelling of $Q$ relative to $P$.
Any ray from $h^*$ through the interior of $\sigma_i$ enters through a visible facet, so no simplex of this shelling is spanning.
As is well known, $\sigma_i$ then collapses onto $\sigma_i\cap Q_{i-1}$:
choose any vertex $v$ of $\sigma_i$ opposite a visible facet and match all pairs of faces $G\lessdot G\cup\{v\}$ with $v\notin G$ and $G\not\subseteq Q_{i-1}$.
Putting all these collapses together, we obtain that $Q$ collapses onto $P$.
\end{proof}

Finally, we can put together all matchings constructed so far to show that $K_W$ collapses onto $\Klong$.

\begin{theorem}\label{thm:klong}
If $W$ is irreducible, infinite and not affine, then the CW complex $K_W$ collapses onto $\Klong$.
\end{theorem}

\begin{proof}
In each equal-weight component $\E$, match all cells except the base cells as in \cref{sec:base-cells}.
The elementary collapses in the proof of \cref{thm:polytope-collapse} induce a complete acyclic matching on the simplices of $Q$ not contained in~$P$ \cite[Remark~11.14]{kozlov2007combinatorial}.
Via the isomorphism of \cref{prop:base-iso}, this gives a complete acyclic matching on the finite poset of base cells of $\E$.
Combining these matchings over all equal-weight components gives a complete regular matching $\mathcal M$ of the exterior cells.

Suppose by contradiction that $\mathcal M$ yields an infinite directed path.
Since matched cells have equal weight, the weight does not increase along the path (\cref{sec6:weight-properties}).
By \cref{sec6:finitely-many-values}, the weight is eventually constant.
After removing a finite initial segment, we may therefore assume that the path lies in a single equal-weight component~$\E$.

If the path reaches a base cell, then all subsequent cells are also base cells.
Indeed, base cells are matched with one another, and all their codimension-one faces in $\E$ are base cells by \cref{lem:base}.
This contradicts the acyclicity of the matching on the finite poset of base cells.

Therefore, the path can never reach a base cell.
Every step of the path that changes fiber component is downward and hence strictly decreases $\eta$.
Since $\eta$ is constant within each fiber component and takes values in $\N$, the path eventually lies in a single fiber component, where the matching is acyclic and proper.
This is a contradiction.

Therefore $\mathcal M$ admits no infinite directed path.
In particular, it is acyclic and, by \cref{auto-proper}, proper.
Hence $K_W\searrow\Klong$.
\end{proof}

\section{The collapse of $\Kshort$ onto $\Ksparse$}\label{sec:ShSp}

\subsection{More on the ordering of vertical reflections}

We will relate the absolute order to the behavior of the smallest initial reflection and the largest negative reflection below an element $u$.
Given $u\in [1,w]$, we set
\begin{equation}\label{def:first}
\first{u}:= \min_\prec (I\cap [1,u])
\end{equation}
and set $\first{u}:=\infty$ if $I\cap [1,u]=\emptyset$. Here $\infty$ is a formal symbol (not a reflection) that is $\prec$-larger than every reflection in $\Rpos$.

\begin{lemma}\label{keepfirst}
Let $u\in [1,w]$ and suppose that there is $1\leq i\leq n$ such that $u=t_iv$ with $\ell_R(u)=\ell_R(t_i)+\ell_R(v)$. Then $t_i\not\leq v$ and, for every $1\leq j<i$, $t_j\leq v$ if and only if $t_j\leq u$.
In particular, $t_i=\first{u}$ if and only if $t_i\prec \first{v}$.
\end{lemma}
\begin{proof}
Let $u,v,t_i$ be as in the claim. In particular, $v\leq u$.
If $t_i\leq v$ then by definition there is a factorization $v=t_iv'$ with $\ell_R(v')=\ell_R(v)-1<\ell_R(u)$ but on the other hand $u=t_iv=t_i t_i v'=v'$: a contradiction.

We turn to the second claim. Since $v\leq u$, $t_j\leq v$ trivially implies $t_j\leq u$. For the other implication let $j<i$ and $t_j\leq u$. By \Cref{support_criterion}, this is equivalent to $s_j\not\in \supp(u^{-1}w)$, and it will be enough to show $s_j\not\in \supp(v^{-1}w)$. But this follows from the factorization
$$
v^{-1}w=u^{-1}t_iw=u^{-1}ww^{-1}t_iw=(u^{-1}w) (s_n\cdots s_{i+1} s_i s_{i+1}\cdots s_n).
$$
We already know that $s_j\not\in \supp(u^{-1}w)$, and from $j<i$ it follows that $s_j$ is not in the support of the second factor.
Since the support is well-defined, this shows $s_j\not\in \supp(v^{-1}w)$.

Now $t_i=\first{u}$ means that $t_j\not\leq u$ for all $j<i$. By the previous claim, this is equivalent to $t_j\not\leq v$ for all $j<i$, hence to $t_i\preceq \first{v}$. Since $t_i\not\leq v$, we have $t_i\neq \first{v}$. Thus $t_i\preceq \first{v}$ if and only if $t_i\prec \first{v}$. This completes the proof.
\end{proof}

\begin{definition} Let $u\in [1,w]$ and suppose $\Rneg\cap[1,u]\neq \emptyset$. Define
$$
\last{u}:=\max_{\prec} (\Rneg\cap [1,u]).
$$
\end{definition}

\begin{lemma}\label{lastfirst}
For every $u\in [1,w]$ with $\Rneg\cap[1,u]\neq \emptyset$ and $I\cap[1,u]\neq \emptyset$,
$$
\first{u}\last{u}\leq u,
$$
or equivalently $\last{u} \leq \first{u} u$.
\end{lemma}

We postpone the proof of \Cref{lastfirst} until after establishing the following technical prerequisite.

\def\rs{{\overline{r}}}
\begin{lemma}\label{lemmacello}
Let $C$ be a chamber. Fix $s'\in S_C$ and put $W':=W_{S_C\setminus \{s'\}}$. Given $v\in W'$ let $u:=s'v$ and choose $\rs\in R_{\leq u}\setminus\{s'\}$, a reflection below $u$ different from $s'$.
If $B(\alpha_r^C,\alpha_{\rs}^C)\leq 0$ for every reflection $r\neq \rs$ with $r\rs\leq u$, then $\rs\in W'\cap[1,v]$.
\end{lemma}

\begin{proof} Without loss of generality we assume $C=C_0$.
Every reflection $r\in W'$ below $u$ is also below $v$, as
$$\ell_R(v)=\ell_R(u)-1 = \ell_R(rs'v) = 1 + \ell_R(rv) = \ell_R(r)+\ell_R(rv),$$
where the first equality holds since $u=s'v$ with $v\in W'$ and $s'\not \in W'$, the second because $rs'v=ru$ and $r\leq u$, and the third because $rs'v=(rs'r)(rv)$ is a product of a reflection $rs'r\not\in W'$ and an element $rv\in W'$. Thus, it is enough to prove $\rs\in W'$.

By \cite[Proposition 2.2]{baumeister2014note} we can choose a reduced factorization $u\rs=r_1\cdots r_{k}$ such that the sequence of $S_C$-lengths of the elements $y_0,\ldots,y_k$ defined as
$$
y_j:=\begin{cases}
s' & j=0\\ 
s'r_1\cdots r_{j} & 1\leq j\leq k-1\\
s'r_1\cdots r_{k}=s'u\rs=v\rs & j=k
\end{cases}
$$
first decreases and then increases. Since $\ell_{S_C}(y_0)=1$, the sequence has at most one decreasing step. If it has one,  then $y_1$ is the identity, so that $r_1=s'$, and thus $r_2\cdots r_k\rs$ is a reflection factorization of $v$ which is $R$-reduced as $\ell_R(v)=\ell_R(u)-1 = k$ (the first equality  since $v\in W'$ and $s'\not\in W'$, the second because $u=r_1\cdots r_k\rs$ is reduced by assumption): this shows $\rs\leq v$ and so $\rs\in W'$, see \Cref{sec:parabolic} for relevant facts about parabolic subgroups. If the sequence of lengths of the $y_i$ has no decreasing step, then it is increasing at every step, proving that $y_{i-1}\alpha_{r_i}^C$ is a positive root for all $i=1,\ldots,k$. Moreover, since $u=r_1\cdots r_k\rs$ is reduced we have $r_i\rs\in[1,u]$ for all $i$, and the hypothesis ensures $B(\alpha_{r_i}^C,\alpha_\rs^C)\leq 0$. Together with positivity of $y_{i-1}\alpha_{r_i}^C$, this shows that
$$
y_i\alpha_\rs^C - y_{i-1} \alpha_\rs^C = y_{i-1}(r_i\alpha_\rs^C-\alpha_\rs^C)= -2B(\alpha_{r_i}^C,\alpha_\rs^C)y_{i-1}\alpha_{r_i}^C \geq 0,
$$
thus $y_i\alpha_\rs^C\geq y_{i-1}\alpha_\rs^C$ for all $i=1,\ldots,k$ and so
$$
-v\alpha_\rs^C=v\rs\alpha_\rs^C=y_k\alpha_\rs^C\geq y_0\alpha_\rs^C=s'\alpha_\rs^C>0,
$$
where the latter root is positive since $s'\in S_{C}$ maps every positive root except $\alpha_{s'}^C$ to a positive root. Now $v\in W'$ does not affect the $\alpha_{s'}^C$-coefficient of any vector, so from $v\alpha_\rs^C<0$ and $\alpha_\rs^C>0$ we conclude that the $\alpha_{s'}^C$-coefficient  must vanish, i.e., $\rs\in W'$.
\end{proof}

\begin{proof}[Proof of {\Cref{lastfirst}}]
Write $t_i:=\first{u}$ and $t_j:=\last{u}$ and recall the chambers $C_{i-1}$ ``immediately before $t_i$'' and $C_j$ ``immediately after $t_j$''. Then $j\leq 0<i$. For every $r\in R_{\leq u}$ the reflection hyperplane $\Fix(r)$ does not separate  $C_{i-1}$ and $C_j$ and, since the Coxeter gallery is reduced, it does not separate either $C_{i-1}$ or $C_j$ from $C_0$. In particular,
\begin{equation}\label{sameroots}
\alpha_r^{C_{i-1}}=\alpha_r^{C_{0}}=\alpha_r^{C_j}\textrm{ for all }r\in R\cap [1,u].
\end{equation}
We claim that
\begin{equation}\label{Bclaim}
B\left(\alpha_r^{C_j},\alpha_{t_j}^{C_j}\right) \leq 0 \textrm{ for all }r\neq t_j \textrm{ with }rt_j\in [1,u].
\end{equation}
Indeed, by \Cref{gallerywalls}\eqref{g2}, $t_j\in S_{C_j}$ and $w$ has a word using every element of $S_{C_j}$ once, ending in $t_j$. Therefore $wt_j\in W_{K}$ where $K:=S_{C_j}\setminus \{t_j\}$ and $\ell_R(wt_j)=n-1$. Now if $rt_j\leq u$ then in particular we can write $w=rt_jz$ for some element $z$ with $\ell_R(z)=n-2$. Since $\ell_R$ is conjugation-invariant, the factorization $wt_j=r(t_jzt_j)$ is length additive,
so $r\leq wt_j$ and thus $r$ is contained in every parabolic containing $wt_j$: in particular, $r\in W_K$. Recalling $t_j\not\in K$, \Cref{remBneg} gives \eqref{Bclaim}.

We are now in a position to leverage \Cref{lemmacello} in order to conclude our argument. By \Cref{gallerywalls}\eqref{g2} the reflection $t_i$ is in $S_{C_{i-1}}$ and $w$ has a reduced factorization beginning with $t_i$. The element $v=t_iu$ can be extended to a length-additive factorization $w=t_iv(u^{-1}w)$, so $v\leq t_iw$ and hence $v$ lies in the parabolic $W_{S_{C_{i-1}}\setminus \{t_i\}}$. With \eqref{sameroots} and \eqref{Bclaim} we see that the hypotheses of \Cref{lemmacello} are satisfied with $s'=t_i$, $v$, $\rs=t_j$, so we conclude $\last{u}=t_j\leq v= \first{u} u$ as required.
\end{proof}

\subsection{The matching $\MM$ and cellular collapses}

\begin{definition}
For $\sigma=[x_1|\ldots|x_d]\in K_W$ the {\em depth} $\delta(\sigma)$ is the least $i$ such that either $\ell_R(x_i)\geq 2$ or else $i<d$, $x_i\in I$ and $x_i\prec\first{x_{i+1}}$. If no such $i$ exists, set $\delta(\sigma)=\infty$ (a formal symbol larger than any integer).
\end{definition}

\begin{remark}\label{rem:beforedelta}
Notice that, regardless of finiteness of $\delta(\sigma)$, if $i<\delta(\sigma)$ then $\ell_R(x_i)=1$.
\end{remark}

\begin{lemma}\label{lemma:delta-not-infinity}
Let $\sigma=[x_1\vert \cdots \vert x_d]\in \Kshort$ be an upper cell such that $\tau:=[x_2\vert \cdots \vert x_d]\in \Ksparse$. Then, writing $\delta=\delta(\sigma)$:
\begin{enumerate}
\item $I\cap [1,x_i]\neq \emptyset$ for all $i\leq \delta$;
\item $\delta<\infty$;
\item $x_1,\ldots,x_{\delta-1} \in I$ and $x_1\succ x_2 \succ\ldots \succ x_{\delta-1} \succ \first{x_\delta}$;
\item if $\ell_R(x_\delta)=1$ then $x_\delta \in I$.
\end{enumerate}
\end{lemma}

\begin{proof}
Since $\tau$ belongs to $\Ksparse$, \Cref{sparsepositions} gives
$I\cap [1,x_1]\neq \emptyset$. We claim that, for all $i<\min\{\delta,d\}$, $I\cap [1,x_i]\neq \emptyset$ implies $I\cap [1,x_{i+1}]\neq \emptyset$. Indeed, by \Cref{rem:beforedelta} $i<\delta$ implies  $\ell_R(x_i)=1$ and with $I\cap [1,x_i]\neq \emptyset$ we have $x_i\in I$: together with $i<d$ this forces  $x_i\succeq \first{x_{i+1}}$ (otherwise $\delta=i$), and equality cannot occur, since otherwise the concatenation of reduced expressions for  $x_i$ and $x_{i+1}$ cannot be reduced. Thus
\begin{equation}\label{eq:indfirst}
\first{x_{i+1}}\prec x_i
\qquad \textrm{ for }i< \min\{\delta,d\}
\end{equation}
and in particular $\first{x_{i+1}} \neq \infty$, proving the claim. This proves (1) immediately, and (2) because  $\delta=\infty$ would imply $x_i\in I$ for all $i=1,\ldots,d$, contradicting $\sigma\in\Kshort$ from \Cref{sparseboundaries}. Now (3) follows by induction from the claim above and \eqref{eq:indfirst}. Item (4) follows from (3).
\end{proof}

\def\tone{{\small{I}}}
\def\ttwo{{\small{II}}}
\def\tthree{{\small{III}}}
\def\tfour{{\small{IV}}}
\begin{definition}[Types of cells and the map $\mu$]\label{def:mu}
Let $\sigma=[x_1\vert \cdots \vert x_d]\in \F(\Kshort)\setminus \F(\Ksparse)$.
    \begin{enumerate}[label={({\small{\Roman*}})}]
        \item If $\pi(\sigma)\neq w$, then let $\mu(\sigma)=[w\pi(\sigma)^{-1} \vert x_1\vert \cdots \vert x_{d}]$, the cell  that lies immediately to the left of $\sigma$ in $\fc{\sigma}$.

        \item If $\pi(\sigma)= w$  and $[x_2\vert \cdots \vert x_d]$ does not belong to $\Ksparse$, let $\mu(\sigma) = [x_2\vert \cdots \vert x_d]$,  the cell  that lies immediately to the right of $\sigma$ in $\fc{\sigma}$.
    \end{enumerate}
    Otherwise $\pi(\sigma)= w$  and $[x_2\vert \cdots \vert x_d]\in \Ksparse$. Let $\delta = \delta(\sigma)$ and note that $\delta < \infty$ by \Cref{lemma:delta-not-infinity}(2). Then,
    \begin{enumerate}[label={({\small{\Roman*}})}]
        \setcounter{enumi}{2}
        \item If $x_\delta$ is not a reflection, let $\mu(\sigma) = [x_1|\cdots |x_{\delta -1}|y|yx_\delta|x_{\delta+1}| \cdots |x_d]$, where $y=\first{x_\delta}$.

        \item If $x_\delta$ is a reflection, let $\mu(\sigma) = [x_1|\cdots |x_{\delta}x_{\delta+1}| \cdots |x_d]$.
    \end{enumerate}
    We will say that $\sigma\in\Kshort$ is {\em of type} \tone{}, \ttwo{}, \tthree{} or \tfour{} according to which of the cases applies to $\sigma$.
\end{definition}

\begin{lemma}\label{34depth}
If $\sigma$ is of type \tthree{} or \tfour{}, then $\delta(\mu(\sigma))=\delta(\sigma)$.
\end{lemma}

\begin{proof} Write $\delta=\delta(\sigma)$.  If $\delta=1$ then in type \tfour{} the first block of $\mu(\sigma)$ is $x_1x_2$ and has length at least $2$, while in type \tthree{} $\mu(\sigma)$ has the form $[y\vert yx_1\vert \cdots]$ and by \Cref{keepfirst}
we have $y=\first{x_1}\prec\first{yx_1}$. In both cases  $\delta(\mu(\sigma))=1$ and the claim follows. Now suppose $\delta>1$.

In general, since the initial segment of $\mu(\sigma)$ is equal to that of $\sigma$, in both cases we have $\delta(\mu(\sigma))\geq \delta-1$.

If $\sigma$ is of type \tthree{} then by \Cref{lemma:delta-not-infinity} $x_{\delta-1}\succ y =\first{x_\delta}$, so $\delta(\mu(\sigma))\geq \delta$. Moreover, $y\in I$ and, by \Cref{keepfirst}, $y\prec\first{yx_{\delta}}$. Therefore $\delta(\mu(\sigma))\leq\delta$ and the claim follows.

If $\sigma$ is of type \tfour{} then $x_\delta \in I$ and $x_\delta \prec \first{x_{\delta+1}}$. Since $\ell_R(x_\delta x_{\delta+1})=\ell_R(x_{\delta+1})+1$, \Cref{keepfirst} gives $x_\delta=\first{x_\delta x_{\delta+1}}$. In particular, with \Cref{keepfirst,lemma:delta-not-infinity} we have $x_{\delta-1}\succ \first{x_\delta x_{\delta+1}}$, so $\delta(\mu(\sigma))>\delta-1$,  and since obviously $\ell_R(x_\delta x_{\delta+1})>1$ we also have $\delta(\mu(\sigma))\leq \delta$, hence $\delta(\mu(\sigma))=\delta$.
\end{proof}

\begin{proposition}\label{mu:involution}
The map $\mu$ is a well-defined involutive self-map of $\F(\Kshort)\setminus \F(\Ksparse)$.
\end{proposition}
\begin{proof}
We first prove that $\mu$ is a well-defined self-map. The cases of \Cref{def:mu} are exhaustive, and by inspection one sees that $\mu(\sigma)\not\in\Ksparse$ for every $\sigma$. If $\sigma$ is of type \tone, $\mu(\sigma)$ is an upper cell, and therefore does not belong to $\Ksparse$. If $\sigma$ is of type \ttwo, by definition $\mu(\sigma)\not\in\Ksparse$. If $\sigma$ is of type \tthree{} or \tfour{} then $\pi(\mu(\sigma))=\pi(\sigma)=w$ and so $\mu(\sigma)\not\in\Ksparse$. We have to show that $\mu(\sigma)\in \Kshort$ for every $\sigma\in \Kshort$: this is clear in cases \ttwo{} and \tfour{} since $\Kshort$ is a subcomplex, and in case \tone{} since the lower cell $\sigma\in\Kshort\setminus\Ksparse$ must have two lower cells in $\Ksparse$ strictly on either side of itself, and since $\mu(\sigma)$ stays in the same fiber component the same two cells of $\Ksparse$ witness $\mu(\sigma)\in \Kshort$. For case \tthree{} notice first that $\mu(\sigma)$ has a block, $y$, which consists of a reflection in $I$. Moreover, since $\sigma\in \Kshort$ by \Cref{sparseboundaries} it has a block $x_j$ that is above a negative reflection; if $j\neq \delta(\sigma)$ then the block $x_j$ is a block of $\mu(\sigma)$ as well. Otherwise $[1,x_\delta]\cap \Rneg \neq \emptyset$, $y=\first{x_\delta}\in I\cap [1,x_\delta] $ and, by \Cref{lastfirst}, $\last{x_\delta}\leq yx_\delta $. Thus, in either case, some block of $\mu(\sigma)$ lies above
a negative reflection, namely $x_j$ if $j\neq\delta$ and
$yx_\delta$ if $j=\delta$.
By \Cref{sparseboundaries} it follows that $\mu(\sigma)\in \Kshort$.

Now we check that $\mu(\mu(\sigma))=\sigma$ for $\sigma \in \F(\Kshort)\setminus \F(\Ksparse)$. Again we inspect all cases. If $\sigma$ is of type \tone{} then $\mu(\sigma)$ is of type \ttwo{} and by construction $\mu(\mu(\sigma))=\sigma$; similarly for the case when $\sigma$ is of type \ttwo.\\
If $\sigma=[x_1\vert \cdots \vert x_d]$ is of type \tthree{} with depth $\delta$, then $\mu(\sigma)$ has depth $\delta$ by \Cref{34depth} and the $\delta$-th entry of $\mu(\sigma)$ is $\first{x_\delta}$. The first block of $\mu(\sigma)$ either consists of an initial reflection (if $\delta=1$) or is unchanged from $\sigma$: in either case it has an initial reflection below it and so by \Cref{sparsepositions} the cell immediately to the right of $\mu(\sigma)$ is in $\Ksparse$. Thus $\mu(\sigma)$ is of type \tfour{} and unwrapping the definitions gives $\mu(\mu(\sigma))=\sigma$.\\ 
If $\sigma=[x_1\vert \cdots \vert x_d]$ is of type \tfour{} with depth $\delta$ then $\mu(\sigma)=[x_1\vert \cdots \vert x_\delta x_{\delta+1}\vert \cdots \vert x_d]$ has depth $\delta$ by \Cref{34depth}, and removing the first block leaves a sparse cell by \Cref{sparsepositions} (since the first block of $\mu(\sigma)$ is either equal to or $\leq$-above the first block of $\sigma$, which has an initial reflection below it since $[x_2\vert \cdots \vert x_d]\in \Ksparse$ by assumption on $\sigma$). Together with the fact that $\ell_R(x_\delta x_{\delta+1})\geq 2$, this shows that $\mu(\sigma)$ is of type \tthree{}. The construction then gives $\mu(\mu(\sigma))=[x_1\vert \cdots \vert y \vert yx_\delta x_{\delta+1}\vert \cdots \vert x_d]$ with $y=\first{x_\delta x_{\delta+1}}$. But since $\sigma$ is of type \tfour, $x_\delta$ is a reflection  and by definition of depth we have $x_\delta\in I$ and $x_\delta\prec \first{x_{\delta+1}}$. By \Cref{keepfirst} we conclude $x_\delta=\first{x_\delta x_{\delta+1}}=y$, hence $\mu(\mu(\sigma))=\sigma$.
\end{proof}

\begin{definition}[The matching $\MM$]
Let $\MM$ be the set  of all pairs of cells $(\mu(\sigma), \sigma)$ such that $\sigma \in \F(\Kshort)\setminus \F(\Ksparse)$ and $\mu(\sigma)$ is a face of $\sigma$. By \Cref{mu:involution}, $\MM$ is a complete matching of the Hasse diagram of $\F(\Kshort)\setminus \F(\Ksparse)$ with no critical cells.
    \label{def:NN}
\end{definition}

Following the setup of discrete Morse theory outlined in  \Cref{sec:morse}, consider an orientation of the edges of the Hasse diagram of $\F(\Kshort)\setminus \F(\Ksparse)$ such that an edge $\tau\lessdot \sigma$ is oriented ``upward'' if and only if the pair $(\tau,\sigma)$ is matched (i.e., $\tau\to\sigma$ if and only if $(\tau,\sigma)\in \MM$). We consider an alternating directed path in this graph, which we denote by
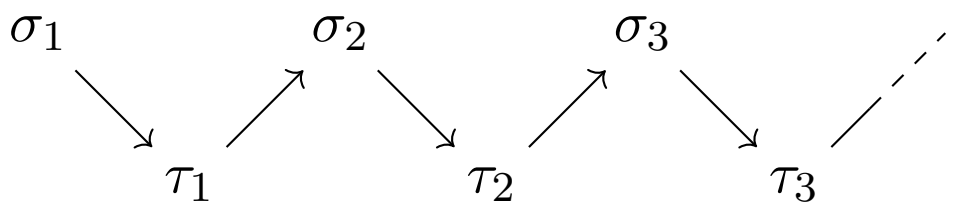
\begin{equation}\label{alt-path}
\begin{tikzpicture}
\foreach \x in {1,2,3}
    \node (s\x) at (2*\x-1,1) {$\sigma_{\x}$};
\foreach \x in {1,2,3}
    \node (t\x) at (2*\x,0) {$\tau_{\x}$};
\foreach \x in {1,2,3}
    \draw[->] (s\x) -- (t\x);
\draw[->] (t1) -- (s2);
\draw[->] (t2) -- (s3);
\draw[-] (t3) -- (6.5,.5);
\draw[dashed] (6.5,.5) -- (7,1);
\end{tikzpicture}
\end{equation}

Our goal is to prove that the matching is acyclic and proper.
To this end we define a map $\xi$ from $\F(\Kshort)\setminus \F(\Ksparse)$ to a totally ordered set without infinite rising chains.

For $\sigma\in \F(\Kshort)\setminus \F(\Ksparse)$ define
$$
\kappa(\sigma):=
\begin{cases}
\sigma & \pi(\sigma)=w \\
\mu(\sigma) & \pi(\sigma)\neq w
\end{cases}
$$
so that, in any case, $\kappa(\sigma)$ belongs to $\Kshort$ and $\pi(\kappa(\sigma))=w$.
Write $\kappa(\sigma)=[x_1\vert \cdots\vert x_d]$ and consider
\begin{equation}
L(\sigma):= \max_{\prec} \{\last{x_i} \mid i=1,\ldots,d,\Rneg\cap[1,x_i]\neq \emptyset\}
\end{equation}
the $\prec$-last among the negative reflections below any $x_i$. \Cref{sparseboundaries} ensures that there is at least one such negative reflection since $\kappa(\sigma)$ belongs to $\Kshort$ but not to $\Ksparse$. Moreover, if there are $i\neq j$ such that $L(\sigma)\in [1,x_i]\cap[1,x_j]$ then we could choose reduced factorizations for $x_i$ and $x_j$ both beginning with $L(\sigma)$ and, using those, we would obtain a reduced factorization of $\pi(\kappa(\sigma))$ with a repeated reflection -- which is not possible. Thus, we can define $i(\sigma)$ as the unique index such that $L(\sigma)\in [1,x_{i(\sigma)}]$ and put
\begin{equation}
N(\sigma):= \ell_R(x_1)+\ldots + \ell_R(x_{i(\sigma)}).
\end{equation}
Moreover, if $\sigma$ is of type \tfour{}, writing $\delta=\delta(\sigma)$, consider the $n$-tuple
\begin{equation}
W(\sigma):= (x_1,\ldots,x_\delta,\#,\ldots,\#),
\end{equation}
\def\lex{\textrm{lex}}
with $n-\delta$ occurrences of the formal symbol $\#$. By \Cref{lemma:delta-not-infinity}, all $x_i$ occurring in $W(\sigma)$ are initial reflections, so they are totally ordered by $\prec$. On such words we consider the lexicographic order $\prec_\lex$, declaring $t\prec \#$ for all $t\in I$.

\def\leP{\trianglelefteq}
\def\lP{\triangleleft}
\def\geP{\trianglerighteq}
\def\gP{\triangleright}
\begin{definition} For $\sigma\in \F(\Kshort)\setminus \F(\Ksparse)$ let
$$
\xi(\sigma):= (L(\sigma),N(\sigma)),
$$
an element of the set $P:=\Rneg\times \{1,\ldots,n\}
$ on which we consider the lexicographic order induced by $\prec$ in the first component and the usual order on $\{1,\ldots,n\}$ on the second component.
\end{definition}

\begin{remark}\label{Rneg-nir}
Note that there are no infinite strictly $\leP$-rising chains, since $\prec$  does not admit infinite rising chains on $\Rneg$, and the set $\{1,\ldots,n\}$ is finite.
\end{remark}

We now focus on a single step of the path \eqref{alt-path},
\begin{center}
\begin{tikzpicture}
\node (sj) at (0,0) {$\sigma_{j}$};
\node (sj1) at (2,0) {$\sigma_{j+1}$};
\node (tj) at (1,-1) {$\tau_{j}$};
\draw[->] (sj) -- (tj);
\draw[->] (tj) -- (sj1);
\end{tikzpicture}
\end{center}

\begin{lemma}\label{lem:iv}
In the path \eqref{alt-path}, for all $j>1$, writing $\sigma_j=[x_1\vert \cdots \vert x_d]$, we have
\begin{enumerate}
\item $\sigma_j$ is of type \ttwo{} or \tfour{}. In particular, $\pi(\sigma_j)=w$;
\item $L(\tau_j)=L(\sigma_{j+1})$ and $N(\tau_j)=N(\sigma_{j+1})$;
\item $\tau_j\neq [x_2\vert \cdots \vert x_d]$.
\item For all $j\geq 1$, $\tau_j\not\in\Ksparse$.
\end{enumerate}
\end{lemma}

\begin{proof}
For $j>1$ we have $\mu(\sigma_j)=\tau_{j-1}\lessdot \sigma_{j}$, and inspecting \Cref{def:mu} gives (1). From (1) it follows that $\tau_{j}$ is of type \tone{} or \tthree{}. If it is of type \tone{} then $\kappa(\tau_j)=\mu(\tau_j)=\sigma_{j+1}$ thus our claim (2) holds trivially. If $\tau_j$ is of type \tthree{} then $\kappa(\tau_j)=\tau_j$ and let $z$ denote the $\delta(\tau_j)$-th block of $\tau_j$. All blocks of $\sigma_{j+1}$ are blocks of $\tau_j$ except for $z$, which in $\sigma_{j+1}$ gets split into two blocks: a single reflection $\first{z}\not\in\Rneg$  and the element $\first{z}z\leq z$. If there is no negative reflection below $z$, then there is none below  $\first{z}z$ either, and $L(\tau_j)$ belongs to a different block, which is unchanged in $\sigma_{j+1}$. Otherwise, by \Cref{lastfirst}, $\first{z}z\geq\last{z}$. In any case $L(\tau_j)=L(\sigma_{j+1})$ and, together with $\ell_R(\first{z})+\ell_R(\first{z}z)=\ell_R(z)$, $N(\tau_j)=N(\sigma_{j+1})$ as well. Claim (2) follows.

For (3) notice that if $\tau_j=[x_2\vert \cdots \vert x_d]$ then it would be of type \tone{} and so $\mu(\tau_j)=[w(\pi(\tau_j))^{-1}\vert x_2\vert \cdots \vert x_d]$.
Since $\pi(\sigma_j)=w$ by (1), we would have $w(\pi(\tau_j))^{-1}=x_1$ and so $\mu(\tau_j)=\sigma_j$, a contradiction to the definition.

Item (4) is obvious if $\pi(\tau_j)=w$. If $\pi(\tau_j)\neq w$, notice that $\tau_j=\mu(\sigma_{j+1})$ implies that $\sigma_{j+1}$ is of type \ttwo{}, hence by definition $\tau_j$ does not belong to $\Ksparse$, proving (4).
\end{proof}

\begin{proposition}\label{xi-up}
For all $j>1$, $\xi(\sigma_j)\leP \xi(\sigma_{j+1})$. Moreover, the inequality is strict
unless $\tau_j$ is of type \tthree.
\end{proposition}
\begin{proof}
Since $\sigma_j$ is matched from below, it can only be of type \ttwo{} or \tfour{}. Write $\sigma_j=[x_1\vert \cdots \vert x_d]$.

If $\tau_j=[x_1\vert \cdots \vert x_{d-1}]$ then it must be of type \tone{}. Since $\pi(\sigma_j)=w$, we have   $w\pi(\tau_j)^{-1}=w(wx_d^{-1})^{-1}=wx_dw^{-1}$ and so $\sigma_{j+1}=[\varphi^{-1}(x_d)\vert x_1\vert \cdots \vert x_{d-1}]$. Note that this implies $I\cap [1,\varphi^{-1}(x_d)]= \emptyset$  (otherwise $\tau_j$ would belong to $\Ksparse$ by \Cref{sparsepositions}, since it is to the immediate right of $[\varphi^{-1}(x_d)\vert x_1\vert \cdots \vert x_{d-1}]$ in its fiber component, contradicting \Cref{lem:iv}(4)). Thus,  for all $t'\in \Rneg$ below $x_d$, from $\varphi^{-1}(t')\leq \varphi^{-1}(x_d)$ we conclude $\varphi^{-1}(t')\not\in I$, so $\varphi^{-1}(t')\in \Rneg$ and,
comparing \Cref{def:gallery}, $t'\prec \varphi^{-1}(t')\in \Rneg$.  \\
Now, if $t'=L(\sigma_j)$ occurs below $x_d$, then immediately $L(\sigma_{j+1})\succeq \varphi^{-1}(t')\succ t'=L(\sigma_j)$.
If on the other hand $L(\sigma_j)$ occurs below $x_i$ for $i<d$, then either $L(\sigma_{j+1})$ occurs below $\varphi^{-1}(x_d)$, and then $L(\sigma_j)\prec L(\sigma_{j+1})$, or else $L(\sigma_j)=L(\sigma_{j+1})$ and $N(\sigma_{j+1})=N(\sigma_j) + \ell_R(\varphi^{-1}(x_d)) > N(\sigma_j)$: in either case, $\xi(\sigma_{j})\lP \xi(\sigma_{j+1})$.

Now suppose $\tau_j=[x_1\vert\cdots\vert x_kx_{k+1}\vert \cdots \vert x_d]$. Then $\pi(\tau_j)=w$ so $\tau_j$ is of type \tthree{}. Here we have $L(\sigma_j)\preceq L(\tau_j)$ since
every negative reflection below $x_k$ or $x_{k+1}$ is also below $x_kx_{k+1}$.
If  $L(\tau_j)=L(\sigma_j)$ then either $N(\tau_j)=N(\sigma_j)$ or else $L(\sigma_j)$ must be below $x_k$ and $L(\tau_j)$ below $x_kx_{k+1}$, and in that case $N(\tau_j)=N(\sigma_j)+\ell_R(x_{k+1})>N(\sigma_j)$. With \Cref{lem:iv}, this proves $\xi(\sigma_j)\leP \xi(\sigma_{j+1})$.
\end{proof}

\begin{proposition}\label{finite-equals}
A path of the form \eqref{alt-path} where all $\tau_i$ are of type \tthree{} must have a finite number of elements and cannot contain a cycle.
\end{proposition}
\begin{proof}
    Since all $\tau_j$ are of type \tthree{}, we can assume that $\sigma_{j}$ is of type \tfour{} for all $j>1$. We will show that $W(\sigma_j)\succ_\lex W(\sigma_{j+1})$ for all $j>1$. This will imply finiteness (since $W$ takes values in a finite set) as well as absence of cycles: clearly no cycles involving only $\sigma_j$ with $j>1$ can exist, and in a cycle involving $\sigma_1$ we would have $\sigma_1=\sigma_j$ for some $j>1$, implying $\sigma_1$ of type \tfour{}.

    In order to prove the claim, let $j>1$, write $\sigma_j=[x_1\vert \cdots \vert x_d]$, put $\delta:=\delta(\sigma_j)$ and note that, as $\sigma_j$ is of type \tfour, $x_1\succ \cdots \succ x_{\delta-1}\succ x_\delta$. Since $\tau_j$ is of type \tthree{} we have $\pi(\tau_j)=w$ and so $\tau_j=[x_1\vert \cdots \vert x_kx_{k+1}\vert \cdots \vert x_d]$ for some $k\in \{1,\ldots,d-1\}$. Clearly $\delta\neq k$ otherwise $\delta(\tau_j)=k$ and $\mu(\tau_j)=\sigma_j$, contradicting the definition of the matching. Also, $\delta<k-1$ cannot occur, since then $\delta(\tau_j)=\delta$ and $\tau_j$ would be of type \tfour. This leaves two cases.
    \begin{itemize}
    \item If $\delta>k$ then $x_{k}\succ x_{k+1}$ in $I$, so $\delta(\tau_j)=k$ and $\sigma_{j+1}=\mu(\tau_j)=[x_1\vert \cdots \vert y \vert yx_kx_{k+1}\vert \cdots \vert x_d]$ with $y=\first{x_kx_{k+1}}\preceq x_{k+1} \prec x_k$, so that $\delta(\sigma_{j+1})\geq k$ and $W(\sigma_j)\succ_\lex W(\sigma_{j+1})$ because it is larger at the $k$-th entry.

    \item If $\delta=k-1$ then $y:=\first{x_kx_{k+1}}\not\succ x_\delta$ (otherwise $\delta(\tau_j)=\delta$ and $\tau_j$ would be of type \tfour) and $y\neq x_\delta$ (otherwise $x_{k-1}=x_\delta=y\leq x_kx_{k+1}$ contradicting the fact that the $x_i$ concatenate to a reduced factorization of $w$), so $y\prec x_\delta$. Then,  $\delta(\tau_j)=\delta+1$, thus $\sigma_{j+1}=[x_1\vert \cdots \vert x_{k-1}\vert y\vert yx_kx_{k+1}\vert\cdots \vert x_d ]$ has depth $\delta(\sigma_{j+1})=\delta+1$ and
    $$W(\sigma_j)=(x_1,\ldots,x_\delta,\#,\ldots,\#) \succ_\lex (x_1,\ldots,x_\delta,y,\#,\ldots,\#)=W(\sigma_{j+1}).$$
    \end{itemize}
\end{proof}

\begin{theorem}\label{M:acyclic}
The matching $\MM$ is regular, acyclic and proper.
\end{theorem}
\begin{proof}
Regularity follows from \Cref{rem-reg}.
  Consider an alternating path as in \eqref{alt-path} and assume that it has infinite length. Then  the sequence $\xi(\sigma_j)$, $j\geq 2$, which is nondecreasing by \Cref{xi-up}, becomes constant after a certain index $j_0$, by \Cref{Rneg-nir}. Now, by \Cref{xi-up} for all $j>j_0$ the cell $\tau_j$ is of type \tthree{}. Now by \Cref{finite-equals} the given alternating path would have only finitely many terms with $j>j_0$, contradicting the assumption. Thus, there are no infinite alternating paths.
  Suppose now that $\MM$ contains a cycle, i.e., a directed path that returns to its first cell. Such a cycle must be alternating because it can never have two consecutive ``up''-steps (since every cell belongs to at most one matched edge), and so it cannot have any two consecutive ``down''-steps either. But repeatedly traversing an alternating cycle would give an infinite alternating path, which cannot exist. Thus, the matching is acyclic.

  Properness now follows from \Cref{auto-proper}.
\end{proof}
\begin{corollary}\label{cor:short-sparse}
The CW complex $\Kshort$ collapses
 onto $\Ksparse$.
\end{corollary}
\begin{proof}
\Cref{mu:involution} ensures that $\MM$ is a complete matching of $\F(\Kshort)\setminus \F(\Ksparse)$, i.e., it is a matching on $\F(\Kshort)$ whose critical cells are exactly the elements of $\F(\Ksparse)$. Then, the statement follows from \Cref{M:acyclic} by \Cref{thm:morse}.
\end{proof}

\section{Proof of the main theorem}
\label{sec:proof-main-theorem}

In this section, we prove our main result and its corollaries for an arbitrary Coxeter system $(W,S)$, with Coxeter element $w=s_1\cdots s_n$.
We start by recalling the following collapse.

\begin{proposition}[{\cite[Proposition~5.5]{delucchi2024dual}}]\label{thm:long-short}
If $W$ is irreducible and infinite, then $\Klong \searrow \Kshort$.
\end{proposition}

The proof constructs a matching on each fiber component $\CC$ of $\Klong$, using that the cells of $\CC \cap \Kshort$ form a non-empty connected part of the zigzag of $\CC$ whose ends, if any, are lower cells.
Together with \cref{thm:klong} and \cref{cor:short-sparse}, this ensures that $K_W$ deformation retracts onto $\Ksparse$ when $W$ is infinite and irreducible.

We now extend this collapse to the case of reducible $W$.
Suppose that the Coxeter system $(W, S)$ decomposes as a product of Coxeter systems $(W_1, S_1)$ and $(W_2, S_2)$, with $S = S_1 \sqcup S_2$ and $W = W_1 \times W_2$; here, each generator in $S_1$ commutes with each generator in $S_2$.
The Coxeter element is then $w = w_1w_2$ for Coxeter elements $w_i \in W_i$.
Every reflection in $W$ is conjugate to an element of $S_1$ or $S_2$, and therefore lies in $W_1$ or $W_2$.
So $\ell_R(u_1u_2)=\ell_R(u_1)+\ell_R(u_2)$ for $u_1\in W_1$ and $u_2\in W_2$, and the multiplication map $[1,w_1]\times[1,w_2]\to[1,w]$ is an isomorphism of posets.

\begin{lemma}\label{lem:product}
There is a homeomorphism $\psi\colon K_{W_1}\times K_{W_2}\to K_W$ that restricts to a homeomorphism $K_{W_{T_1}}\times K_{W_{T_2}} \to K_{W_{T_1\sqcup T_2}}$ for all $T_1\subseteq S_1$ and $T_2\subseteq S_2$.
In particular, $\psi$ restricts to a homeomorphism \[ (\Ksparse[W_1]\times K_{W_2})\cup(K_{W_1}\times\Ksparse[W_2]) \to \Ksparse. \]
\end{lemma}

\begin{proof}
Use \cite[Lemma~6.1]{paolini2021proof}, with the isomorphism $[1,w_1]\times[1,w_2]\to[1,w]$ in place of the decomposition~(2) there.
This shows that $K_W$ is a triangulation of the natural cell structure of $K_{W_1}\times K_{W_2}$, thus yielding the desired homeomorphism $\psi$.
The final claim follows by taking the union over all pairs $(T_1,T_2)\neq(S_1,S_2)$.
\end{proof}

\begin{proposition}\label{prop:infinite-sparse}
If $W$ is infinite, then $K_W$ deformation retracts onto $\Ksparse$.
\end{proposition}

\begin{proof}
Suppose first that $W$ is irreducible.
If $W$ is affine, then $K_W=\Klong$ by \cref{rem:affine-long}; otherwise, $K_W \searrow \Klong$ by \cref{thm:klong}.
Then, \cref{thm:long-short,cor:short-sparse} give that $\Klong \searrow \Kshort \searrow \Ksparse$.

Suppose now that $W$ is reducible and decomposes as $W_1 \times W_2$ as above, with $W_1$ infinite and irreducible.
Give $K_{W_1} \times K_{W_2} \cong K_W$ its natural product cell structure, and let $A=(\Ksparse[W_1]\times K_{W_2})\cup(K_{W_1}\times\Ksparse[W_2]) \cong \Ksparse$.
The cells of $K_{W_1} \times K_{W_2}$ that are not in $A$ are the products $\sigma_1 \times \sigma_2$ of a cell $\sigma_1$ of $K_{W_1}$ not in $\Ksparse[W_1]$ and a cell $\sigma_2$ of $K_{W_2}$ not in $\Ksparse[W_2]$.

By the irreducible case, we have $K_{W_1}\searrow\Ksparse[W_1]$, i.e., there is a complete, regular, acyclic, and proper matching $M$ on $\F(K_{W_1}) \setminus \F(\Ksparse[W_1])$.
Then
\[
\left\{ (\tau_1 \times \sigma_2, \, \sigma_1 \times \sigma_2)
\mid (\tau_1, \sigma_1) \in M, \, \sigma_2 \in \F(K_{W_2}) \setminus \F(\Ksparse[W_2]) \right\}
\]
is a complete, regular, acyclic, and proper matching on $\F(K_{W_1} \times K_{W_2}) \setminus \F(A)$.
So $K_{W_1} \times K_{W_2} \searrow A$, and therefore $K_W$ deformation retracts onto $\Ksparse$ by \Cref{lem:product}.
\end{proof}

Recall also the following criterion to extend the collapse to $X_W'$, the subcomplex of $K_W$ we know to be homotopy equivalent to the Salvetti complex $X_W$.

\begin{proposition}[{\cite[Proposition~5.2]{delucchi2024dual}}]\label{prop:reduction}
Suppose that $K_{W_T}$ deformation retracts onto $\Ksparse[W_T]$ for every $T\subseteq S$ such that $W_T$ is infinite.
Then $K_W$ deformation retracts onto $X'_W$.
\end{proposition}

Section~5 of \cite{delucchi2024dual} assumes that $W$ is irreducible and infinite, but the proof of \cite[Proposition~5.2]{delucchi2024dual} applies to every Coxeter system.
We can now conclude the proofs of our main results.

\begin{proof}[Proof of Theorem~A]
Apply \cref{prop:infinite-sparse} to $(W_T, T)$ with Coxeter element $w_T$ for every $T \subseteq S$ such that $W_T$ is infinite.
\cref{prop:reduction} now gives a deformation retraction of $K_W$ onto $X_W'$ (note that, for finite $W$, the two complexes already coincide).
Composing the equivalence $Y_W \to X_W'$ of \cref{thm:xprime} with the inclusion $X_W' \hookrightarrow K_W$ gives the desired homotopy equivalence.
\end{proof}

\begin{proof}[Proof of Corollary~B]
On the fundamental groups, the homotopy equivalences $Y_W \to X_W' \hookrightarrow K_W$ induce isomorphisms
\[
    G_W = \pi_1(Y_W) \to \pi_1(X_W') \to \pi_1(K_W) = G^*_{W, w}.
\]
By \cref{thm:xprime}, the first isomorphism sends the standard generator associated with $s \in S$ to the class of the loop $[s]$.
The second isomorphism is induced by inclusion and carries this loop to the same loop in $K_W$.
The composition is therefore the natural homomorphism $G_W \to G^*_{W, w}$, which is then an isomorphism.
\end{proof}

\begin{proof}[Proof of Corollary~C]
By Theorem~A, the complex $K_W$ is aspherical if and only if $Y_W$ is aspherical.
The first condition says that $K_W$ is a classifying space for $G^*_{W, w}$, and the second is the $K(\pi, 1)$ conjecture for $W$.
\end{proof}%

\newcommand{\etalchar}[1]{$^{#1}$}
\providecommand{\bysame}{\leavevmode\hbox to3em{\hrulefill}\thinspace}
\providecommand{\MR}{\relax\ifhmode\unskip\space\fi MR }
\providecommand{\MRhref}[2]{%
  \href{http://www.ams.org/mathscinet-getitem?mr=#1}{#2}
}
\providecommand{\href}[2]{#2}

\end{document}